\documentclass[11pt,a4paper]{amsart}
\usepackage[T1]{fontenc}
\usepackage[utf8]{inputenc}
\usepackage{lmodern}
\usepackage{amsmath,amssymb,amsfonts,amsthm,mathtools,mathrsfs}
\usepackage{microtype}
\usepackage[a4paper,margin=25mm]{geometry}
\usepackage{booktabs,tabularx,array}
\usepackage{graphicx}
\usepackage{xcolor}
\newcommand{\rev}[1]{#1}
\usepackage[
    colorlinks=true,
    linkcolor=blue,
    citecolor=blue,
    urlcolor=blue
]{hyperref}
\makeatletter
\renewcommand{\l@section}{%
  \@tocline{1}{4.5pt plus 1pt}{1pc}{}{\bfseries}}
\renewcommand{\l@subsection}{%
  \@tocline{2}{0.5pt plus .25pt}{2pc}{3pc}{\small}}
\renewcommand{\l@subsubsection}{%
  \@tocline{3}{0pt}{3pc}{5pc}{\small}}
\makeatother
\allowdisplaybreaks[2]
\newtheorem{theorem}{Theorem}[section]
\newtheorem{lemma}[theorem]{Lemma}
\newtheorem{proposition}[theorem]{Proposition}
\newtheorem{corollary}[theorem]{Corollary}
\theoremstyle{remark}
\newtheorem{remark}[theorem]{Remark}

\newcommand{\cP}{\mathcal P}
\newcommand{\cB}{\mathcal B}
\newcommand{\Pcal}{\mathcal P}
\newcommand{\N}{\mathbb N}
\newcommand{\C}{\mathbb C}
\newcommand{\T}{\mathbb T}
\newcommand{\E}{\mathbb E}

\newcommand{\mon}{\mathrm{mon}}
\newcommand{\gl}{\operatorname{gl}}
\newcommand{\eps}{\varepsilon}
\newcommand{\id}{\operatorname{id}}

\newcommand{\la}{\lambda}
\newcommand{\pione}{\pi_1}

\newcommand{\lamh}{\widehat\lambda}
\newcommand{\La}{\Lambda}

\newcommand{\dd}{\mathrm d}
\newcommand{\norm}[1]{\left\lVert#1\right\rVert}
\newcommand{\abs}[1]{\left\lvert#1\right\rvert}
\newcommand{\ip}[2]{\langle#1,#2\rangle}
\title[Degree and Support Size for Polynomials - Part II]{Degree and Support Size for Polynomials - \\ Part II: Lorentz Sequence Spaces}
\author[Defant]{A.~Defant}
\address{Institut f\"ur Mathematik, Carl von Ossietzky Universit\"at,
26111 Oldenburg, Germany}
\email{defant@mathematik.uni-oldenburg.de}

\author[Galicer]{D.~Galicer}
\address{Universidad Torcuato Di Tella. Departamento de Matem\'atica y
Estad\'istica. IMAS-CONICET. Av. Figueroa Alcorta 7350 (1428),
Buenos Aires, Argentina}
\email{dgalicer@utdt.edu}

\author[Masty{\l}o]{M.~Masty{\l}o}
\address{Faculty of Mathematics and Computer Science, Adam Mickiewicz
University, Pozna{\'n}, Uniwersytetu Pozna{\'n}skiego 4,
61-614 Pozna{\'n}, Poland}
\email{mieczyslaw.mastylo@amu.edu.pl}

\date{}
\hypersetup{pdftitle={Degree and Support Size for Polynomials on Lorentz Sequence Spaces},
pdfauthor={Andreas Defant, Daniel Galicer, Mieczysław Mastyło}}
\begin{document}
\begin{abstract}
\rev{We compare two notions of degree for analytic polynomials on finite-dimensional Lorentz sequence spaces $\ell_{r,s}^n$: the ordinary degree of a monomial and the number of its active coordinates (support size). We determine how the fine index $s$ affects absolute projection constants, Gordon--Lewis constants, unconditionality constants and restricted Bohr radii. For the local invariants, both gradings yield the same asymptotic orders, with comparison factors at most exponential in the level $d$ and a fixed coordinate exponent cap for the support-size classes. Away from the critical line $r=2<s$, these are the orders found on $\ell_r^n$.} On the critical line, the double logarithm in the linear projection theorem of Kwapie\'n and Sch\"utt persists in every degree, with $n/d$ in place of $n$. The monomial unconditionality and Gordon--Lewis constants have a different correction, involving a power of $1+\log(n/d)$. \rev{For fixed $s>2$ and $d\ge2$, the ratio of the unconditionality constant at degree $d$ to the projection constant at degree $d-1$ tends to zero as $n\to\infty$.} The squarefree estimates determine the restricted Bohr radii even for arbitrarily large coordinate exponents. On the critical line a logarithmic number of levels already gives the full-ball order $(\log n)^{1-1/s}/\sqrt n$.
\end{abstract}


\maketitle

\section{Introduction and main results}\label{sec:intro}

\rev{Ordinary degree and support size measure different features of a monomial: $z_1\cdots z_d$ and $z_1^{a_1}\cdots z_d^{a_d}$, with all $a_j\ge1$, have the same support size, but dilation acts on them through different powers. In the companion paper~\cite[Theorems~1.1 and~1.2]{DegreeSupport} (Part~I), we showed that the two restrictions nevertheless give the same asymptotic orders for local invariants (with a fixed exponent cap) and restricted Bohr radii on $\ell_p^n$. The structural reductions behind this agreement hold on general complex Banach lattices.}

\rev{Here we ask two questions. Does this agreement between the two gradings persist under a change of the underlying lattice geometry? And does the familiar relation between the local invariants themselves persist? Lorentz sequence spaces are a natural test case: their fundamental function has the same power growth as that of $\ell_r$, while the fine index $s$ changes the geometry. The first question has an affirmative answer throughout the Lorentz range considered here; the second does not. On $\ell_2^n$ the unconditionality constant at level $d$ has the order of the projection constant at level $d-1$, up to factors exponential in $d$. On the critical line $r=2<s$, the two quantities acquire different logarithmic corrections. Thus the agreement of the two gradings survives even when the one-degree-shift relation ceases to be asymptotically sharp.}

We retain the notation of Part~I. Let $X=(\mathbb C^n,\|\cdot\|_X)$ be a complex Banach lattice and let
$\alpha=(\alpha_1,\ldots,\alpha_n)\in\mathbb N_0^n$. Write
\[
 |\alpha|=\sum_{j=1}^n\alpha_j,\qquad
 |\operatorname{supp}\alpha|=\#\{j:\alpha_j\ne0\}.
\]
Throughout the projection-constant statements, $q\ge2$ is a \emph{fixed
finite integer}. All polynomial spaces have the supremum norm on $B_X$.
The three exact-level spaces are
\begin{align*}
\mathcal P_{d,q}(X)
 &=\operatorname{span}\{z^\alpha:|\alpha|=d,\ 0\le\alpha_j<q\},\\
\mathcal B_{d,q}(X)
 &=\operatorname{span}\{z^\alpha:|\operatorname{supp}\alpha|=d,\ 0\le\alpha_j<q\},\\
\mathcal P_d(X)
 &=\operatorname{span}\{z^\alpha:|\alpha|=d\}.
\end{align*}
Their cumulative counterparts are
\begin{align*}
\mathcal P_{\le d,q}(X)
 &=\operatorname{span}\{z^\alpha:|\alpha|\le d,\ 0\le\alpha_j<q\},\\
\mathcal B_{\le d,q}(X)
 &=\operatorname{span}\{z^\alpha:|\operatorname{supp}\alpha|\le d,\ 0\le\alpha_j<q\},\\
\mathcal P_{\le d}(X)
 &=\operatorname{span}\{z^\alpha:|\alpha|\le d\}.
\end{align*}
\rev{We write $\Lambda_T(d,n)=\{\alpha\in\{0,1\}^n:|\alpha|=d\}$ for the squarefree (tetrahedral) index set.}
Thus $\mathcal P_{d,q}$ is homogeneous of ordinary degree $d$, while
$\mathcal B_{d,q}$ prescribes exactly $d$ distinct active coordinates
and need not be homogeneous. The spaces $\mathcal P_d$ and
$\mathcal P_{\le d}$ have \emph{no coordinate exponent cap}.
For $q\ge d+1$, the ordinary-degree spaces with cap agree with their
uncapped counterparts as sets; this observation does \emph{not}
permit an estimate with $q$-dependent constants to be used uniformly
with $q=d+1$. The fixed-support classes with $q=\infty$ are not among
the finite-dimensional projection problems studied here, although such
index restrictions remain meaningful for Bohr radii.

Let $1<r<\infty$, $1\le s\le\infty$, and $1\le d\le n$. The noncritical
Lorentz range is $r\ne2$ or $s\le2$, while the \emph{critical line} is
$r=2<s\le\infty$. We shall use only two auxiliary scales in the
introduction:
\[
 \vartheta_r=\min\left\{\frac1{r'},\frac12\right\},\qquad
 L_s(t)=1+(2-s')\log(1+\log t)\quad(r=2<s,\ t\ge1),
\]
where $r'=r/(r-1)$ and $s'=s/(s-1)$ (with $s'=1$ at $s=\infty$\rev{ and $s'=\infty$ at $s=1$}).
All comparisons ``up to exponential constants in $d$'' mean
\[
 c^d\,S_{n,d}\le \lambda(E_d)\le C^d\,S_{n,d}
\]
for positive constants independent of $n,d$; they may depend on the
fixed parameters $r,s$, the norm equivalence, and, for capped support
spaces, on the fixed integer $q$. No factor such as $d^{cd}$ or
$(\log n)^{cd}$ is implicit in this convention.

\subsection*{The linear case and its polynomial extension}
For $n\ge5$, Kwapie\'n and Sch\"utt~\cite[Theorem~3.2]{KwapienSchutt} proved
\begin{equation}\label{eq:KS-linear-endpoint}
  \lambda(\ell_{2,1}^n)\asymp
          \left(\frac{n}{\log\log n}\right)^{1/2},
\end{equation}
with an equivalent positive expression for the logarithm in small dimensions. Since $\cP_1(X)=X^*$ isometrically, this is the weak-endpoint case of the projection problem for linear polynomials on $\ell_{2,s}^n$. N\'u\~nez-Alarc\'on, Pellegrino, and Serrano-Rodr\'iguez~\cite{NPS} established the uniform order throughout the linear Lorentz scale. In the notation of the present paper their estimate gives
\begin{equation}\label{eq:linear-motivation}
  \lambda(\mathcal P_1(\ell_{2,s}^n))
  \asymp\left(
     \frac{n}{1+(2-s')\log(1+\log n)}\right)^{1/2},
  \qquad 2<s\le\infty.
\end{equation}
\rev{For fixed $1\le s'<2$, the result of N\'u\~nez-Alarc\'on, Pellegrino, and Serrano-Rodr\'iguez also gives the exact leading constants for their Lorentz norm over the real and complex fields. Our approach independently yields the order estimate~\eqref{eq:linear-motivation} as the case $d=1$ of Theorems~\ref{kr:thm:lower} and~\ref{kr:thm:upper}. The main point here is the extension to every $1\le d\le n$, with $n/d$ in place of $n$ and comparison factors at most exponential in $d$. The higher-degree theory also reveals a distinct logarithmic correction for the unconditionality and Gordon--Lewis constants.}

\subsection*{Projection constants: the six families}
Our first main conclusion is that all six classes share the same
noncritical projection scale, while on the critical line a
logarithmic correction appears. Table~\ref{tab:intro-projection}
contains the full degree-uniform statement, with every entry understood
as a two-sided estimate up to exponential constants in $d$.
\begin{table}[htbp]
\centering
\small
\renewcommand{\arraystretch}{1.48}
\caption{The absolute projection constant $\lambda(E)$ for $1\le d\le n$.
In the first column the argument $\ell_{r,s}^n$ is suppressed.}
\label{tab:intro-projection}
\begin{tabularx}{\linewidth}{@{}l>{\centering\arraybackslash}X>{\centering\arraybackslash}X@{}}
\toprule
Space $E$ & Noncritical: $r\ne2$ or $s\le2$ & Critical: $r=2<s$\\
\midrule
$\mathcal P_{d,q}$
 & $\displaystyle\left(\frac nd\right)^{d\vartheta_r}$
 & $\displaystyle\left(\frac{n/d}{L_s(n/d)}\right)^{d/2}$\\
$\mathcal B_{d,q}$
 & $\displaystyle\left(\frac nd\right)^{d\vartheta_r}$
 & $\displaystyle\left(\frac{n/d}{L_s(n/d)}\right)^{d/2}$\\
$\mathcal P_d$
 & $\displaystyle\left(\frac nd\right)^{d\vartheta_r}$
 & $\displaystyle\left(\frac{n/d}{L_s(n/d)}\right)^{d/2}$\\
$\mathcal P_{\le d,q}$
 & $\displaystyle\left(\frac nd\right)^{d\vartheta_r}$
 & $\displaystyle\left(\frac{n/d}{L_s(n/d)}\right)^{d/2}$\\
$\mathcal B_{\le d,q}$
 & $\displaystyle\left(\frac nd\right)^{d\vartheta_r}$
 & $\displaystyle\left(\frac{n/d}{L_s(n/d)}\right)^{d/2}$\\
$\mathcal P_{\le d}$
 & $\displaystyle\left(\frac nd\right)^{d\vartheta_r}$
 & $\displaystyle\left(\frac{n/d}{L_s(n/d)}\right)^{d/2}$\\
\bottomrule
\end{tabularx}
\end{table}

For the four fixed-cap families, Theorem~\ref{thm:noncritical-capped} combines the lattice estimates from Part~I~\cite[Theorems~2.2 and~2.4 and Proposition~3.3]{DegreeSupport} with squarefree estimates on the Lorentz ball. The Gaussian lower estimate in Lemma~\ref{lem:lorentz-gaussian} includes $1<r<2$ and $s>r$. Below the Hilbert exponent, removing the cap requires bounds for the full homogeneous coefficient majorant. The weak-endpoint argument and the adaptive-threshold construction give these bounds for every degree and dimension, removing the restrictions in the corresponding estimates of~\cite[Theorems~3.8, 3.9 and~3.19]{LocalConstants}. On the critical line, the lower bound uses a multiplicative estimate for the rearrangement ranks within disjoint blocks. The upper bound comes from averaging over monomial types. \rev{The multiplicative rank estimate (Lemma~\ref{kr:lem:ranks}) and the profile-sensitive type tests (Propositions~\ref{kr:prop:matched} and~\ref{kr:prop:type-test}) address a specifically higher-degree difficulty: controlling the constants without the superexponential losses that can arise from tensor or polarization arguments.}

\subsection*{Gordon--Lewis constants and unconditionality}
Write $\operatorname{gl}(E)$ for the Gordon--Lewis constant,
$\chi(E)$ for the least unconditional basis constant, and
$\chi_{\mathrm{mon}}(E)$ for the monomial unconditional constant.
Our second main conclusion is a complete two-sided theory for all
six classes. In the noncritical range the local invariants have the
one-degree-shifted projection scale. On the critical line, however,
they exhibit a \emph{single-logarithmic} rather than a
double-logarithmic correction.
\begin{table}[htbp]
\centering
\small
\renewcommand{\arraystretch}{1.48}
\caption{The sharp scale of $\operatorname{gl}(E)$, $\chi(E)$ and
$\chi_{\mathrm{mon}}(E)$, for $1\le d\le n$. All entries are two-sided
up to exponential constants in $d$.}
\label{tab:intro-unconditionality}
\begin{tabularx}{\linewidth}{@{}l>{\centering\arraybackslash}X>{\centering\arraybackslash}X@{}}
\toprule
Space $E$ & Noncritical: $r\ne2$ or $s\le2$ & Critical: $r=2<s$\\
\midrule
$\mathcal P_{d,q}$
 & $\displaystyle\left(\frac nd\right)^{(d-1)\vartheta_r}$
 & $\displaystyle\left(\frac{n/d}{(1+\log(n/d))^{1-2/s}}\right)^{(d-1)/2}$\\
$\mathcal B_{d,q}$
 & $\displaystyle\left(\frac nd\right)^{(d-1)\vartheta_r}$
 & $\displaystyle\left(\frac{n/d}{(1+\log(n/d))^{1-2/s}}\right)^{(d-1)/2}$\\
$\mathcal P_d$
 & $\displaystyle\left(\frac nd\right)^{(d-1)\vartheta_r}$
 & $\displaystyle\left(\frac{n/d}{(1+\log(n/d))^{1-2/s}}\right)^{(d-1)/2}$\\
$\mathcal P_{\le d,q}$
 & $\displaystyle\left(\frac nd\right)^{(d-1)\vartheta_r}$
 & $\displaystyle\left(\frac{n/d}{(1+\log(n/d))^{1-2/s}}\right)^{(d-1)/2}$\\
$\mathcal B_{\le d,q}$
 & $\displaystyle\left(\frac nd\right)^{(d-1)\vartheta_r}$
 & $\displaystyle\left(\frac{n/d}{(1+\log(n/d))^{1-2/s}}\right)^{(d-1)/2}$\\
$\mathcal P_{\le d}$
 & $\displaystyle\left(\frac nd\right)^{(d-1)\vartheta_r}$
 & $\displaystyle\left(\frac{n/d}{(1+\log(n/d))^{1-2/s}}\right)^{(d-1)/2}$\\
\bottomrule
\end{tabularx}
\end{table}
The constants for the four ordinary-degree classes do not depend on
$q$. For the support-degree classes they may depend on the fixed
finite $q$. The critical lower bound is proved by a degree-sensitive
Gaussian squarefree argument (Theorem~\ref{thm:critical-squarefree-lower});
the matching upper bound is obtained from the dimension-free
majorant and the random radial measures in
Theorem~\ref{cu:thm:critical-main}.

\rev{The difference is already visible on the weak-$\ell_2$ ball: there $\chi_{\mathrm{mon}}(\mathcal P_2)\asymp\sqrt{n/(1+\log n)}$, whereas $\lambda(\mathcal P_1)\asymp\sqrt{n/\log\log n}$ as $n\to\infty$. In particular, the general Gordon--Lewis bridge remains valid, but it no longer gives a sharp order estimate. The proof of the critical unconditionality scale is independent of the critical projection-constant estimates.}

\subsection*{Bohr radii: the three cumulative families}
Our third table compares the Bohr radii of the three cumulative spaces
$\mathcal P_{\le d,q}$, $\mathcal B_{\le d,q}$ and $\mathcal P_{\le d}$.
The correct expression is a \emph{minimum over homogeneous or support
levels}: the full polynomial norm cannot simply be replaced by its
highest homogeneous part. \rev{The key structural input is the support comparison from Part~I~\cite[Theorem~4.3]{DegreeSupport}: the restricted radius is determined, up to absolute constants, by the squarefree homogeneous levels. Since the ordinary-degree classes contain these levels and are contained in the corresponding unrestricted-exponent support-size class, the same comparison applies to all three families. Thus the sharp squarefree unconditionality estimates alone suffice for the Bohr-radius conclusions, with multiplicative constants independent of $n,d,q$ (but possibly dependent on the fixed Lorentz parameters and the norm equivalence).}
\begin{table}[htbp]
\centering
\small
\renewcommand{\arraystretch}{1.4}
\caption{Sharp Bohr radii for the three cumulative polynomial classes.
For all entries the constants are independent of $n,d,q$, but may
depend on the Lorentz parameters and on the equivalence of lattice norms.}
\label{tab:intro-bohr}
\begin{tabularx}{\linewidth}{@{}l>{\centering\arraybackslash}X>{\centering\arraybackslash}X@{}}
\toprule
Space & Noncritical: $r\ne2$ or $s\le2$ & Critical: $r=2<s$\\
\midrule
$\mathcal P_{\le d,q}(\ell_{r,s}^n)$
& $\displaystyle\min_{1\le k\le d}\left(\frac{k}{n}\right)^{\vartheta_r(1-1/k)}$
& $\displaystyle\min_{1\le k\le d}\left(\frac{k(1+\log(n/k))^{1-2/s}}{n}\right)^{(k-1)/(2k)}$\\[4pt]
$\mathcal B_{\le d,q}(\ell_{r,s}^n)$
& $\displaystyle\min_{1\le k\le d}\left(\frac{k}{n}\right)^{\vartheta_r(1-1/k)}$
& $\displaystyle\min_{1\le k\le d}\left(\frac{k(1+\log(n/k))^{1-2/s}}{n}\right)^{(k-1)/(2k)}$\\[4pt]
$\mathcal P_{\le d}(\ell_{r,s}^n)$
& $\displaystyle\min_{1\le k\le d}\left(\frac{k}{n}\right)^{\vartheta_r(1-1/k)}$
& $\displaystyle\min_{1\le k\le d}\left(\frac{k(1+\log(n/k))^{1-2/s}}{n}\right)^{(k-1)/(2k)}$\\
\bottomrule
\end{tabularx}
\end{table}
The $q$-capped radii also admit $q=\infty$ when interpreted through
the monomial index set. For fixed $r,s$ and $n\ge3$, once
$d\ge c\log n$ for any fixed $c>0$, all three radii have the full-ball
scale
\begin{equation}\label{eq:intro-bohr-saturation}
 K(B_{\ell_{r,s}^n})\asymp
 \begin{cases}
 \displaystyle\left(\frac{\log n}{n}\right)^{\vartheta_r},
 &r\ne2\text{ or }s\le2,\\[3pt]
 \displaystyle\frac{(\log n)^{1-1/s}}{\sqrt n},&r=2<s.
 \end{cases}
\end{equation}
The three Bohr-radius assertions are proved together in
Theorem~\ref{thm:v3-cumulative-bohr} below. They are consequences
of the sharp homogeneous estimates, but are not formally identical
to the corresponding unconditionality bounds.

\medskip
\noindent\textbf{Organization.}
Section~\ref{sec:prelim} recalls the lattice estimates from Part~I that we need for the passage from squarefree polynomials to general degree and support restrictions. Section~\ref{sec:geometry} verifies their geometric hypotheses on Lorentz balls and proves the squarefree Gaussian lower estimate. Two coefficient-majorant arguments then treat full homogeneous polynomials in the noncritical range. On the critical line we obtain the projection bounds from linear Lorentz geometry, a multiplicative estimate for rearrangement ranks, and averaging over monomial types. A Gaussian lower bound and an upper bound using minimax, analytic hypercontractivity, and radial measures give the unconditionality estimates. Section~\ref{sec:consequences} brings these results together for the six polynomial families and the three cumulative Bohr radii. The appendices give a quadratic argument using diagonal multipliers and a direct proof of the critical full-ball Bohr radius.

\clearpage
\tableofcontents
\clearpage

\section{Lorentz norms and lattice estimates from Part~I}\label{sec:prelim}
Throughout, the six spaces defined in Section~\ref{sec:intro} carry
the supremum norm on the unit ball of a finite-dimensional complex
Banach lattice $X=(\mathbb C^n,\|\cdot\|_X)$. For an index set
$J\subset\mathbb N_0^n$ we write $\mathcal P_J(X)$ for the span of
its monomials, and we use $\lambda$, $\operatorname{gl}$,
$\chi$ and $\chi_{\mathrm{mon}}$ with the meanings fixed above.
The convention $A\asymp^d B$ always refers to constants independent
of $n,d$, with the parameter dependence explained in the introduction.

For $1<r<\infty$ and $1\le s\le\infty$, let $z^*$ be the decreasing rearrangement
of $(|z_j|)$ and set
\[
\|z\|_{r,s}^{(0)}=\begin{cases}
\bigl(\sum_{j=1}^n j^{s/r-1}(z_j^*)^s\bigr)^{1/s},& s<\infty,\\
\sup_{1\le j\le n}j^{1/r}z_j^*,&s=\infty.
\end{cases}
\]
Unless indicated otherwise, the notation $\ell_{r,s}^n$ allows a
dimension-uniformly equivalent coordinate-symmetric Banach lattice
norm satisfying
\begin{equation}\label{eq:lorentz-equivalence}
\|z\|_{r,s}^{(0)}\le\|z\|_X\le A\|z\|_{r,s}^{(0)}
\qquad(z\in\C^n),
\end{equation}
with $A$ independent of $n$. The squarefree Gaussian arguments and
the critical radial-moment theorem also apply to nonsymmetric lattice
norms satisfying this comparison; when a permutation is used in their
proofs, the norm is transported accordingly. For $r\le s$ the first
quantity may be only a quasi-norm; this is why the equivalent lattice
norm is used for $\lambda$.
We write $r'=r/(r-1)$ and $\vartheta_r=\min\{1/r',1/2\}$.

\paragraph{Estimates for polynomial spaces on Banach lattices.}
The reductions in Part~I apply to general finite-dimensional complex Banach lattices. We recall them here so that the hypotheses to be checked for Lorentz balls are explicit. We use the operator-ideal estimates in~\cite{LocalConstants,Monograph} in the same form as in Part~I. For a finite monomial set $J$ the monomial unconditional constant has the formula
\begin{equation}\label{eq:mon-characterization}
\chi_{\mon}(\cP_J(X))=\sup_{\|P\|\le1}\sup_{z\in B_X}
\sum_{\alpha\in J}|a_\alpha z^\alpha|,
\quad P(z)=\sum_{\alpha\in J}a_\alpha z^\alpha.
\end{equation}
The ideal and comparison estimates are
\begin{align}
\lambda(F)&\le \|Q\|\lambda(E),\qquad
\gl(F)\le\|Q\|\gl(E)
&&\text{if $Q:E\to F$ is a projection},\label{eq:ideal-projection}\\
\gl(\cP_J(X))&\le\chi(\cP_J(X))\le\chi_{\mon}(\cP_J(X))
\le2^M\gl(\cP_J(X))
&&\text{if $J$ has degree at most $M$}.\label{eq:gl-chain}
\end{align}
The exponent-cap and support-degree bridges of
\cite[Theorems~2.2 and~2.4]{DegreeSupport} are recorded in the following precise form.
\begin{theorem}[Ordinary-degree bridge]\label{thm:ordinary-bridge}
For fixed $q\ge2$, with constants depending only on $q$,
\[
\gl(\cP_{d,q}(X))\le C_q^d\lambda(\cP_{d-1,q}(X)).
\]
This is \cite[Theorem~2.2]{DegreeSupport}; it applies with a constant
independent of $n,d$.
\end{theorem}
\begin{theorem}[Support-degree bridge]\label{thm:support-bridge}
For each fixed finite $q\ge2$ and $1\le d\le n$ there is $C_q\ge1$ such that
\[
\chi_{\mon}(\cP_{d,2}(X))\le
\chi_{\mon}(\cB_{d,q}(X))\le C_q^d\chi_{\mon}(\cP_{d,2}(X)).
\]
The Gordon--Lewis formulation and the support-size reduction are
\cite[Theorem~2.4]{DegreeSupport}.
\end{theorem}
\begin{lemma}[Homogeneous support-block estimate]\label{lem:hom-support-block}
There is an absolute $D\ge1$ such that, for $q\ge2$ (including $q=\infty$),
\[
\chi_{\mon}(\cP_m(X)\cap\cB_{\le d,q}(X))\le
D^m\max_{1\le k\le\min\{m,d\}}\chi_{\mon}(\cP_{k,2}(X))
\]
whenever the space on the left is nonzero; see
\cite[Lemma~4.2]{DegreeSupport}.
\end{lemma}
\begin{proposition}[Projection estimates for degree and support restrictions]\label{prop:general-upper}
Suppose that for some $1<r<\infty$ and $a\ge1$,
\begin{equation}\label{eq:geometry-G}
 z_j^*\le a j^{-1/r}\ (z\in B_X),\qquad
 \|\mathbf1_S\|_X\le a|S|^{1/r},\qquad
 \|z\|_1\le a n^{1/r'}\ (z\in B_X).
\end{equation}
Then \cite[Proposition~3.3]{DegreeSupport} gives, for fixed finite $q\ge2$,
\[
\lambda(E)\le C_{q,a}^d(n/d)^{d\vartheta_r},\quad
E\in\{\cP_{d,q}(X),\cB_{d,q}(X),\cP_{\le d,q}(X),\cB_{\le d,q}(X)\}.
\]
\end{proposition}
\begin{lemma}[Level projections]\label{lem:level-projections}
The canonical projections $\cP_{\le d,q}(X)\to\cP_{k,q}(X)$ are
contractive; the support-level projections
$\cB_{\le d,q}(X)\to\cB_{k,q}(X)$ have norm at most $C^d$,
where $C$ is numerical; see \cite[Lemma~3.5]{DegreeSupport}.
\end{lemma}
\begin{theorem}[Passage to cumulative levels]\label{thm:low-levels}
Suppose the exact-level estimates for either grading have scale $S_{n,k}$, up to factors exponential in $k$, and $\sum_{k=0}^d S_{n,k}\le C^d S_{n,d}$. Then the cumulative estimates have scale $S_{n,d}$ up to factors exponential in $d$. This is the level-decomposition argument used on $\ell_p^n$ in the proof of Theorem~3.6 of Part~I~\cite{DegreeSupport}, with the level projections of Lemma~\ref{lem:level-projections}.
\end{theorem}
\rev{For a monomial index set $J\subset\mathbb N_0^n$, the Bohr radius $K(B_X,J)$ is the supremum of the numbers $0<\rho\le1$ for which
\[
 \sum_{\alpha\in J}|a_\alpha z^\alpha|\le\|P\|_{B_X}
 \qquad(z\in\rho B_X)
\]
holds for every finite polynomial $P(z)=\sum_{\alpha\in J}a_\alpha z^\alpha$ supported in $J$. By the polynomial-testing equivalence of Part~I, this also defines the radius for bounded holomorphic functions with Taylor support in $J$, including infinite index sets. We write $K(\mathcal P_J(X))$ for the same quantity and $K(B_X)$ for $J=\mathbb N_0^n$.}
We recall two fundamental facts from
\cite[Proposition~2.28 and Theorem~2.29]{LocalConstants}.
In the homogeneous case,
\begin{equation}\label{eq:hom-bohr}
K(\cP_J(X))=\chi_{\mon}(\cP_J(X))^{-1/m},
\qquad J\subset\{|\alpha|=m\}.
\end{equation}
In the general case,
\begin{equation}\label{eq:building-blocks}
\begin{aligned}
\frac13\inf_{m\ge1}K(B_X,J\cap\{|\alpha|=m\})
&\le K(B_X,J)\\
&\le\inf_{m\ge1}K(B_X,J\cap\{|\alpha|=m\}).
\end{aligned}
\end{equation}
The empty levels in the infimum are omitted. The squarefree comparison of
\cite[Theorem~4.3]{DegreeSupport} reads
\begin{equation}\label{eq:bohr-lattice-bounds}
\frac1{3D}\min_{1\le k\le d}\chi_{\mon}(\cP_{k,2}(X))^{-1/k}
\le K(\cB_{\le d,q}(X))\le
\min_{1\le k\le d}\chi_{\mon}(\cP_{k,2}(X))^{-1/k}.
\end{equation}
\begin{proposition}[Bohr radius at fixed support size]\label{prop:exact-support-bohr}
For $1\le d\le n$ and $2\le q\le\infty$,
$K(\cB_{d,q}(X))\asymp\chi_{\mon}(\cP_{d,2}(X))^{-1/d}$
with absolute comparison constants; see
\cite[Proposition~4.1]{DegreeSupport}.
\end{proposition}

\section{The geometry of Lorentz balls}\label{sec:geometry}
We use the Lorentz norms and dimension-independent norm-equivalence convention from Section~\ref{sec:prelim}. We first verify the hypotheses of the projection estimates from Part~I (Proposition~\ref{prop:general-upper}).

The estimates $\norm z_X\le1$ imply $z_j^*\le a j^{-1/r}$ and $\norm z_1\le a n^{1/r'}$, while $\norm{\mathbf1_S}_X\le a|S|^{1/r}$, with $a$ depending only on $r,s,A$. These follow from the defining weighted sums, the monotonicity of $z^*$, and $\sum_{j\le n}j^{-1/r}\le C_r n^{1/r'}$. Thus Lorentz balls satisfy~\eqref{eq:geometry-G} uniformly in~$n$.

The noncritical estimates in the following sections extend the uniform-in-degree
$\ell_p$ theory to $\ell_{r,s}^n$. In the range $1<r<2$, $s>r$,
the matching lower squarefree estimate is not furnished by the proof
of \cite[Theorem~3.4, case C]{LocalConstants}; we therefore give a
direct Gaussian argument. At the critical line $r=2<s$, the sharp
full-ball Bohr radius will follow from the complete degree-uniform
unconditionality estimates. Appendix~\ref{sec:critical-bohr} retains
a second direct proof through radial measures.

For $1<r<2$ a direct argument is especially useful: when $s>r$,
the embedding $\ell_{r,s}^n\hookrightarrow\ell_r^n$ costs a factor
depending on $n$, and does not give the desired squarefree lower bound.
The following estimate depends only on the geometry of the lattice ball
and treats all Lorentz fine indices $s$ uniformly.

\begin{lemma}[Gaussian squarefree lower bound]\label{lem:lorentz-gaussian}
Let $X=(\C^n,\norm\cdot_X)$ be a complex Banach lattice. Suppose that,
for some $1<r<2$ and $a\ge1$, its positive unit ball satisfies
\[
 z_j^*\le a j^{-1/r}\quad(1\le j\le n),\qquad
 \norm{\mathbf1_S}_X\le a|S|^{1/r}\quad(S\subset[n]).
\]
Then, uniformly for $1\le m\le n$,
\begin{equation}\label{eq:lorentz-gaussian-lower}
 \chi_{\mon}(\cP_{m,2}(X))\ge
 c_{r,a}^{\,m}\left(\frac nm\right)^{(m-1)/r'},
\end{equation}
where $c_{r,a}>0$ depends only on $r,a$. The indicator-vector bound is used only for $S=[n]$, and no bound on $\norm z_1$ is assumed; in particular, the third condition in~\eqref{eq:geometry-G} is not needed for this lemma.
\end{lemma}
\begin{proof}
The case $m=1$ is immediate. Fix $2\le m\le n$ and write
$e_k(x)=\sum_{|S|=k}\prod_{j\in S}x_j$. Put
\[
 M_k(X)=\sup_{z\in B_X}e_k((|z_j|^2)_{j=1}^n),
 \qquad
 w_G(X)=\mathbb E\sup_{z\in B_X}
       \operatorname{Re}\sum_{j=1}^nG_jz_j,
\]
where the $G_j=g_j+ig'_j$ are independent standard complex Gaussian
variables, with $g_j,g'_j$ real standard Gaussians.
All polynomial norms in this proof are supremum norms over the unit ball $B_X$. We first establish
\begin{equation}\label{eq:lorentz-gaussian-ingredients}
 M_k(X)\le C_{r,a}^{\,k}k^{-2k/r}\quad(k\ge1),
 \qquad w_G(X)\le C_{r,a}n^{1/r'}.
\end{equation}
For the first estimate, rearrangement and the hypothesis give
$M_k(X)\le a^{2k}e_k((j^{-2/r})_{j\ge1})$.
For $\rho=2/r>1$ and $t>0$, the generating product satisfies
\[
 t^ke_k((j^{-\rho})_{j\ge1})
 \le\prod_{j\ge1}(1+tj^{-\rho})
 \le\exp\left(\int_0^\infty\log(1+tx^{-\rho})\,dx\right)
 =\exp(C_\rho t^{1/\rho}).
\]
Taking $t=(\rho k/C_\rho)^\rho$ gives the first bound.
For the second, let $G_1^*\ge\cdots\ge G_n^*$ be the decreasing
rearrangement of $(|G_j|)$. The Hardy--Littlewood rearrangement inequality and the coordinate decay hypothesis yield
\[
 w_G(X)\le a\sum_{j=1}^n j^{-1/r}\,\mathbb EG_j^*.
\]
The Gaussian tail and a union bound over $j$-element subsets give
$\mathbb EG_j^*\le C\sqrt{\log(en/j)}$; hence comparison with the
integral on $(0,1]$ yields
\[
 \sum_{j=1}^n j^{-1/r}\sqrt{\log(en/j)}
 \le C_r n^{1/r'},
\]
which proves~\eqref{eq:lorentz-gaussian-ingredients}.

For any family $\mathcal A\subset\binom{[n]}m$ consider
$F(z)=(z_S)_{S\in\mathcal A}$, where $z_S=\prod_{j\in S}z_j$.
Cauchy--Schwarz in each derivative gives, for $z\in B_X$,
\[
 \norm{DF(z)h}_2^2
 \le m\sum_{j=1}^n|h_j|^2
          \sum_{\substack{S\in\mathcal A\\j\in S}}|z_{S\setminus\{j\}}|^2
 \le mM_{m-1}(X)\norm h_2^2.
\]
The convexity of $B_X$ therefore makes $F$ Lipschitz, in the
Euclidean norm, with constant $L=\sqrt{mM_{m-1}(X)}$.
For independent real standard Gaussians $(g_S)_{S\in\mathcal A}$,
compare the centered real Gaussian processes
\[
 U_z=\operatorname{Re}\sum_{S\in\mathcal A}g_Sz_S,
 \qquad V_z=L\operatorname{Re}\sum_{j=1}^nG_jz_j
 \quad(z\in B_X).
\]
They satisfy $\mathbb E|U_z-U_u|^2\le
\mathbb E|V_z-V_u|^2$.
The Sudakov--Fernique comparison inequality for centered Gaussian processes~\cite[Theorem~2.2.3]{AdlerTaylor}, applied first on finite nets, implies
\[
 \mathbb E\norm{\sum_{S\in\mathcal A}g_Sz_S}
 =\mathbb E\sup_{z\in B_X}U_z
 \le Lw_G(X).
\]
The displayed equality uses invariance of the ball under multiplication
by a common complex phase. Since $g_S=\eps_S|g_S|$, with independent signs
and moduli, conditional Jensen's inequality implies that some
sign choice satisfies
\begin{equation}\label{eq:lorentz-sign-bound}
 \norm{\sum_{S\in\mathcal A}\eps_Sz_S}
 \le \sqrt{\pi/2}\,Lw_G(X)
 \le C_{r,a}^{\,m}\sqrt m\,(m-1)^{-(m-1)/r}n^{1/r'}.
\end{equation}
Here the final inequality follows from~\eqref{eq:lorentz-gaussian-ingredients}.

Take $\mathcal A=\binom{[n]}m$ and the admissible flat point
$w=(a n^{1/r})^{-1}\mathbf1_{[n]}$. The unsigned polynomial has
\[
 \sum_{|S|=m}w_S=\binom nm(a n^{1/r})^{-m}
 \ge a^{-m}n^{m/r'}m^{-m}.
\]
Applying the definition of monomial unconditionality to the signs
in~\eqref{eq:lorentz-sign-bound}, we obtain
\[
 \chi_{\mon}(\cP_{m,2}(X))
 \ge C_{r,a}^{-m}
 \frac{n^{(m-1)/r'}(m-1)^{(m-1)/r}}{\sqrt m\,m^m}
 =C_{r,a}^{-m}\left(\frac nm\right)^{(m-1)/r'}
 \frac{(1-1/m)^{(m-1)/r}}{m^{3/2}}.
\]
The last factor is bounded below by $c^m$ for a numerical $c>0$.
Absorbing it into the constant proves~\eqref{eq:lorentz-gaussian-lower}.
\end{proof}

\rev{\medskip\noindent\textbf{The remaining noncritical cases.}
The same Gaussian argument also gives a direct proof of the squarefree
lower estimate for $r>2$ and $1\le s\le\infty$, and for $r=2$ and
$1\le s\le2$ (compare \cite[Theorem~3.4, cases A and B]{LocalConstants}).
Let $X$ satisfy~\eqref{eq:lorentz-equivalence}, and let $a$ be as
in~\eqref{eq:geometry-G}. If $r>2$, then
\[
 M_k(X)\le a^{2k}e_k((j^{-2/r})_{j=1}^n)
 \le\frac{(C_r a^2 n^{1-2/r})^k}{k!}.
\]
If $r=2$ and $s\le2$, then $\|z\|_2\le\|z\|_{2,s}^{(0)}$:
indeed, monotonicity of $z^*$ and
$\sum_{i\le j}i^{s/2-1}\ge j^{s/2}$ give
$\sqrt j\,z_j^*\le\|z\|_{2,s}^{(0)}$, and hence
\[
 \sum_j(z_j^*)^2
 \le \bigl(\|z\|_{2,s}^{(0)}\bigr)^{2-s}
       \sum_j j^{s/2-1}(z_j^*)^s
 = \bigl(\|z\|_{2,s}^{(0)}\bigr)^2
 \quad(z\ne0).
\]
Thus in this case $M_k(X)\le1/k!$. In both cases the Gaussian width
estimate $w_G(X)\le C_{r,a}n^{1/r'}$ proved above is still valid.
The derivative estimate, Sudakov--Fernique comparison and sign
selection up to the first inequality in~\eqref{eq:lorentz-sign-bound}
do not use $r<2$. With $2\le m\le n$, take all squarefree monomials
and evaluate their unsigned sum at $w=(a n^{1/r})^{-1}\mathbf1_{[n]}$.
The resulting lower bound is
\[
 \chi_{\mon}(\cP_{m,2}(X))
 \ge c_{r,a}^{\,m} n^{(m-1)/2}
          \frac{\sqrt{(m-1)!}}{\sqrt m\,m^m}
 \ge \widetilde c_{r,a}^{\,m}
          (n/m)^{(m-1)/2},
\]
where the last step follows from $(m-1)!\ge((m-1)/e)^{m-1}$
and absorption of a polynomial factor in $m$ into the exponential base.
The case $m=1$ is immediate. Together with Lemma~\ref{lem:lorentz-gaussian},
this proves, throughout the noncritical range,
\begin{equation}\label{eq:noncritical-squarefree-lower}
 \chi_{\mon}(\cP_{m,2}(X))\ge c_{r,s,A}^{\,m}
          (n/m)^{(m-1)\vartheta_r},\qquad 1\le m\le n.
\end{equation}
In particular, no squarefree lower estimate needs to be imported in
the noncritical part of the proof.}

\section{Full homogeneous polynomials: the weak Lorentz endpoint}
\label{sec:weak-endpoint}
We now remove the coordinate cap in the parameter range $r\le s$.
Unlike the degree-capped results above, the estimates in this section
hold for all $m,n\ge1$, without a relation between degree and dimension.
We continue to use the Lorentz quasi-ball
$B_{r,s}^{(0)}=\{z:\|z\|_{r,s}^{(0)}\le1\}$. For a bounded,
coordinatewise rotation-invariant set $B\subset\C^n$ put
\[
c_B(\alpha)=\left(\sup_{w\in B}|w^\alpha|\right)^{-1},\qquad
\widehat\lambda(\cP_J(B))=\sup_{z\in B}\sum_{\alpha\in J}c_B(\alpha)|z^\alpha|.
\]
When $B=B_X$ for a complex Banach lattice $X$, coefficient extraction,
Hahn--Banach extension and the injectivity of $\ell_\infty(B_X)$ show that
\begin{equation}\label{eq:coeff-domination}
\lambda(\cP_J(X))\le\widehat\lambda(\cP_J(B_X));
\end{equation}
this is also \cite[Theorem~16.1.3]{Monograph}.
\begin{lemma}[Exact monomial characteristic for $r\le s$]
\label{lem:weak-characteristic}
Let $1<r<\infty$, $r\le s\le\infty$, and
$\alpha\in\N_0^n$, $|\alpha|=m\ge1$. If
$\alpha_1^*\ge\cdots\ge\alpha_h^*\ge1$ are its positive exponents,
then
\[
\sup_{w\in B_{r,s}^{(0)}}|w^\alpha|
=\prod_{i=1}^h\left(\frac{\alpha_i^*}{m}\right)^{\alpha_i^*/s}
 i^{-(1/r-1/s)\alpha_i^*}.
\]
Here $1/\infty=0$. If $\theta=r/s$, then
\begin{equation}\label{eq:weak-factor-characteristic}
c_{B_{r,s}^{(0)}}(\alpha)
=c_{B_{r,r}^{(0)}}(\alpha)^\theta
 c_{B_{r,\infty}^{(0)}}(\alpha)^{1-\theta},
\quad
c_{B_{r,r}^{(0)}}(\alpha)=\prod_i(m/\alpha_i^*)^{\alpha_i^*/r},\quad
c_{B_{r,\infty}^{(0)}}(\alpha)=\prod_i i^{\alpha_i^*/r}.
\end{equation}
\end{lemma}
\begin{proof}
Only the $h$ occupied coordinates need be nonzero. By rearrangement
we may maximize $\prod_{i=1}^h w_i^{\alpha_i^*}$ over
$w_1\ge\cdots\ge w_h\ge0$. For $s=\infty$, the constraints
$w_i\le i^{-1/r}$ make the asserted value immediate. If $s<\infty$,
let $b_i=i^{s/r-1}w_i^s$. The constraint is $\sum_i b_i\le1$,
and weighted arithmetic--geometric mean gives
\[
\prod_i w_i^{\alpha_i^*}
=\prod_i b_i^{\alpha_i^*/s}i^{-(1/r-1/s)\alpha_i^*}
\le\prod_i(\alpha_i^*/m)^{\alpha_i^*/s}
 i^{-(1/r-1/s)\alpha_i^*}.
\]
Equality holds for $b_i=\alpha_i^*/m$. The corresponding
$w_i=(\alpha_i^*/m)^{1/s}i^{-(1/r-1/s)}$ are decreasing because
$s\ge r$, hence admissible. The factorization follows algebraically.
\end{proof}
\begin{lemma}[The classical $\ell_r$ endpoint]\label{lem:weak-lr}
For $1<r<\infty$ and $u\in B_{\ell_r^n}$,
\[
\sum_{|\alpha|=m}c_{\ell_r^n}(\alpha)|u^\alpha|
\le e^{m/r}\binom{n+m-1}{m}^{1/r'}.
\]
\end{lemma}
\begin{proof}
Since $m^m\le e^m m!$ and $\alpha^\alpha\ge\alpha!$,
\[
c_{\ell_r^n}(\alpha)=(m^m/\alpha^\alpha)^{1/r}
\le e^{m/r}(m!/\alpha!)^{1/r}.
\]
H\"older's inequality over the $\binom{n+m-1}{m}$ multi-indices and
the multinomial theorem yield
\[
\sum_{|\alpha|=m}(m!/\alpha!)^{1/r}|u^\alpha|
\le\left(\sum_{|\alpha|=m}(m!/\alpha!)|u|^{r\alpha}\right)^{1/r}
\binom{n+m-1}{m}^{1/r'}
=\|u\|_r^m\binom{n+m-1}{m}^{1/r'}.
\]
\end{proof}
\begin{proposition}[The weak-type endpoint]\label{prop:weak-type}
For every $1<r<\infty$ and $m,n\ge1$,
\begin{equation}\label{eq:weak-bound}
\widehat\lambda(\cP_m(B_{r,\infty}^{(0)}))
\le r'(1+r')^{m-1}\binom{n+m-1}{m}^{1/r'}.
\end{equation}
\end{proposition}
\begin{proof}
The polynomial majorant is invariant under coordinate permutations
and increasing in the moduli. Every element of the weak Lorentz ball
has $z_j^*\le j^{-1/r}$, so its supremum is attained at the decreasing
vector $z_j=j^{-1/r}$. By Lemma~\ref{lem:weak-characteristic},
\[
\widehat\lambda(\cP_m(B_{r,\infty}^{(0)}))
=\sum_{|\alpha|=m}
\left(\frac{\prod_{i=1}^{h}i^{\alpha_i^*}}
{\prod_{j=1}^{n}j^{\alpha_j}}\right)^{1/r}.
\]
Fix a support $S=\{j_1<\cdots<j_h\}\subset\{1,\ldots,n\}$.
There are exactly $\binom{m-1}{h-1}$ ordered compositions of $m$
into $h$ positive parts. By rearrangement, the contribution of
any of them satisfies
\[
\left(\frac{\prod_{i=1}^h i^{\alpha_i^*}}
{\prod_{k=1}^h j_k^{\alpha_{j_k}}}\right)^{1/r}
\le\prod_{k=1}^h\left(\frac{k}{j_k}\right)^{\alpha_k^*/r}
\le (h!)^{1/r}\prod_{k=1}^h j_k^{-1/r}.
\]
The last inequality holds because $k\le j_k$ and each
$\alpha_k^*\ge1$. Summing over supports gives the elementary
symmetric polynomial
\[
\sum_{1\le j_1<\cdots<j_h\le n}\prod_kj_k^{-1/r}
\le\frac1{h!}\left(\sum_{j=1}^n j^{-1/r}\right)^h
\le\frac{(r'n^{1/r'})^h}{h!}.
\]
Consequently, since $n^h/h!\le\binom{n+h-1}{h}
\le\binom{n+m-1}{m}$ for $h\le m$,
\begin{align*}
\widehat\lambda(\cP_m(B_{r,\infty}^{(0)}))
&\le\sum_{h=1}^{\min\{m,n\}}
\binom{m-1}{h-1}(r')^h\left(\frac{n^h}{h!}\right)^{1/r'}\\
&\le\binom{n+m-1}{m}^{1/r'}
\sum_{h=1}^{m}\binom{m-1}{h-1}(r')^h=r'(1+r')^{m-1}\binom{n+m-1}{m}^{1/r'}. \qedhere
\end{align*}
\end{proof}
\begin{theorem}[All degrees for $r\le s$]\label{thm:weak-full}
Let $1<r<\infty$, $r\le s\le\infty$, $m,n\ge1$ and
$\theta=r/s$. Then
\[
\widehat\lambda(\cP_m(B_{r,s}^{(0)}))
\le e^{\theta m/r}(1+r')^{(1-\theta)m}
\binom{n+m-1}{m}^{1/r'}
\le (1+r')^m\binom{n+m-1}{m}^{1/r'}.
\]
For $X=\ell_{r,s}^n$ satisfying \eqref{eq:lorentz-equivalence},
\[
\lambda(\cP_m(X))\le\widehat\lambda(\cP_m(B_X))
\le[A(1+r')]^m\binom{n+m-1}{m}^{1/r'}.
\]
\end{theorem}
\begin{proof}
The endpoints $s=r$ and $s=\infty$ are Lemma~\ref{lem:weak-lr}
and Proposition~\ref{prop:weak-type}. For $r<s<\infty$ let
$z_1\ge\cdots\ge z_n\ge0$ with $\|z\|_{r,s}^{(0)}\le1$,
and define
\[
u_j=z_j^{s/r}j^{(s-r)/r^2},\qquad v_j=j^{-1/r}.
\]
Then $\|u\|_r^r=\sum_jj^{s/r-1}z_j^s\le1$,
$v\in B_{r,\infty}^{(0)}$, and
$z_j=u_j^\theta v_j^{1-\theta}$. By the exact characteristic
factorization \eqref{eq:weak-factor-characteristic} and H\"older,
\begin{align*}
\sum_{|\alpha|=m}c_{B_{r,s}^{(0)}}(\alpha)z^\alpha
&=\sum_{|\alpha|=m}
\bigl(c_{\ell_r^n}(\alpha)u^\alpha\bigr)^\theta
\bigl(c_{B_{r,\infty}^{(0)}}(\alpha)v^\alpha\bigr)^{1-\theta}\\
&\le
\left(\sum_{|\alpha|=m}c_{\ell_r^n}(\alpha)u^\alpha\right)^\theta
\left(\sum_{|\alpha|=m}c_{B_{r,\infty}^{(0)}}(\alpha)v^\alpha\right)^{1-\theta}.
\end{align*}
Insert the endpoint estimates; note that $e^{1/r}\le1+r'$. For the
norm comparison, $B_X\subset B_{r,s}^{(0)}\subset A B_X$, hence
$c_{B_X}(\alpha)\le A^m c_{B_{r,s}^{(0)}}(\alpha)$ for
$|\alpha|=m$. The conclusion follows from \eqref{eq:coeff-domination}.
\end{proof}

\section{Full homogeneous polynomials: the lower fine-index range}\label{sec:low-fine-index}
The direct weak-endpoint factorization uses $s\ge r$ and cannot be
applied to $s<r$: its candidate maximizing vector is no longer
necessarily decreasing. We instead keep a one-sided monomial-characteristic
estimate, pass to the $r/s$-convexification of a weighted $\ell_1$ ball,
and use thresholds adapted to the input vector. This section contains
the full construction and its generating-function proof.

\subsection{The low fine-index coefficient-majorant problem}\label{sec:low-endpoint}
For $1<r<\infty$ and $0<s<r$, let
\[
 \|x\|_{r,s}^{(0)}=\biggl(\sum_{j=1}^n j^{s/r-1}(x_j^*)^s\biggr)^{1/s},
 \qquad B_{r,s}=\{x:\|x\|_{r,s}^{(0)}\le1\},\quad r'=\frac r{r-1}.
\]
For $s\ge1$ this is the Lorentz lattice norm in the stated parameter range, and we write $\ell_{r,s}^n=(\mathbb C^n,\|\cdot\|_{r,s}^{(0)})$; for $s<1$ we only use the quasi-ball $B_{r,s}$ and its coefficient majorant. Set
\[
 \La(m,n)=\{\alpha\in\mathbb N_0^n:|\alpha|=m\},\qquad
 M_B(\alpha)=\sup_{x\in B}|x^\alpha|,\qquad c_B(\alpha)=M_B(\alpha)^{-1}.
\]
For a finite set $J\subset\mathbb N_0^n$ let $\cP_J(B)=\operatorname{span}\{z^\alpha:\alpha\in J\}$ with the supremum norm on $B$, and
\[
 \lamh(\cP_J(B))=\sup_{z\in B}\sum_{\alpha\in J} c_B(\alpha)|z^\alpha|.
\]
We write $\cP_m$ for $J=\La(m,n)$ and $\cP_{\le m}$ for $J=\bigcup_{k\le m}\La(k,n)$; if $B$ is the unit ball of $X$ we also write $\cP_J(X)$. Whenever $B$ is the unit ball of a complex Banach lattice, coordinatewise Fourier extraction and Hahn--Banach give, for every finite $J$,
\begin{equation}\label{du:eq:maj}
 \lambda(\cP_J(B))\le\lamh(\cP_J(B)),
\end{equation}
see \cite[Theorem~2.18]{LocalConstants} and \cite[Theorem~16.1.3]{Monograph}.
We prove the stronger majorant bound directly, retaining the full coordinate-exponent range.

\begin{theorem}[Low fine-index degree-uniform majorant]\label{du:th:main}
For every $1<r<\infty$ and $0<s<r$ there exists $C(r,s)\ge1$, independent of $m,n$, such that
\begin{equation}\label{du:eq:main}
 \lamh(\cP_m(B_{r,s}))\le C(r,s)^m\binom{n+m-1}{m}^{1/r'}\qquad(m,n\ge1).
\end{equation}
For $s\ge1$ the same estimate holds for the absolute projection constant $\lambda(\cP_m(\ell_{r,s}^n))$. If $1\le s<r\le2$, the base $C(r,s)$ can be replaced by an absolute constant. In particular, if $1<r<2$ and $1\le s<r$, then for $1\le m\le n$,
\[
 \lambda(\cP_m(\ell_{r,s}^n))\le \bigl(2e\,C(r,s)\bigr)^m(n/m)^{m/r'}.
\]
\end{theorem}

\subsection{Convexification and the profile reduction}
For $\alpha\in\La(m,n)$, write $\beta=(\alpha_1^*,\ldots,\alpha_h^*)$ for its positive exponents in nonincreasing order, and define
\[
 D(\alpha)=\prod_{i=1}^h i^{\beta_i},\qquad
 \alpha^\alpha=\prod_{\alpha_j>0}\alpha_j^{\alpha_j},\qquad
 L_a(\alpha)=\#\{j:\alpha_j\ge a\}.
\]
The elementary conjugate-profile identities are
\begin{equation}\label{du:eq:conj}
 \sum_{a\ge1}L_a(\alpha)=m,\qquad
 \alpha!=\prod_{a\ge1} a^{L_a(\alpha)},\qquad
 D(\alpha)=\prod_{a\ge1}L_a(\alpha)!.
\end{equation}

\begin{lemma}[Monomial bound; only the direction needed]\label{du:lem:mono}
Put $\theta=s/r\in(0,1)$ and
\[
 U_{r,s}(\alpha)=\biggl(\prod_{i=1}^h(m/\beta_i)^{\beta_i/s}\biggr)D(\alpha)^{-(1/s-1/r)}.
\]
Then $c_{B_{r,s}}(\alpha)\le \theta^{-m/s}U_{r,s}(\alpha)$.
\end{lemma}
\begin{proof}
By rearrangement, $M_{B_{r,s}}(\alpha)$ is the supremum of $\prod_i w_i^{\beta_i}$ over $w_1\ge\cdots\ge w_h\ge0$ satisfying $\sum_i i^{\theta-1}w_i^s\le1$. It suffices to exhibit one admissible $w$. Let
\[
 \widetilde y_i=\frac1m\max_{j\ge i}(\beta_j j^{1-\theta}),\qquad y_i=\theta\,\widetilde y_i.
\]
The sequence $y$ is nonincreasing. Let $j_1<\cdots<j_k=h$ be the indices $j$ with $\beta_jj^{1-\theta}>\beta_{j'}j'^{1-\theta}$ for all $j'>j$, and put $j_0=0$. For $i$ in the block $(j_{l-1},j_l]$ the maximum defining $\widetilde y_i$ is attained at $j_l$. Thus, on a block $(i_0,i_1]=(j_{l-1},j_l]$, $m\widetilde y_i=\beta_{i_1}i_1^{1-\theta}$. Since $x\mapsto x^{\theta-1}$ is decreasing, $(i_0/i_1)^\theta\ge i_0/i_1$, and $\beta$ is nonincreasing,
\[
 \sum_{i=i_0+1}^{i_1} i^{\theta-1}\widetilde y_i
 \le \frac{\beta_{i_1} i_1^{1-\theta}}{m}\,\frac{i_1^\theta-i_0^\theta}{\theta}
 \le\frac{\beta_{i_1}(i_1-i_0)}{\theta m}
 \le\frac1{\theta m}\sum_{i=i_0+1}^{i_1}\beta_i.
\]
Summing over the blocks gives $\sum_i i^{\theta-1}y_i\le1$. Thus $w_i=y_i^{1/s}$ is admissible and $y_i\ge \theta\beta_i i^{1-\theta}/m$, so
$\prod_i w_i^{\beta_i}\ge \theta^{m/s}/U_{r,s}(\alpha)$. Taking reciprocals proves the assertion.
\end{proof}

Put $p=r/s>1$, $p'=p/(p-1)$, and introduce
\begin{equation}\label{du:eq:XiF}
 \Xi_p=\Bigl\{\xi_1\ge\cdots\ge\xi_n\ge0:\sum_{j=1}^n j^{-1/p'}\xi_j\le1\Bigr\},
 \quad
 F_m(\xi)=\sum_{\alpha\in\La(m,n)}
 \biggl(\frac{m^m}{\alpha^\alpha}\biggr)^p
 \frac{\xi^{p\alpha}}{D(\alpha)^{p-1}}.
\end{equation}

\begin{lemma}[The main reduction]\label{du:lem:reduce}
For $p=r/s$ one has
\begin{equation}\label{du:eq:reduce}
 \lamh(\cP_m(B_{r,s}))
 \le p^{m/s}\binom{n+m-1}{m}^{1/r'}
 \bigl(\sup_{\xi\in\Xi_p}F_m(\xi)\bigr)^{1/r}.
\end{equation}
\end{lemma}
\begin{proof}
The sum $\sum_\alpha c_{B_{r,s}}(\alpha)|z^\alpha|$ depends only on the moduli $|z_j|$ and is invariant under permutations of the coordinates, because $B_{r,s}$ is symmetric and hence $c_{B_{r,s}}(\alpha)$ depends only on the rearrangement $\beta$ of $\alpha$. So it suffices to consider $x\in B_{r,s}$ with $x_1\ge\cdots\ge x_n\ge0$. Put $\xi_j=x_j^s$; then $\xi\in\Xi_p$, since $s/r-1=-1/p'$. As $1/s=p/r$ and $1/s-1/r=(p-1)/r$, Lemma~\ref{du:lem:mono} gives
\[
 c_{B_{r,s}}(\alpha)|x^\alpha|
 \le p^{m/s}\Bigl[
 \bigl(m^m/\alpha^\alpha\bigr)^p D(\alpha)^{-(p-1)}\xi^{p\alpha}
 \Bigr]^{1/r}.
\]
Apply H\"older over the $\binom{n+m-1}{m}$ multi-indices.
\end{proof}

The proof is now reduced to a single estimate, with no $r,s$ left in its combinatorics:
\begin{proposition}[Weighted $\ell_1$ estimate]\label{du:prop:F}
For each $p>1$ there is $K_p\ge1$, independent of $m,n$, such that
\begin{equation}\label{du:eq:F}
 \sup_{\xi\in\Xi_p}F_m(\xi)\le K_p^m.
\end{equation}
The constants $K_p$ are bounded for $1<p\le2$.
\end{proposition}

\subsection{An adaptive-threshold lemma}
For $\xi\in\Xi_p$, let $N(t)=\#\{j:\xi_j\ge t\}$. The following facts will be used together:
\begin{equation}\label{du:eq:basic}
 \xi_j\le j^{-1/p},\quad \sum_j\xi_j^p\le1,\quad
 \int_0^\infty N(t)^{1/p}\,\dd t\le1,
\end{equation}
and, for integers $\gamma_1,\ldots,\gamma_h\ge0$ with $|\gamma|=\sum_{j=1}^h \gamma_j\ge1$,
\begin{equation}\label{du:eq:amgm}
 \prod_{j=1}^h\xi_j^{\gamma_j}
 \le\prod_{j=1}^h(\gamma_j/|\gamma|)^{\gamma_j}j^{\gamma_j/p'}.
\end{equation}
Indeed, $\xi_j\sum_{i\le j}i^{-1/p'}\le1$ and $\sum_{i\le j}i^{-1/p'}\ge j^{1/p}$; also $\xi_j^p\le j^{-1/p'}\xi_j$. The layer-cake formula gives
$\sum_j j^{-1/p'}\xi_j=\int_0^\infty\sum_{j\le N(t)}j^{-1/p'}\dd t\ge\int_0^\infty N(t)^{1/p}\dd t$.
Finally \eqref{du:eq:amgm} is weighted AM--GM applied to $j^{-1/p'}\xi_j$.

\begin{lemma}[Adaptive thresholds]\label{du:lem:threshold}
Fix $p>1$, $\xi\in\Xi_p$, and $m\ge1$. Set
\[
 C_0=2(p+1),\qquad z=(m/C_0)^p,\qquad \tau_0=m^{p-1},\qquad
 G(u)=\#\{j:2z\xi_j^p>u\}.
\]
For $1\le a\le m$ define
\begin{equation}\label{du:eq:threshold}
 \tau_a=\min\{u\ge \tau_0:G(u)\le(u/a^p)^{1/(p-1)}\},\quad
 \ell_a=(\tau_a/a^p)^{1/(p-1)},\quad \lambda_a=G(\tau_a).
\end{equation}
Then $\tau_a$ is nondecreasing, $\ell_a,\lambda_a$ are nonincreasing, and
\begin{equation}\label{du:eq:threshold-gains}
 \lambda_a\le\ell_a,\quad \ell_a\ge m/a^{p'},\qquad
 \boxed{\sum_{a=1}^m\lambda_a\le m,\quad
 \sum_{a=1}^m\ell_a\le m\left(\zeta(p')+\frac{p2^{1/p}}{C_0}\right).}
\end{equation}
\end{lemma}
\begin{proof}
Put $R_a(u)=(u/a^p)^{1/(p-1)}$, a continuous increasing function of $u$. The function $G$ is a nonincreasing, right-continuous step function, and $G(u)=0$ for $u\ge2z\xi_1^p$. Hence the set $\{u\ge\tau_0:G(u)\le R_a(u)\}$ is nonempty, upward closed, and contains its infimum; so the minimum in \eqref{du:eq:threshold} exists. Since $R_{a+1}<R_a$, these sets shrink as $a$ grows, and the $\tau_a$ are nondecreasing. The definitions give $\lambda_a\le\ell_a$ and $\ell_a\ge R_a(\tau_0)=m/a^{p'}$.

If $\tau_a>\tau_0$, then $G(u)>R_a(u)$ for $\tau_0\le u<\tau_a$. Let $u\uparrow\tau_a$: the left limit of $G$ at $\tau_a$ counts the indices with $2z\xi_j^p\ge\tau_a$, hence
\begin{equation}\label{du:eq:leftlimit}
 \#\{j:2z\xi_j^p\ge\tau_a\}\ge\ell_a.
\end{equation}
For $a<a'$, either $\tau_a=\tau_{a'}$ and $\ell_{a'}<\ell_a$, or $\tau_a<\tau_{a'}$ and \eqref{du:eq:leftlimit}, applied to $a'$, implies
$\ell_{a'}\le\#\{j:2z\xi_j^p\ge\tau_{a'}\}\le G(\tau_a)=\lambda_a\le\ell_a$. Thus $\ell_a$ is nonincreasing; so is $\lambda_a$, because $G$ is nonincreasing and $\tau_a$ nondecreasing.

The indices with $\tau_a>\tau_0$ form a final interval $a_0,\ldots,m$, possibly empty. For these indices set
$ t_a=(\tau_a/(2z))^{1/p}=a\ell_a^{1/p'}/(2z)^{1/p}$ and $t_{a_0-1}=0$; also put $\ell_{m+1}=0$.
By \eqref{du:eq:leftlimit}, $N(t_a)\ge\ell_a$. Since $N$ is nonincreasing and the $t_a$ are nondecreasing, $N(t)\ge\ell_a$ for all $t\in(t_{a-1},t_a]$. The layer-cake estimate in \eqref{du:eq:basic} and summation by parts yield
\begin{align*}
 1&\ge\sum_{a=a_0}^m(t_a-t_{a-1})\ell_a^{1/p}
 =\sum_{a=a_0}^m t_a(\ell_a^{1/p}-\ell_{a+1}^{1/p})\\
 &\ge\frac1{p(2z)^{1/p}}\sum_{a=a_0}^m a(\ell_a-\ell_{a+1})
 \ge\frac1{p(2z)^{1/p}}\sum_{a=a_0}^m\ell_a.
\end{align*}
Here we used concavity: $v^{1/p}-w^{1/p}\ge(v-w)/(p v^{1/p'})$ for $0\le w\le v$, $v>0$; the last step is $\sum_{a=a_0}^ma(\ell_a-\ell_{a+1})=(a_0-1)\ell_{a_0}+\sum_{a=a_0}^m\ell_a$.
Consequently $\sum_{\tau_a>\tau_0}\ell_a\le p(2z)^{1/p}$.

For $\tau_a=\tau_0$ we have $\lambda_a=h_0:=G(\tau_0)\le\ell_a=m/a^{p'}$. Thus, if $h_0\ge1$, at most $(m/h_0)^{1/p'}$ such indices can occur. Moreover $\xi_j^p\le j^{-1}$ implies
$h_0\le 2z/\tau_0=2m/C_0^p$. Their total $\lambda$-mass is therefore at most
$h_0^{1/p}m^{1/p'}\le 2^{1/p}m/C_0$ (the case $h_0=0$ being trivial).
Combining both parts and using $\lambda_a\le\ell_a$,
\[
 \sum_a\lambda_a\le p(2z)^{1/p}+2^{1/p}m/C_0
 =\frac{(p+1)2^{1/p}}{C_0}m\le m.
\]
Finally $\sum_{\tau_a=\tau_0}\ell_a\le m\sum_{a\ge1}a^{-p'}=m\zeta(p')$, which completes \eqref{du:eq:threshold-gains}.
\end{proof}

\subsection{The generating-function estimate}
We first give the elementary linearization that allows us to use the thresholds.
\begin{lemma}[Generating-function bound]\label{du:lem:gen}
For positive $\ell_1,\ldots,\ell_m$ put $\tau_a=a^p\ell_a^{p-1}$, and let $z>0$. Then, for every $\xi\in[0,\infty)^n$,
\begin{equation}\label{du:eq:gen}
 F_m(\xi)\le e^{pm}(m!)^p
 \exp\left((p-1)\sum_{a=1}^m\ell_a\right)
 z^{-m}\prod_{j=1}^n\Phi(z\xi_j^p),\quad
 \Phi(u)=\sum_{k=0}^m\frac{u^k}{\prod_{a=1}^k\tau_a}.
\end{equation}
\end{lemma}
\begin{proof}
Use $m^m/\alpha^\alpha\le e^m m!/\alpha!$, the conjugate-profile identities \eqref{du:eq:conj}, and
$1/L!\le e^\ell\ell^{-L}$ (the $L$-th term of the exponential series). Then each summand of $F_m$ is bounded by
\[
 e^{pm}(m!)^p e^{(p-1)\sum_a\ell_a}
 \prod_{j=1}^n\frac{\xi_j^{p\alpha_j}}{\prod_{a\le\alpha_j}\tau_a}.
\]
Insert $z^{-m}\prod_jz^{\alpha_j}=1$ and sum over all $|\alpha|=m$; allowing all $0\le\alpha_j\le m$ gives the product in \eqref{du:eq:gen}.
\end{proof}

\begin{proof}[Proof of Proposition~\ref{du:prop:F}]
Choose the thresholds of Lemma~\ref{du:lem:threshold}; they satisfy $\tau_a=a^p\ell_a^{p-1}$, so Lemma~\ref{du:lem:gen} applies. Write $u_j=z\xi_j^p$ and
\[
 m'=\sum_{a=1}^m\lambda_a\le m,\qquad
 X_j=\#\{a:2u_j>\tau_a\}.
\]
Since $\tau_a$ is nondecreasing, $\{a:2u_j>\tau_a\}=\{1,\ldots,X_j\}$, and
$\sum_j X_j=\sum_aG(\tau_a)=m'$. If $2u_j\le\tau_1$, then $u_j/\tau_a\le u_j/\tau_1\le1/2$ for all $a$, whence
$\Phi(u_j)\le1+(u_j/\tau_1)\sum_{k\ge0}2^{-k}=1+2u_j/\tau_1\le\exp(2u_j/\tau_1)$. By \eqref{du:eq:basic} and $\tau_1\ge\tau_0=m^{p-1}$, the total logarithmic contribution of these indices is at most
\[
 \frac{2z}{\tau_1}\sum_j\xi_j^p\le\frac{2z}{m^{p-1}}=\frac{2m}{C_0^p}.
\]
For $2u_j>\tau_1$ we have $X_j\ge1$. Each term of $\Phi(u_j)$ with $k\le X_j$ is at most $\prod_{a\le X_j}2u_j/\tau_a$, because $2u_j/\tau_a>1$ for $a\le X_j$; for $k>X_j$ every further factor $u_j/\tau_a$ is at most $1/2$. This geometric bound gives
\[
 \Phi(u_j)\le(X_j+2)\prod_{a\le X_j}\frac{2u_j}{\tau_a}
 \le e^{2X_j}\prod_{a\le X_j}\frac{2u_j}{\tau_a}.
\]
Because $\xi$ is nonincreasing, $\{j:2u_j>\tau_a\}=\{1,\ldots,\lambda_a\}$, and summation of both cases yields
\begin{align}\label{du:eq:cells}
 \sum_j\log\Phi(u_j)
 \le{}&\frac{2m}{C_0^p}+2m'+m'\log(2z)\notag\\
 &+\sum_{a=1}^m\left[p\sum_{j\le\lambda_a}\log\xi_j
 -p\lambda_a\log a-(p-1)\lambda_a\log\ell_a\right].
\end{align}
Terms with $\lambda_a=0$ are omitted. Define the \emph{one-monomial remainder}
\begin{equation}\label{du:eq:T}
 T(\lambda)=\sum_a\lambda_a\bigl[p\log(m/a)-(p-1)\log\lambda_a\bigr]
 +p\sum_a\sum_{j\le\lambda_a}\log\xi_j.
\end{equation}
Insert \eqref{du:eq:cells} into \eqref{du:eq:gen}. Using just $m!\le m^m$, $z=(m/C_0)^p$ and $\ell_a\ge\lambda_a$, the $m\log m$ terms cancel \emph{exactly}:
\begin{equation}\label{du:eq:assembly}
 \log F_m(\xi)\le T(\lambda)+(p-1)\sum_a\ell_a
 +m\left(p\log C_0+p+3+\frac{2}{C_0^p}\right).
\end{equation}
Indeed, the unused $m-m'$ factors contribute only $p(m-m')\log C_0$, while $2m'+m'\log2\le3m$; the summand $pm$ is the factor $e^{pm}$ in \eqref{du:eq:gen}.

To control $T$, define $\nu\in\mathbb N_0^n$ by
$\nu_j=\#\{a:\lambda_a\ge j\}$. Since $\lambda_a$ is nonincreasing, $L_a(\nu)=\lambda_a$; hence $|\nu|=m'$, and \eqref{du:eq:conj} says
\[
 \nu!=\prod_a a^{\lambda_a},\quad
 D(\nu)=\prod_a\lambda_a!,\quad
 \prod_j\xi_j^{\nu_j}=\prod_a\prod_{j\le\lambda_a}\xi_j.
\]
Moreover $\nu$ is nonincreasing in $j$, so $D(\nu)=\prod_jj^{\nu_j}$.
If $m'\ge1$, inequality \eqref{du:eq:amgm} for $\gamma=\nu$ gives $\xi^{p\nu}\le(\nu^\nu/m'^{\,m'})^pD(\nu)^{p-1}$. Together with
$\nu^\nu/\nu!\le e^{m'}$ and $\lambda_a!\le\lambda_a^{\lambda_a}$, this yields
\[
 e^{T(\lambda)}
 =\left(\frac{m^{m'}}{\nu!}\right)^p
 \xi^{p\nu}\prod_a\lambda_a^{-(p-1)\lambda_a}
 \le\left(\frac m{m'}\right)^{pm'}e^{pm'}.
\]
For $m'=0$ set $T=0$. In either case,
\begin{equation}\label{du:eq:Tbound}
 T(\lambda)\le pm'+pm'\log(m/m')\le pm+pm/e.
\end{equation}
Combine \eqref{du:eq:assembly}, \eqref{du:eq:Tbound}, and \eqref{du:eq:threshold-gains}. For example, the explicit choice
\begin{equation}\label{du:eq:K}
 \log K_p=2p+\frac pe+(p-1)\left(\zeta(p')+\frac{p2^{1/p}}{C_0}\right)
 +p\log C_0+3+\frac{2}{C_0^p},\qquad C_0=2(p+1),
\end{equation}
proves $F_m(\xi)\le K_p^m$. Since $p'\ge2$ for $1<p\le2$, the displayed expression is bounded uniformly on that interval. This proves the proposition.
\end{proof}

\begin{proof}[Proof of Theorem~\ref{du:th:main}]
Insert \eqref{du:eq:F} into \eqref{du:eq:reduce}; one may take
\[
 C(r,s)=\left(\frac rs\right)^{1/s}K_{r/s}^{1/r}.
\]
If $1\le s<r\le2$, then $1<p=r/s\le2$, $(r/s)^{1/s}\le2$, and $K_p$ is uniformly bounded. The absolute projection estimate follows from \eqref{du:eq:maj}. Finally,
$\binom{n+m-1}{m}\le(2en/m)^m$ for $1\le m\le n$, and $(2e)^{m/r'}\le(2e)^m$.
\end{proof}

\begin{remark}[Equivalent lattice norms]\label{du:rem:norms}
Let $\|\cdot\|_X$ be a lattice norm on $\mathbb C^n$ with $\|x\|_{r,s}^{(0)}\le\|x\|_X\le A\|x\|_{r,s}^{(0)}$. Then $B_X\subset B_{r,s}\subset A\,B_X$, hence $c_{B_X}(\alpha)\le A^{|\alpha|}c_{B_{r,s}}(\alpha)$ and
\[
 \lambda(\cP_m(X))\le\lamh(\cP_m(B_X))\le A^m\lamh(\cP_m(B_{r,s})).
\]
Consequently, all bounds of this section hold for $X$ with $C(r,s)$ replaced by $A\,C(r,s)$.
\end{remark}

\subsection{Cumulative ordinary degree}
\begin{corollary}[Cumulative degree]\label{du:cor:cumulative}
For $1<r<\infty$, $1\le s<r$ and $1\le m\le n$,
\[
 \lambda\bigl(\cP_{\le m}(\ell_{r,s}^n)\bigr)
 \le (m+1)C(r,s)^m\binom{n+m-1}{m}^{1/r'}
 \le (4eC(r,s))^m(n/m)^{m/r'}.
\]
\end{corollary}
\begin{proof}
By \eqref{du:eq:maj} for $J=\bigcup_{k\le m}\La(k,n)$, it suffices to bound $\lamh(\cP_{\le m}(B_{r,s}))$. The coefficient majorant is subadditive over disjoint monomial index sets, and $\lamh(\cP_0)=1$. Thus, by Theorem~\ref{du:th:main}, it is bounded by
\[
\sum_{k=0}^m C(r,s)^k\binom{n+k-1}{k}^{1/r'}.
\]
The binomial coefficients are nondecreasing in $k$ and $C(r,s)\ge1$; use $m+1\le2^m$ and $\binom{n+m-1}{m}\le(2en/m)^m$.
\end{proof}

\begin{theorem}[Noncritical Lorentz spaces with a fixed coordinate cap]
\label{thm:noncritical-capped}
Let $1<r<\infty$, $1\le s\le\infty$, with $r\ne2$ or $s\le2$, and assume
\eqref{eq:lorentz-equivalence}. For every fixed finite integer $q\ge2$ and
$1\le d\le n$, all four spaces
\[
E\in\{\cP_{d,q}(\ell_{r,s}^n),\cB_{d,q}(\ell_{r,s}^n),
\cP_{\le d,q}(\ell_{r,s}^n),\cB_{\le d,q}(\ell_{r,s}^n)\}
\]
satisfy
\[
\lambda(E)\asymp_{r,s,q,A}^{d}(n/d)^{d\vartheta_r},\qquad
\gl(E)\asymp_{r,s,q,A}^{d}\chi(E)\asymp_{r,s,q,A}^{d}
\chi_{\mon}(E)\asymp_{r,s,q,A}^{d}(n/d)^{(d-1)\vartheta_r}.
\]
For $2\le q\le\infty$, the exact-level Bohr radii are
\[
K(\cP_{d,q}(\ell_{r,s}^n))\asymp_{r,s,A}
K(\cB_{d,q}(\ell_{r,s}^n))\asymp_{r,s,A}
(d/n)^{\vartheta_r(1-1/d)},
\]
and the cumulative Bohr radii are
\[
K(\cP_{\le d,q}(\ell_{r,s}^n))\asymp_{r,s,A}
K(\cB_{\le d,q}(\ell_{r,s}^n))\asymp_{r,s,A}
\min_{1\le k\le d}(k/n)^{\vartheta_r(1-1/k)}.
\]
The projection and local-invariant assertions for support-size spaces
require fixed finite $q$; the Bohr statements also allow $q=\infty$.
\end{theorem}

\section{Noncritical local invariants and restricted Bohr radii}\label{sec:noncritical-invariants}
We now verify the full set of assertions in Theorem~\ref{thm:noncritical-capped}; the same squarefree benchmarks control both the local invariants and the Bohr radii.
\begin{proof}
\rev{We begin with the squarefree estimates directly on the complex Banach
lattice $X$ satisfying~\eqref{eq:lorentz-equivalence}. By Section~\ref{sec:geometry},
the hypotheses~\eqref{eq:geometry-G} hold with $a$ depending only on
$r,s,A$. For $d\ge2$, the squarefree inequality in Part~I~\cite[(15)]{DegreeSupport}
and Proposition~\ref{prop:general-upper} at level $d-1$ therefore give
\begin{equation}\label{eq:lorentz-squarefree}
\begin{aligned}
 \chi_{\mon}(\cP_{d,2}(X))
 &\le e(2\kappa)^d\lambda(\cP_{d-1,2}(X))\\
 &\le e(2\kappa)^d C_{2,a}^{d-1}(n/(d-1))^{(d-1)\vartheta_r}\\
 &\le C_{r,s,A}^d(n/d)^{(d-1)\vartheta_r},
\end{aligned}
\end{equation}
where $\kappa$ is the absolute squarefree-projection constant of
\cite[Theorem~2.3]{LocalConstants} and $(d/(d-1))^{d-1}\le e$.
At $d=1$ the monomial basis is $1$-unconditional. The matching
lower bound is~\eqref{eq:noncritical-squarefree-lower}. Thus the two
bounds hold uniformly for $1\le d\le n$ on the chosen Banach lattice
norm, without applying a Banach-space theorem to a Lorentz quasi-norm.}

The projection upper estimate for all four spaces is Proposition~\ref{prop:general-upper}, since the Lorentz geometry satisfies~\eqref{eq:geometry-G}. The lower estimate for $\chi_{\mon}$ follows from the squarefree monomial subbasis and the lower counterpart of~\eqref{eq:lorentz-squarefree}. The ordinary- and support-size bridges, Theorems~\ref{thm:ordinary-bridge} and~\ref{thm:support-bridge}, followed by the projection upper bound at level $d-1$, give the matching upper estimate for $\chi_{\mon}$. The comparison~\eqref{eq:gl-chain} gives the two-sided bounds for $\gl$ and $\chi$.

For $d<n$, apply the appropriate bridge at level $d+1$, the lower squarefree unconditionality estimate there, and the ideal inequality~\eqref{eq:ideal-projection}, to obtain the projection lower bound at level $d$. In the support case we also use the contractive projection of $\cB_{d,q}$ onto the ordinary-degree-$d$ squarefree part. For $d=n$ the desired lower scale is one and $\lambda\ge1$ suffices. The sum-of-levels argument of Theorem~\ref{thm:low-levels} is purely formal once the exact-level bounds and Lemma~\ref{lem:level-projections} are known, so it applies unchanged.

Finally, the two-sided squarefree unconditionality estimates, the homogeneous identity~\eqref{eq:hom-bohr}, and the lattice comparison~\eqref{eq:bohr-lattice-bounds} prove the Bohr bounds for support size and for low ordinary degree. For exact ordinary degree, it suffices to bound the full homogeneous space: monomial unconditionality is monotone under passage to a monomial subbasis, so $\chi_{\mon}(\cP_{d,q}(X))\le\chi_{\mon}(\cP_d(X))$ for every finite $q$, as well as for $q=\infty$. Lemma~\ref{lem:hom-support-block} applied to $\cP_d(X)$ gives
\[
\chi_{\mon}(\cP_d(X))\le D^d
\max_{1\le k\le d}\chi_{\mon}(\cP_{k,2}(X))
\le C_{r,s,A}^d(n/d)^{(d-1)\vartheta_r}.
\]
Every $\cP_{d,q}(X)$ contains the squarefree monomials, which give the reverse bound uniformly in $q$. Hence~\eqref{eq:hom-bohr} proves the claimed exact ordinary-degree Bohr estimate with constants independent of $q$. For exact support size use Proposition~\ref{prop:exact-support-bohr}.
\end{proof}

\begin{remark}[The full Lorentz ball when $1<r<2$]
\label{rem:lorentz-full-ball}
For $1<r<2$ and every $1\le s\le\infty$,
Theorem~\ref{thm:noncritical-capped}, applied with $d=n$ and $q=\infty$, gives
\[
 K(B_{\ell_{r,s}^n})\asymp_{r,s,A}
 \left(\frac{\log n}{n}\right)^{1/r'}\qquad(n\ge3).
\]
Indeed, $\cB_{\le n,\infty}(X)$ contains all finite polynomials in $n$ variables, and the polynomial-testing equivalence recalled in the homogeneous building-block principle identifies its radius with $K(B_X)$. In particular, the case $s>r$ closes the gap
between the two bounds recorded in
\cite[Theorem~3.22(iii)]{LocalConstants}; the new ingredient is
Lemma~\ref{lem:lorentz-gaussian}, not the cited Lorentz lower bound.
\end{remark}

\section{Critical-line projection constants: statements and geometry}\label{sec:critical-projections}
All spaces are over $\C$. Let $2<s\le\infty$, $s'=s/(s-1)\in[1,2)$, and set
\[
 \sigma=1-\frac2s=\frac2{s'}-1\in(0,1],\qquad
 \gamma=\frac\sigma2=\frac12-\frac1s,\qquad
 \ell(t)=1+\log t,\qquad H(t)=1+\log\ell(t).
\]
At $s=\infty$ the usual endpoint conventions apply. On $\C^n$ put
\[
 \norm{x}_{2,s'}=\left(\sum_{j=1}^n j^{s'/2-1}(x_j^*)^{s'}\right)^{1/s'},
 \qquad X_n=(\C^n,\norm{\cdot}_{2,s'})^*.
\]
Here $x^*$ is the decreasing rearrangement of $(\abs{x_j})$. For $s'<2$, the displayed formula defines a norm. We also write
\[
 \norm{z}^{(0)}_{2,s}=\begin{cases}
 (\sum_{j=1}^n j^{s/2-1}(z_j^*)^s)^{1/s},&s<\infty,\\
 \sup_{1\le j\le n}\sqrt j\,z_j^*,&s=\infty.
 \end{cases}
\]
The dual-norm comparison proved in Section~\ref{kr:sec:linear-inputs} gives, uniformly in $n$ and $s$,
\begin{equation}\label{kr:eq:norm-comparison}
 \norm{z}_{X_n}\le \norm{z}^{(0)}_{2,s}\le3\norm{z}_{X_n}.
\end{equation}
Coordinate restriction and insertion of zero coordinates preserve these norms, and $X_n$ is a complex Banach lattice with a $1$-symmetric basis. Define
\[
 L_s(t)=1+(2-s')\log(1+\log t),\qquad
 T_{n,d}(s)=\left(\frac{n/d}{L_s(n/d)}\right)^{d/2},\qquad
 m=\left\lfloor\frac nd\right\rfloor,
\]
for $1\le d\le n$.
Notice that $n/(2d)\le m\le n/d$ and
\begin{equation}\label{kr:eq:L-equiv}
 1+\sigma H(t)\asymp L_s(t),\qquad L_s(n/d)\le C L_s(m),
\end{equation}
with absolute constants. The first equivalence follows from $\sigma\le2-s'\le2\sigma$ and $H(t)=1+\log(1+\log t)$.

The six polynomial families and their fixed-cap conventions are
those of Section~\ref{sec:intro}. The absolute projection constant is
$\lambda(E)$. In the critical statements below, the constants are
independent of $n,d,s$ unless an explicit dependence on the fixed
support cap $q$ is indicated.

For comparison, the general tensor-polarization bound in
\cite[Theorem~13.4.1 and Corollary~13.4.2]{Monograph} gives a fixed-degree
estimate but loses factors depending superexponentially on $d$ when
translated to the $n/d$ scale. The lower-bound argument below removes precisely that loss.

\begin{theorem}[All-degree lower bound; new product-rank argument]\label{kr:thm:lower}
There is an absolute $c>0$ such that, for every $2<s\le\infty$ and $1\le d\le n$,
\begin{equation}\label{kr:eq:main-lower}
 \la\bigl(\Pcal_d(X_n)\bigr)\ge c^dT_{n,d}(s).
\end{equation}
For each finite integer $q\ge2$, the same lower bound holds for
$\Pcal_{d,q}(X_n)$, $\Pcal_{\le d,q}(X_n)$,
$\mathcal B_{d,q}(X_n)$, and $\mathcal B_{\le d,q}(X_n)$.
\end{theorem}

\begin{theorem}[All-degree upper estimates for ordinary degree]
\label{kr:thm:upper}
There is an absolute $C\ge1$ such that, for every $2<s\le\infty$,
$1\le d\le n$ and every collection $\mathcal T$ of monomial types
of total degree $d$,
\begin{equation}\label{kr:eq:type-family-upper}
 \lambda\left(\bigoplus_{\tau\in\mathcal T} E_\tau(X_n)\right)
 \le C^d T_{n,d}(s).
\end{equation}
In particular,
\begin{align}
 \la(\Pcal_d(X_n))&\le C^dT_{n,d}(s),\label{kr:eq:full-upper}\\
 \la(\Pcal_{d,q}(X_n))&\le C^dT_{n,d}(s),\label{kr:eq:cap-upper}\\
 \la(\Pcal_{\le d,q}(X_n))&\le C^dT_{n,d}(s),\label{kr:eq:inhom-upper}
\end{align}
for every finite integer $q\ge2$, with the \emph{same absolute type
of upper constant, independent of $q$}.
\end{theorem}

\begin{theorem}[Support-degree projection constants]\label{kr:thm:support}
For each finite integer $q\ge2$ there exists $C_q\ge1$ such that
for every $2<s\le\infty$ and $1\le d\le n$,
\begin{equation}\label{kr:eq:support-main}
 c^dT_{n,d}(s)\le\lambda(E)\le C_q^dT_{n,d}(s),\qquad
 E\in\{\mathcal B_{d,q}(X_n),\mathcal B_{\le d,q}(X_n)\}.
\end{equation}
The constant $c>0$ is absolute and can be chosen as in
Theorem~\ref{kr:thm:lower}; the upper constant depends only on $q$.
\end{theorem}

\begin{corollary}[Complete critical-line projection asymptotics]
\label{kr:cor:match}
For all $2<s\le\infty$, $1\le d\le n$, and finite $q\ge2$,
\[
\lambda(E)\asymp^{\,d}T_{n,d}(s)
\quad\text{for }E\in\{\Pcal_d(X_n),\Pcal_{d,q}(X_n),
\Pcal_{\le d,q}(X_n)\},
\]
with absolute constants independent of $q$, and
\[
\lambda(E)\asymp_q^{\,d}T_{n,d}(s)
\quad\text{for }E\in\{\mathcal B_{d,q}(X_n),\mathcal B_{\le d,q}(X_n)\}.
\]
The notation $\asymp_q^{\,d}$ means two comparison constants raised to
power $d$; it never hides factors such as $d^{cd}$.
\end{corollary}

\begin{remark}[Other equivalent Lorentz lattice norms]\label{kr:rem:other-norms}
Suppose $Y_n$ is endowed with a coordinate-symmetric lattice norm satisfying $\norm z^{(0)}_{2,s}\le\norm z_{Y_n}\le A\norm z^{(0)}_{2,s}$ for a constant $A$ independent of $n$. Then $B_{Y_n}\subset B_{X_n}\subset3A B_{Y_n}$ by \eqref{kr:eq:norm-comparison}; hence the identity between the corresponding $d$-homogeneous polynomial spaces has distortion at most $(3A)^d$. All the homogeneous estimates in the preceding theorems remain valid with $c$ and $C$ replaced by constants depending on $A$. For the inhomogeneous ordinary-degree families, the distortion can be
bounded by $(d+1)(3A)^d$ after projecting to homogeneous components.
For the support-degree spaces $\mathcal B_{d,q}$ and
$\mathcal B_{\le d,q}$ the maximal ordinary degree is
$(q-1)d$, so the corresponding bound is instead
$((q-1)d+1)(3A)^{(q-1)d}$. This is $C_{q,A}^d$ for fixed
finite $q$, but not with a base independent of $q$.
\end{remark}

\section{Linear Lorentz inputs}\label{kr:sec:linear-inputs}
\subsection{The dual-norm comparison}
We recall a direct proof of \eqref{kr:eq:norm-comparison}, so that the
uniformity in $s$ is explicit. In this paragraph write
$p=s'\in[1,2)$ and $r=p'=s\in(2,\infty]$.
For decreasing nonnegative $z=(z_j)$ and
$\mu(\{j\})=1/j$ we have
\[
 \norm z^{(0)}_{2,r}=\norm{(\sqrt j\,z_j)_{j=1}^n}_{L^r(\mu)}.
\]
Rearrangement and H\"older yield
$\norm z_{X_n}\le\norm z^{(0)}_{2,r}$.
For the reverse inequality, let $t_j\ge0$ and put
$v_i=\sum_{k=i}^nt_k/k^{3/2}$. Then $v$ is decreasing, and
\[
 \sum_{k=1}^n\frac{\sqrt{k}\,z_k\,t_k}{k}
 \le\sum_{i=1}^n z_iv_i
 \le\norm z_{X_n}\norm v_{2,p},
\]
since $\sum_{i\le k}z_i\ge kz_k$. The operator
$t\mapsto(\sqrt i\,v_i)_i$ on $L^p(\mu)$ has kernel
$K(i,k)=\sqrt{i/k}\,\mathbf1_{i\le k}$. Its row sums and
weighted column sums satisfy
\[
\sup_i\sum_{k\ge i}\frac{K(i,k)}k\le3,
\qquad
\sup_k\sum_{i\le k}\frac{K(i,k)}i\le2.
\]
By the $L^1$ and $L^\infty$ bounds, followed by interpolation, its
$L^p(\mu)$ norm is at most $3$. Hence
$\norm v_{2,p}\le3\norm t_{L^p(\mu)}$. Duality in the
weighted sequence spaces gives
$\norm z^{(0)}_{2,r}\le3\norm z_{X_n}$, including $p=1$.
This proves \eqref{kr:eq:norm-comparison} without invoking a
non-uniform finite-dimensional norm equivalence.

\subsection{The weighted permutation input}
For the dual model above, the linear estimate~\eqref{eq:linear-motivation} reads
\begin{equation}\label{kr:eq:linear}
 \la(X_m^*)\asymp\left(\frac m{L_s(m)}\right)^{1/2}
\end{equation}
with absolute comparison constants, uniformly for $s\in(2,\infty]$.
The proof in arbitrary degree uses a weighted estimate for permutation averages. For $x,y\in\C^m$ put
\[
 \mathcal A_m(x,y)=\E_{\pi\in S_m}\left(\sum_{i=1}^m\abs{x_i y_{\pi(i)}}^2\right)^{1/2}.
\]
Choose the vector $a=a^{(m,s)}$ with coordinates
\begin{equation}\label{kr:eq:a}
 a_j=m^{-1/2}+j^{-1/2}\bigl[H(m)\ell(m/j)\bigr]^{-1/s},\qquad 1\le j\le m.
\end{equation}
The endpoint exponent $1/s=0$ when $s=\infty$.

\begin{lemma}[Weighted lower permutation estimate]\label{kr:lem:weighted-lower}
There is an absolute constant $C_0$ such that $\norm{a}_{X_m}\le2$ and, for all $x\in\C^m$,
\begin{equation}\label{kr:eq:weighted-lower}
 \sum_{i=1}^m(x_i^*)^2\ell(i)^\sigma\le C_0D_m\,m\mathcal A_m(x,a)^2,
 \qquad D_m=1+\sigma H(m)^{1-\sigma}.
\end{equation}
\end{lemma}
\begin{proof}
For the norm bound, split $a=b+c$ into
$b_j=m^{-1/2}$ and
$c_j=j^{-1/2}[H(m)\ell(m/j)]^{-1/s}$.
Both have $\norm{\cdot}^{(0)}_{2,s}$ at most $1$: for $b$ this
follows from $\sum_{j\le m}j^{s/2-1}\le m^{s/2}$,
and for $c$ from
\[
\norm c^{(0)\,s}_{2,s}
 =\frac1{H(m)}\sum_{j=1}^m\frac1{j\ell(m/j)}\le1
\]
(the weak-$\ell_2$ endpoint is immediate). Thus
$\norm a_{X_m}\le\norm a^{(0)}_{2,s}\le2$.
The last estimate may use the triangle inequality in the weighted
$\ell_s$ norm: both summands $b$ and $c$ of $a$ are nonincreasing,
so their decreasing rearrangement remains the given coordinate order.
No triangle inequality for an arbitrary Lorentz quasi-norm is used.

For the weighted inequality, fix $x$ and write
$\bigl(x_i^*\bigr)^2=\sum_{k=i}^mc_k$ with
$c_k=(x_k^*)^2-(x_{k+1}^*)^2\ge0$ and $x_{m+1}^*=0$.
Let $Y_k(\pi)=\sum_{i=1}^ka_{\pi(i)}^2$. Reverse Minkowski
in the quasi-Banach space $L^{1/2}(S_m)$ gives
\[
\mathcal A_m(x,a)^2
 =\left(\E_\pi\sqrt{\sum_k c_kY_k(\pi)}\right)^2
 \ge\sum_{k=1}^mc_k\left(\E_\pi\sqrt{Y_k(\pi)}\right)^2.
\]
It is therefore enough to prove the desired inequality for
$\mathbf1_{[1,k]}$ uniformly in $k$.

Fix $1\le k\le m$ and let $S=\pi([1,k])$, a uniformly random
$k$-subset of $[m]$. Put
\[
 b_j=\frac{H(m)^{-(1-\sigma)}}{j\ell(m/j)^{1-\sigma}},
 \qquad \Sigma_k=\sum_{j\ge\lceil m/k\rceil} b_j,
 \qquad Z=\sum_{\substack{j\in S\\j\ge\lceil m/k\rceil}}b_j.
\]
Since $a_j^2\ge m^{-1}+b_j$, we have
$Y_k\ge k/m+Z=:Y$. Moreover,
$\E Z=(k/m)\Sigma_k$. For $j\ge m/k$,
$b_j\le 1/j\le k/m$. The inclusion indicators of a random
$k$-subset have nonpositive pairwise covariances, whence
\[
\operatorname{Var}(Z)\le\frac{k}{m}\sum_{j\ge\lceil m/k\rceil}b_j^2
 \le\left(\frac{k}{m}\right)^2\Sigma_k.
\]
It follows that
$\E Y^2\le\tfrac54(\E Y)^2$. By H\"older,
\[
 (\E\sqrt Y)^2\ge\frac{(\E Y)^3}{\E Y^2}
 \ge\tfrac45\E Y,
 \qquad m\mathcal A_m(\mathbf1_{[1,k]},a)^2
 \ge\tfrac45 k(1+\Sigma_k).
\]
For $k\ge2$, the decreasing integrand and
$\lceil m/k\rceil\le2m/k$ give
\[
\Sigma_k\ge H(m)^{-(1-\sigma)}
 \int_{2m/k}^{m}\frac{dt}{t\ell(m/t)^{1-\sigma}}
 =H(m)^{-(1-\sigma)}\frac{\ell(k/2)^\sigma-1}{\sigma}.
\]
Since $D_m\ge1$ and $D_m\ge\sigma H(m)^{1-\sigma}$,
we have $D_m(1+\Sigma_k)\ge\ell(k/2)^\sigma
\ge\tfrac12\ell(k)^\sigma$. Consequently,
\[
 \sum_{i=1}^k\ell(i)^\sigma\le k\ell(k)^\sigma
 \le2kD_m(1+\Sigma_k)
 \le\tfrac52D_m\,m\mathcal A_m(\mathbf1_{[1,k]},a)^2.
\]
The case $k=1$ follows from $a_j^2\ge m^{-1}$.
Summing against the coefficients $c_k$ proves
\eqref{kr:eq:weighted-lower}, for example with $C_0=5/2$.
\end{proof}

Define a symmetric lattice norm on $\C^m$ by
\begin{equation}\label{kr:eq:nu}
 \nu(x)=\sqrt m\,\mathcal A_m(x,a).
\end{equation}
The coordinates of $a$ are positive, so $\nu$ is a genuine norm. Its dual norm is $\nu^*$.

\begin{lemma}[Weighted dual estimate]\label{kr:lem:dual}
For every $v\in\C^m$,
\begin{equation}\label{kr:eq:nu-star}
 \nu^*(v)^2\le C_0D_m\sum_{i=1}^m\frac{(v_i^*)^2}{\ell(i)^\sigma}.
\end{equation}
\end{lemma}
\begin{proof}
The rearrangement inequality and weighted Cauchy--Schwarz give
\[
 \abs{\ip{x}{v}}\le\sum_i x_i^*v_i^*
 \le\left(\sum_i(x_i^*)^2\ell(i)^\sigma\right)^{1/2}
 \left(\sum_i\frac{(v_i^*)^2}{\ell(i)^\sigma}\right)^{1/2}.
\]
Apply \eqref{kr:eq:weighted-lower} to the first factor and take the supremum over $\nu(x)\le1$.
\end{proof}

\section{A multiplicative rank estimate}
The following elementary fact is the new ingredient that removes the $\log d$-loss in the lower bound.
\begin{lemma}[Multiplicative rearrangement-rank inequality]\label{kr:lem:ranks}
Let $d,m\ge1$, and partition $\{1,\ldots,dm\}$ into $d$ disjoint blocks of size $m$. Write the ranks in block $k$ in increasing order as
\[
 1\le I_{k,1}<\cdots<I_{k,m}\le dm.
\]
Let $b_1\ge\cdots\ge b_m\ge0$, and put $B=\sum_{i=1}^m b_i/i$. Then
\begin{equation}\label{kr:eq:rank-lemma}
 \prod_{k=1}^d\left(\sum_{i=1}^m\frac{b_i}{I_{k,i}}\right)
 \le\left(\frac{4eB}{d}\right)^d.
\end{equation}
The assertion is trivial if $B=0$.
\end{lemma}
\begin{proof}
Assume $B>0$. In each sum split the terms at global rank $d$:
\[
 S_k=\sum_{i=1}^m\frac{b_i}{I_{k,i}}=h_k+t_k,
 \quad h_k=\sum_{I_{k,i}\le d}\frac{b_i}{I_{k,i}},\quad
 t_k=\sum_{I_{k,i}>d}\frac{b_i}{I_{k,i}}.
\]
We first claim
\begin{equation}\label{kr:eq:tail}
 \sum_{k=1}^d t_k\le B.
\end{equation}
Indeed, before the removal of the first $d$ global positions, the multiset of all numerators consists of precisely $d$ copies of each $b_i$. Therefore the $j$-th largest numerator among the remaining positions $d+1,\ldots,dm$ is no larger than $b_{\lceil j/d\rceil}$. By the rearrangement inequality,
\[
 \begin{split}
 \sum_k t_k
 &\le\sum_{j=1}^{d(m-1)}\frac{b_{\lceil j/d\rceil}}{d+j}
 =\sum_{i=1}^{m-1} b_i\sum_{j=(i-1)d+1}^{id}\frac1{d+j}\\
 &\le\sum_{i=1}^{m-1}\frac{b_i}{i}\le B,
 \end{split}
\]
since $d+j\ge id+1$ for $j\ge(i-1)d+1$.

Let $A_k$ be the set of global ranks at most $d$ assigned to block $k$; the $A_k$ form a partition of $\{1,\ldots,d\}$. Because $b_i\le b_1\le B$,
\[
 h_k\le B\sum_{j\in A_k}\frac1j.
\]
Set $u=B/d$. Using $u+h+t\le u(1+h/u)(1+t/u)$ for nonnegative $h,t$, and $1+v\le e^v$, we obtain
\[
 \begin{split}
 S_k&\le \frac Bd\left(1+\frac{dh_k}B\right)\left(1+\frac{dt_k}B\right)\\
 &\le\frac Bd\exp\left(\frac{dt_k}{B}\right)
 \prod_{j\in A_k}\left(1+\frac dj\right).
 \end{split}
\]
Multiply over $k$ and apply \eqref{kr:eq:tail}:
\[
 \prod_k S_k\le\left(\frac Bd\right)^d e^d
 \prod_{j=1}^d\left(1+\frac dj\right)
 =\left(\frac Bd\right)^d e^d\binom{2d}{d}
 \le\left(\frac{4eB}{d}\right)^d.
\]
This proves the lemma.
\end{proof}

\section{Products and lower projection estimates}
We now prove directly the product inequality, without passing through a quadratic block-sum estimate.
\begin{proposition}[Direct product estimate]\label{kr:prop:product}
There is an absolute constant $C_1$ such that, if $w=(w^{(1)},\ldots,w^{(d)})\in B_{X_{dm}}$ with blocks $w^{(k)}\in\C^m$, then
\begin{equation}\label{kr:eq:product}
 \prod_{k=1}^d\nu^*(w^{(k)})
 \le\left(\frac{C_1L_s(m)}{d}\right)^{d/2}.
\end{equation}
\end{proposition}
\begin{proof}
Fix a decreasing ordering of the $dm$ coordinate moduli of $w$, breaking ties so that each block retains its internal decreasing order. Write $w_{k,i}^*$ for the $i$-th largest modulus in block $k$, and let $I_{k,i}\in\{1,\ldots,dm\}$ be its global rank. In particular $I_{k,1}<\cdots<I_{k,m}$.

First suppose $2<s<\infty$. Put
\[
 B_k=\sum_{i=1}^m I_{k,i}^{s/2-1}(w_{k,i}^*)^s,
 \qquad S_k=\sum_{i=1}^m\frac1{I_{k,i}\ell(i)}.
\]
Since $\sigma=1-2/s$, H\"older's inequality with conjugate exponents $s/2$ and $1/\sigma$ yields
\begin{equation}\label{kr:eq:holder-product}
 \sum_{i=1}^m\frac{(w_{k,i}^*)^2}{\ell(i)^\sigma}
 \le B_k^{2/s} S_k^\sigma.
\end{equation}
By the global Lorentz norm and \eqref{kr:eq:norm-comparison},
\[
 \sum_{k=1}^d B_k=\norm{w}_{2,s}^{(0)\,s}\le3^s.
\]
Consequently,
\begin{equation}\label{kr:eq:AMGM-B}
 \prod_{k=1}^d B_k^{2/s}\le 3^{2d}d^{-2d/s}.
\end{equation}
Apply Lemma~\ref{kr:lem:ranks} with $b_i=1/\ell(i)$. Since
\[
 B=\sum_{i=1}^m\frac1{i\ell(i)}\le H(m),
\]
we obtain
\begin{equation}\label{kr:eq:S-product}
 \prod_{k=1}^d S_k^\sigma\le
 \left(\frac{4eH(m)}d\right)^{\sigma d}.
\end{equation}
Multiplying \eqref{kr:eq:holder-product} over blocks and using
$2/s+\sigma=1$, \eqref{kr:eq:AMGM-B}--\eqref{kr:eq:S-product} give
\begin{equation}\label{kr:eq:weighted-block-product}
 \prod_{k=1}^d\left(\sum_i\frac{(w_{k,i}^*)^2}{\ell(i)^\sigma}\right)
 \le\left(\frac{9(4eH(m))^\sigma}{d}\right)^d.
\end{equation}
At $s=\infty$ we have $\sigma=1$ and $\abs{w_{k,i}^*}^2\le9/I_{k,i}$ by \eqref{kr:eq:norm-comparison}; therefore \eqref{kr:eq:weighted-block-product} follows directly from Lemma~\ref{kr:lem:ranks}, with the same constant.

Now apply \eqref{kr:eq:nu-star} to each block and multiply:
\begin{equation}\label{kr:eq:almost-product}
 \prod_k\nu^*(w^{(k)})
 \le\left(\frac{C_0\,9(4e)^\sigma D_mH(m)^\sigma}{d}\right)^{d/2}.
\end{equation}
Finally, $H(m)\ge1$, $0<\sigma\le1$, and concavity imply
\[
 D_mH(m)^\sigma=H(m)^\sigma+\sigma H(m)
 \le1+\sigma(H(m)-1)+\sigma H(m)
 \le3L_s(m),
\]
where the last inequality uses $\sigma\le2-s'$. Substitute this in \eqref{kr:eq:almost-product}.
\end{proof}

We give all operator-theoretic steps in order to isolate precisely where the product estimate enters.

\begin{proof}[Proof of Theorem~\ref{kr:thm:lower}]
Fix $1\le d\le n$, let $m=\lfloor n/d\rfloor$, and use the first $dm$ coordinates split into $d$ successive blocks of size $m$. Let $M=M_{d,m}$ be the space of block-multilinear polynomials
\[
 T(z)=\sum_{i_1,\ldots,i_d=1}^m t_{i_1,\ldots,i_d}
 z_{1,i_1}\cdots z_{d,i_d},
 \qquad\norm T_M=\sup_{z\in B_{X_{dm}}}\abs{T(z)}.
\]
Its dimension is $m^d$. Independent rotations of the blocks, followed by extraction of the character $(1,\ldots,1)$ and restriction to the first $dm$ coordinates, give a norm-one projection from $\Pcal_d(X_n)$ onto $M$. The same contractive projection applies to $\Pcal_{d,q}$,
$\mathcal B_{d,q}$, $\Pcal_{\le d,q}$, and $\mathcal B_{\le d,q}$,
since all four spaces contain $M$; for the inhomogeneous cases first extract
the $d$-homogeneous component contractively. In particular,
\begin{equation}\label{kr:eq:M-embedded}
 \la(E)\ge\la(M)
\end{equation}
for $E=\Pcal_d(X_n)$ or any of the four restricted spaces in
Theorem~\ref{kr:thm:lower}.

Let $G$ be the product of the groups of signed permutations of each block. The group acts isometrically on $M$ by change of variables. Write $a\in\C^m$ for \eqref{kr:eq:a}. The disjoint-block upper $2$-estimate for $X_{dm}$ (proved at the end of this section) and $\norm a_{X_m}\le2$ imply that
\begin{equation}\label{kr:eq:z0}
 z_0=\rho(a,\ldots,a)\in B_{X_{dm}},\qquad \rho=\frac1{C_2\sqrt d},
\end{equation}
with absolute $C_2$ (e.g. $C_2=8$). Put
\[
 \delta=\inf_{\norm T_M=1}\E_{g\in G}\abs{T(gz_0)}.
\]
Since $w\mapsto T(w)$ has norm at most $\norm T_M$ for each $w\in B_{X_{dm}}$, the definition of the absolutely $1$-summing norm gives
\[
 \delta\sum_{j=1}^N\norm{T_j}_M\le
 \E_g\sum_{j=1}^N\abs{T_j(gz_0)}
 \le\sup_{w\in B_{X_{dm}}}\sum_{j=1}^N\abs{T_j(w)},
\]
for arbitrary $T_1,\ldots,T_N\in M$. Hence $\pione(\id_M)\le\delta^{-1}$. The general trace/projection inequality
$\dim M\le\la(M)\pione(\id_M)$
(see \cite{GarlingGordon} and \cite[Chapter~13]{Monograph}) implies
\begin{equation}\label{kr:eq:trace}
 \la(M)\ge m^d\delta.
\end{equation}

For a coefficient array $T=(t_{i_1,\ldots,i_d})$, set
\[
 \mathcal A_d(T;a)=\E_{\pi_1,\ldots,\pi_d}
 \left(\sum_{i_1,\ldots,i_d=1}^m
 \abs{t_{i_1,\ldots,i_d}}^2\prod_{k=1}^d\abs{a_{\pi_k(i_k)}}^2\right)^{1/2}.
\]
Successive applications of the complex Khintchine inequality and Minkowski's inequality yield
\begin{equation}\label{kr:eq:Kh}
 \E_{g\in G}\abs{T(gz_0)}\ge c_K^d\rho^d\mathcal A_d(T;a),
\end{equation}
where $G$ is explicitly the product of the signed-permutation
groups $\{\pm1\}^m\rtimes S_m$ and $c_K=1/2$ is a valid
complex $L^1$--$L^2$ Khintchine constant (compare~\cite{Szarek}).

We also claim
\begin{equation}\label{kr:eq:Ad-injective}
 \mathcal A_d(T;a)\ge m^{-d/2}
 \sup_{\nu^*(v^{(k)})\le1\,\forall k}\abs{T(v^{(1)},\ldots,v^{(d)})}.
\end{equation}
For $d=1$ this is exactly the dual characterization of $\nu$, using $\mathcal A_1(x;a)=m^{-1/2}\nu(x)$. For the induction step, fix the first $d-1$ permutations and let
\[
 F_j=\left(\sum_{i_1,\ldots,i_{d-1}}
 \abs{t_{i_1,\ldots,i_{d-1},j}}^2
 \prod_{k<d}\abs{a_{\pi_k(i_k)}}^2\right)^{1/2}.
\]
The remaining permutation expectation equals
$\mathcal A_m(F,a)=m^{-1/2}\nu(F)$. By duality and the triangle inequality in a weighted Euclidean space,
\[
 \nu(F)=\sup_{\nu^*(v)\le1}\sum_j\abs{v_j}F_j
 \ge \sup_{\nu^*(v)\le1}
 \left(\sum_{i_1,\ldots,i_{d-1}}
 \left|\sum_jt_{i_1,\ldots,i_{d-1},j}v_j\right|^2
 \prod_{k<d}\abs{a_{\pi_k(i_k)}}^2\right)^{1/2}.
\]
Now average over the first $d-1$ permutations, interchange $\E\sup$ and $\sup\E$ in the correct direction, and apply induction. This proves \eqref{kr:eq:Ad-injective}.

For every $w=(w^{(1)},\ldots,w^{(d)})\in B_{X_{dm}}$, the multilinearity of $T$, \eqref{kr:eq:Ad-injective}, and Proposition~\ref{kr:prop:product} give
\[
 \abs{T(w)}\le m^{d/2}\mathcal A_d(T;a)
 \prod_k\nu^*(w^{(k)})
 \le\left(\frac{C_1mL_s(m)}d\right)^{d/2}\mathcal A_d(T;a).
\]
Consequently
\[
 \mathcal A_d(T;a)\ge\left(\frac d{C_1mL_s(m)}\right)^{d/2}\norm T_M.
\]
Combining with \eqref{kr:eq:Kh} and $\rho=C_2^{-1}d^{-1/2}$, we obtain
\[
 \delta\ge\left(\frac{c}{mL_s(m)}\right)^{d/2}
\]
for an absolute $c>0$. Using \eqref{kr:eq:trace},
\[
 \la(M)\ge\left(\frac{cm}{L_s(m)}\right)^{d/2}
 \ge c_1^d\left(\frac{n/d}{L_s(n/d)}\right)^{d/2},
\]
\rev{where the last inequality uses $m\ge n/(2d)$ and $L_s(m)\le L_s(n/d)$ by monotonicity.} The claim follows from \eqref{kr:eq:M-embedded}.
\end{proof}

\begin{lemma}[Upper $2$-estimate for the critical dual norm]\label{kr:lem:2-estimate}
There is an absolute constant $C_2'\le4$ such that for mutually disjoint coordinate blocks $z^{(1)},\ldots,z^{(d)}$,
\[
 \norm{(z^{(1)},\ldots,z^{(d)})}_{X_{dm}}
 \le C_2'\left(\sum_{k=1}^d\norm{z^{(k)}}_{X_m}^2\right)^{1/2}.
\]
The same holds for unequal block lengths.
\end{lemma}
\begin{proof}
For $2<s<\infty$, use the distribution function $N_z(t)=\#\{j:\abs{z_j}>t\}$ and the auxiliary functional
\[
 \Phi_s(z)=\left(\int_0^\infty t^{s-1}N_z(t)^{s/2}\,dt\right)^{1/s}.
\]
\rev{Summation by parts gives
\[
 s\Phi_s(z)^s=\sum_{j\ge1}(z_j^*)^s
          \bigl(j^{s/2}-(j-1)^{s/2}\bigr).
\]
Since $j^{s/2-1}\le j^{s/2}-(j-1)^{s/2}\le(s/2)j^{s/2-1}$,
\[
 \norm z^{(0)}_{2,s}\le s^{1/s}\Phi_s(z),\qquad
 \Phi_s(z)\le2^{-1/s}\norm z^{(0)}_{2,s}.
\]
Write $z=(z^{(1)},\ldots,z^{(d)})$. Since $N_z=\sum_k N_{z^{(k)}}$
and $s/2\ge1$, Minkowski's inequality in $L_{s/2}(t^{s-1}dt)$ gives
$\Phi_s(z)^2\le\sum_k\Phi_s(z^{(k)})^2$. By~\eqref{kr:eq:norm-comparison},
\begin{align*}
 \norm z_{X_{dm}}
 &\le\norm z^{(0)}_{2,s}
 \le s^{1/s}\left(\sum_k\Phi_s(z^{(k)})^2\right)^{1/2}\\
 &\le (s/2)^{1/s}\left(\sum_k(\norm{z^{(k)}}^{(0)}_{2,s})^2\right)^{1/2}\\
 &\le3(s/2)^{1/s}\left(\sum_k\norm{z^{(k)}}_{X_m}^2\right)^{1/2}.
\end{align*}
The maximum of $(s/2)^{1/s}$ for $s\ge2$ is $e^{1/(2e)}$,
so $C_2'\le3e^{1/(2e)}<4$. For $s=\infty$, the identity
$\norm z^{(0)}_{2,\infty}=\sup_{t>0}t\sqrt{N_z(t)}$ and
$N_z=\sum_k N_{z^{(k)}}$ give $C_2'\le3$ by the same norm comparison.
The argument does not require the block lengths to be equal.}
\end{proof}

\section{Typewise averaging and upper projection estimates}\label{kr:sec:upper}
We use the quantitative weighted permutation input, typewise orbit
averaging, and a random-rank estimate. These statements, including their
parameter dependence, are proved below. No exponent-cap factorization is
needed for the ordinary-degree upper bounds.

\subsection{Weighted permutation estimates}
The quantitative permutation estimate below is the upper-side analogue
of Lemma~\ref{kr:lem:weighted-lower}. We split the permutation matrix into two regions and estimate their contributions separately.
\begin{lemma}[Weighted permutation estimate]\label{kr:lem:weighted-upper}
For $u_j=j^{-1/2}\ell(j)^{-1/s'}$ ($1\le j\le m$) and $0<\sigma\le1$,
\begin{equation}\label{kr:eq:weighted-upper-A}
 m\mathcal A_m(u,y)^2\le\frac{C_w}{\sigma}
   \sum_{j=1}^m(y_j^*)^2\ell(m/j)^{-\sigma}
 \qquad(y\in\C^m),
\end{equation}
where $C_w$ is an absolute numerical constant. The proof below is
self-contained; in particular $C_w=56$ is admissible.
\end{lemma}
\begin{proof}
Rearrange $y$ decreasingly and split the matrix entries at
$\Omega=\{(i,j):i\le\sqrt{m/j}\}$. The triangle inequality and
Jensen's inequality imply
\[
 \mathcal A_m(u,y)\le
 \frac1m\sum_{(i,j)\in\Omega}|u_iy_j|
 +\left(\frac1m\sum_{(i,j)\notin\Omega}|u_iy_j|^2\right)^{1/2}.
\]
Writing $W=\sum_j(y_j^*)^2\ell(m/j)^{-\sigma}$, the head is at most
$2m^{-3/4}\sum_j j^{-1/4}y_j^*$, and Cauchy--Schwarz yields
\[
 \text{head}^2\le4m^{-3/2}W
 \sum_{j\le m}j^{-1/2}\ell(m/j)^\sigma\le\rev{\frac{24}{m}W}.
\]
\rev{Here $\ell(t)^\sigma\le\ell(t)$ for $t\ge1$, and the decreasing
integrand gives
\[
 \sum_{j\le m}j^{-1/2}\ell(m/j)^\sigma
 \le\sqrt m\int_0^1 x^{-1/2}(1+\log(1/x))\,dx=6\sqrt m.
\]
For the tail, put $x=\sqrt{m/j}\ge1$. Since
$u_i^2=[i\ell(i)^{1+\sigma}]^{-1}$, integral comparison yields
\[
 \sum_{i>x}u_i^2\le\frac{\ell(\lfloor x\rfloor)^{-\sigma}}{\sigma}
 \le\frac{1+2\log2}{\sigma}\ell(m/j)^{-\sigma}.
\]
The last step uses $x<2\lfloor x\rfloor$, which gives
$\ell(x^2)/\ell(\lfloor x\rfloor)\le1+2\log2$, and $0<\sigma\le1$.
Consequently $\text{tail}^2\le(1+2\log2)W/(\sigma m)$. Combining
head and tail and using $\sigma\le1$, we obtain
\[
 m\mathcal A_m(u,y)^2\le
 (\sqrt{24}+\sqrt{1+2\log2})^2\frac{W}{\sigma}
 \le56\frac{W}{\sigma},
\]
which proves the stated numerical bound.}
\end{proof}

\subsection{Averaging when the commutant is not scalar}
Write $G=\mathbb T^n\rtimes S_n$ for the group of coordinatewise phase
rotations and permutations. A \emph{type} $\tau$ is a finite multiset of positive
integers. Let $E_\tau$ denote the span of all monomials whose
positive exponents, counted with multiplicity, form $\tau$.
Different types may have different total degrees; the group preserves
each type separately.
Set
\[
 \rho(P)=\frac{\displaystyle\sup_{w\in B_{X_n}}
                   \int_G|P(gw)|\,dg}{\norm P},\qquad 0\ne P\in E_\tau\text{ for some type }\tau.
\]

\begin{proposition}[Typewise averaging]\label{kr:prop:type-averaging}
Let $F=\bigoplus_{\tau\in\mathcal T}E_\tau$, and choose a nonzero
$P_\tau\in E_\tau$ for each $\tau\in\mathcal T$. Then
\begin{equation}\label{kr:eq:type-averaging}
 \la(F)\le\sum_{\tau\in\mathcal T}\dim(E_\tau)\,\rho(P_\tau).
\end{equation}
\end{proposition}
\begin{proof}
By the classical trace-duality characterization of the
absolute projection constant
\rev{(see \cite{GarlingGordon} and \cite[Sections III.B and III.F]{Wojtaszczyk}),}
\[
 \la(F)=\sup\{|\operatorname{tr}v|:
 \pi_1(v)\le1,\ v\in\mathcal L(F)\}.
\]
Writing $T_gP=P\circ g$, average $v$ over $G$:
\[
 \widetilde v=\int_G T_g^{-1}vT_g\,dg.
\]
Then $\operatorname{tr}\widetilde v=\operatorname{tr}v$ and
$\pi_1(\widetilde v)\le\pi_1(v)$. Commutation with the torus forces
$\widetilde v$ to be diagonal in the monomial basis; commutation with
$S_n$ makes the diagonal constant on every type. Thus
$\widetilde v=\sum_\tau c_\tau\operatorname{proj}_{E_\tau}$ and
$\operatorname{tr}v=\sum_\tau c_\tau\dim E_\tau$.
For $P=P_\tau$ the definition of the $1$-summing norm, applied to
Riemann sums on $G$, gives
\[
 |c_\tau|\norm P=\int_G\norm{\widetilde vT_gP}\,dg
 \le\pi_1(\widetilde v)
 \sup_{\varphi\in B_{F^*}}\int_G|\varphi(T_gP)|\,dg.
\]
Because $F$ is isometrically included in $C(B_{X_n})$, Hahn--Banach
and the Riesz representation theorem represent each such $\varphi$
by a measure on $B_{X_n}$ of variation at most one. Hence the last
supremum does not exceed $\sup_{w\in B_{X_n}}\int_G|P(gw)|\,dg$.
It follows that $|c_\tau|\le\rho(P_\tau)$ when $\pi_1(v)\le1$.
Taking the supremum in the trace formula gives \eqref{kr:eq:type-averaging}.
\end{proof}

\subsection{Random ranks and symmetric polynomials}
The following two lemmas replace the deterministic maximum over block
partitions by a genuine expectation. Fix $m=\lfloor n/d\rfloor$, $m\ge16$,
and let $w\in B_{X_n}$. Order the coordinates by decreasing modulus,
breaking ties once and for all. For $1\le j\le m$ write
\begin{equation}\label{kr:eq:weight-f}
 f(j)=\ell(m/j)^{-\sigma},\qquad
 W(y)=\sum_{j=1}^m(y_j^*)^2f(j).
\end{equation}
Recall from \eqref{kr:eq:weighted-upper-A} that
\begin{equation}\label{kr:eq:weighted-A-repeated}
 m\mathcal A_m(u,y)^2\le\frac{C_w}{\sigma}W(y),
 \quad u_j=j^{-1/2}\ell(j)^{-1/s'}.
\end{equation}
Here and below the absolute numerical constant $56$ can be replaced
by a larger universal constant without affecting any theorem.
From \eqref{kr:eq:norm-comparison} and monotonicity of Lorentz norms,
\begin{equation}\label{kr:eq:pointwise-weight}
 (w_I^*)^2\le\frac{c_0^2}{I},\qquad c_0^2\le 14.
\end{equation}
Put
\begin{equation}\label{kr:eq:phi-def}
 \lambda_0=\lceil\log_2\ell(m)\rceil,\quad
 x(I)=\left\lceil\frac{4eI}{d}\right\rceil+\lambda_0,\quad
 \varphi(I)=\begin{cases}f(x(I)),&x(I)\le m/8,\\1,&x(I)>m/8.
 \end{cases}
\end{equation}

\begin{lemma}[Random-partition rank lemma]\label{kr:lem:random-ranks}
Throughout this lemma, rank $1$ denotes the coordinate of largest
modulus in the global decreasing rearrangement. The positions of the
auxiliary $\ell_2$-test points are disjoint from the
$\ell_1$-blocks used in the random partition; in particular the
hypotheses on $\ell_1+\ell_2$ below concern disjoint sets.

Assume $m=\lfloor n/d\rfloor\ge16$. Let $\ell_1,\ell_2\ge0$
satisfy $\ell_1m+\ell_2\le n$ and
$\ell_1+\ell_2\le d$.
For a uniform $\pi\in S_n$ let $S_1,\ldots,S_{\ell_1}$ be the images
of $\ell_1$ fixed disjoint $m$-element sets, and let
$q_1,\ldots,q_{\ell_2}$ be the images of $\ell_2$ further distinct
coordinates. Denote by $N_k(i)$ the rank of $|w_i|$ within $S_k$.
For pairwise distinct coordinates $i_1,\ldots,i_{\ell_1}$ and
$r_1,\ldots,r_{\ell_2}$, and with $I_k$ the global rank of $i_k$,
\begin{equation}\label{kr:eq:random-ranks}
 \E\left[\prod_{k=1}^{\ell_1}
   \mathbf1_{\{i_k\in S_k\}}f(N_k(i_k))
   \prod_{j=1}^{\ell_2}\mathbf1_{\{q_j=r_j\}}\right]
 \le\frac1{(n)_{\ell_2}}\left(\frac4d\right)^{\ell_1}
 \prod_{k=1}^{\ell_1}\varphi(I_k),
\end{equation}
where $(n)_j=n(n-1)\cdots(n-j+1)$ and $(n)_0=1$.
\end{lemma}
\begin{proof}
Call $k$ eligible if $x_k:=x(I_k)\le m/8$.
Because $f$ is increasing and at most one,
\[
 f(N_k(i_k))\le f(x_k)+\mathbf1_{\mathrm{bad}_k}
\]
for eligible $k$, where $\mathrm{bad}_k$ is the event that $S_k$
contains some set $R_k$ of $x_k$ coordinates with global ranks below
$I_k$. For the remaining $k$ use $f\le1$.
Expand the product over eligible indices. For any set $A$ of such
indices we claim
\begin{equation}\label{kr:eq:bad-events}
 \Pr\bigl\{q_j=r_j\ (j\le\ell_2),\quad
   i_k\in S_k\ (k\le\ell_1),\quad
   \mathrm{bad}_k\ (k\in A)\bigr\}
 \le\frac1{(n)_{\ell_2}}
       \left(\frac2d\right)^{\ell_1}
       \prod_{k\in A}2^{-x_k}.
\end{equation}
Indeed, fix candidate sets $R_k$ for $k\in A$. After conditioning
on the $\ell_2$ point assignments, the number of additional distinct
coordinates prescribed to lie in specified blocks is
$M=\ell_1+\sum_{k\in A}x_k$. Overlapping candidate rank sets, or sets conflicting with another
prescribed coordinate, contribute probability zero. For all other
configurations the conditional probability is bounded by
\[
 \frac{\prod_k(m)_{c_k}}{(n-\ell_2)_M}
 \le\left(\frac{m}{n-\ell_2-M}\right)^M
 \le\left(\frac2d\right)^M.
\]
The last step follows from $m\ge16$ and
$\ell_2+M\le(\ell_1+\ell_2)+\ell_1m/8\le d+dm/8\le n/2$.
There are at most $\binom{I_k}{x_k}\le(eI_k/x_k)^{x_k}$
choices for $R_k$; since $x_k\ge4eI_k/d$, the union bound contributes
at most $\prod_{k\in A}2^{-x_k}$. This proves
\eqref{kr:eq:bad-events}.
Now $2^{-x_k}\le 2^{-\lambda_0}\le\ell(m)^{-1}
 \le f(1)\le\varphi(I_k)$.
Summing the expansion, every eligible factor costs at most
$2\varphi(I_k)$; every noneligible one costs at most one.
Together with $(2/d)^{\ell_1}$ from \eqref{kr:eq:bad-events}, this
proves \eqref{kr:eq:random-ranks}.
\end{proof}

\begin{lemma}[Head--tail symmetric-sum estimate]\label{kr:lem:head-tail}
Set $\eta_I=(w_I^*)^2\varphi(I)$ for $1\le I\le n$.
For $0\le j\le d$,
\begin{equation}\label{kr:eq:head-tail}
 j!\,e_j(\eta_1,\ldots,\eta_n)\le4^d(C_1H(m)^\sigma)^j
\end{equation}
with an absolute $C_1$, where $e_j$ is the $j$-th elementary
symmetric polynomial ($e_0=1$).
\end{lemma}
\begin{proof}
Put $\Lambda_0=4e+1+\lambda_0$ and
\[
 g(I)=\frac1{\ell(\max\{1,(d m)/(\Lambda_0 I)\})}.
\]
Here $dm$ means the product of the degree $d$ and the block length
$m$, not a new symbol.
For $I>d$ we have $x(I)\le\Lambda_0 I/d$ and
$\varphi(I)^{1/\sigma}\le3.1\,g(I)$, also in the
noneligible case. As $g(I)/I$ is decreasing, integral comparison gives
\begin{equation}\label{kr:eq:tail-harmonic-upper}
 \sum_{I>d}\frac{g(I)}I
 \le\int_d^{dm/\Lambda_0}
        \frac{dt}{t\ell(dm/(\Lambda_0t))}
      +\int_{dm/\Lambda_0}^{n}\frac{dt}{t}
 \le\log\ell(m)+\log(2\Lambda_0)\le5H(m).
\end{equation}
The integrals with reversed limits are simply omitted, and the
same estimate holds in the resulting endpoint cases. H\"older's
inequality, together with $\norm{w}^{(0)}_{2,s}\le3$, gives
\begin{equation}\label{kr:eq:tau-tail}
 S_{\mathrm{tail}}:=\sum_{I>d}\eta_I\le9(16H(m))^\sigma
 \le144H(m)^\sigma=:S_*.
\end{equation}
For $I\le d$, by \eqref{kr:eq:pointwise-weight},
$\eta_I\le c_0^2/I\le S_*/I$. The coefficient generating
function therefore satisfies, for any $t>0$,
\[
 e_j(\eta)\le t^{-j}\prod_{I=1}^n(1+t\eta_I)
 \le t^{-j}e^{tS_{\mathrm{tail}}}\prod_{I=1}^d
       \left(1+\frac{tS_*}{I}\right).
\]
For $1\le j\le d$, take $t=j/S_*$, obtaining
\[
 e_j(\eta)\le\left(\frac{eS_*}{j}\right)^j
 \prod_{I=1}^d\left(1+\frac jI\right)
 \le\left(\frac{eS_*}{j}\right)^j
 \binom{2d}{d}.
\]
Use $j!\le j^j$ and $\binom{2d}{d}\le4^d$; the case $j=0$ is
immediate. Absorb numerical factors into $C_1$.
\end{proof}

\subsection{Exponent-profile-sensitive placement estimates}
\label{kr:subsec:profile}
For a nonincreasing exponent list $\alpha=(\alpha_1,\ldots,\alpha_h)$
with $\alpha_i\ge2$, write $E=\sum_i\alpha_i$,
$\mu_a=\#\{i:\alpha_i=a\}$, and $t=\mu_2$. For $z\in\C^N$ put
\[
 G_\alpha^{(N)}(z)=\sum_{\substack{r_1,\ldots,r_h\in[N]\\\text{pairwise distinct}}}
 \prod_{i=1}^h|z_{r_i}|^{\alpha_i},\qquad
 M_{\alpha,s}^{(0)}=\sup_{\norm v_{2,s}^{(0)}\le1}\prod_{i=1}^h|v_i|^{\alpha_i},
\]
where the latter supremum is taken in $h$ coordinates. Define
$M_\alpha(X_h)$ by the same supremum with $\norm v_{X_h}\le1$.
By \eqref{kr:eq:norm-comparison}, $M_\alpha(X_h)\ge M_{\alpha,s}^{(0)}$.
For $h=0$, use $E=0$, $G_\alpha^{(N)}=M_\alpha=1$.

\begin{lemma}[Elementary exponential bound]\label{kr:lem:power-exp}
For $y\ge0$,
\begin{equation}\label{kr:eq:power-exp}
1+\sum_{a\ge2}(y/a)^{a/2}\le e^y.
\end{equation}
\end{lemma}
\begin{proof}
For $a=2k$ we have $(y/(2k))^k\le 2^{-k}y^k/k!$.
For $a=2k+1$, arithmetic--geometric mean gives
\[
\left(\frac y{2k+1}\right)^{k+1/2}
\le\frac12\left(\frac y{2k+1}\right)^k+
\frac12\left(\frac y{2k+1}\right)^{k+1}
\le\frac{2^{-k-1}y^k}{k!}+\frac{y^{k+1}}{2(k+1)!}.
\]
The resulting coefficient of $y^j/j!$ does not exceed one
(for $j=1$, it is at most $3/4$; for $j\ge2$ it is at most
$3\cdot2^{-j-1}+1/2\le1$). Comparison with the Taylor series of
$e^y$ proves the claim.
\end{proof}
\subsubsection{The exact Lorentz monomial maximum}
\begin{lemma}\label{kr:lem:max}
Suppose $\alpha_1\ge\cdots\ge\alpha_h\ge2$ and $E=\sum_i\alpha_i$.
For $2\le s\le\infty$,
\begin{equation}\label{kr:eq:max}
 M_{\alpha,s}^{(0)}
 =\left(\prod_{i=1}^h(\alpha_i/E)^{\alpha_i/2}\right)^{2/s}
  \left(\prod_{i=1}^h i^{-\alpha_i/2}\right)^{1-2/s}.
\end{equation}
Thus $M_{\alpha,s}^{(0)}=(M_{\alpha,2})^{1-\sigma}
(M_{\alpha,\infty})^\sigma$.
\end{lemma}
\begin{proof}
The rearrangement inequality lets us consider decreasing nonnegative
$v_1\ge\cdots\ge v_h$. For $s<\infty$ put
$b_i=i^{s/2-1}v_i^s$. Under $\sum_i b_i\le1$,
\[
 \prod_i v_i^{\alpha_i}
 =\left(\prod_i b_i^{\alpha_i/s}\right)
  \prod_i i^{-(1/2-1/s)\alpha_i}
 \le\prod_i (\alpha_i/E)^{\alpha_i/s}
  \prod_i i^{-(1/2-1/s)\alpha_i}.
\]
Weighted AM--GM gives equality at $b_i=\alpha_i/E$; the resulting
$v_i=(\alpha_i/E)^{1/s}i^{1/s-1/2}$ is decreasing and therefore
admissible. For $s=\infty$, the maximizing decreasing vector is
$v_i=i^{-1/2}$. This proves the formula and both endpoints.
\end{proof}

\subsubsection{Endpoint estimates for injective placements}
\begin{lemma}[Hilbert endpoint]\label{kr:lem:hilbert}
For every $u\in B_{\ell_2^N}$ and every $\alpha_i\ge2$,
\begin{equation}\label{kr:eq:hilbert}
 G_\alpha^{(N)}(u)
 \le e^E\left(\prod_{a\ge2}\mu_a!\right)M_{\alpha,2}.
\end{equation}
\end{lemma}
\begin{proof}
The generating function
\[
 \prod_{j=1}^N\left(1+\sum_{a\ge2}z_a|u_j|^a\right)
\]
has coefficient of $\prod_a z_a^{\mu_a}$ equal to
$G_\alpha^{(N)}(u)/\prod_a\mu_a!$.
Set $z_a=(E/a)^{a/2}$. The elementary inequality
$1+\sum_{a\ge2}(y/a)^{a/2}\le e^y$ ($y\ge0$),
proved in Lemma~\ref{kr:lem:power-exp},
gives a product bounded by $\exp(E\|u\|_2^2)\le e^E$.
Coefficient extraction therefore gives
\[
 \frac{G_\alpha^{(N)}(u)}{\prod_a\mu_a!}
 \le e^E\prod_a z_a^{-\mu_a}
 =e^E\prod_i(\alpha_i/E)^{\alpha_i/2}=e^E M_{\alpha,2}.
\]
\end{proof}

\begin{lemma}[An elementary symmetric estimate]\label{kr:lem:symm}
Let $v\in B_{\ell_{2,\infty}^N}$ and $1\le r\le N$. Then
\begin{equation}\label{kr:eq:symm}
 r!\,e_r(|v_1|^2,\ldots,|v_N|^2)
 \le\bigl(4e\,\ell(eN/r)\bigr)^r.
\end{equation}
There is an absolute $C_0$ such that
$e_h(1,2^{-3/2},3^{-3/2},\ldots)\le C_0^h/(h!)^{3/2}$.
For $r>N$, the finite-variable elementary symmetric sum $e_r$
vanishes; only $r\le N$ is used in the stated estimate.
\end{lemma}
\begin{proof}
After rearrangement $|v_j|^2\le1/j$. Set
$z=r/\ell(eN/r)\le r$ and use the coefficient estimate
\[
 e_r(|v|^2)\le z^{-r}\prod_{j=1}^N(1+z/j).
\]
For $j\le r$, the product is at most
$\prod_{j=1}^r(1+r/j)=\binom{2r}{r}\le4^r$;
for $j>r$, its logarithm is at most
$z\sum_{j>r}1/j\le r$. Now use $r!\le r^r$.

For the second claim take $z=h^{3/2}$ in
$e_h(c)\le z^{-h}\prod_{j\ge1}(1+zc_j)$,
$c_j=j^{-3/2}$. For $j\le h$,
$\sum\log(1+(h/j)^{3/2})\le
 h\log2+\tfrac32\log(h^h/h!)\le C h$;
for $j>h$, $z\sum j^{-3/2}\le2h$.
Thus $e_h(c)\le e^{Ch}h^{-3h/2}\le C_0^h/(h!)^{3/2}$.
\end{proof}

\begin{lemma}[Weak-$\ell_2$ endpoint]\label{kr:lem:weak}
There is an absolute $C_1$ such that for
$v\in B_{\ell_{2,\infty}^N}$ and an exponent list
$\alpha=(\alpha_1,\ldots,\alpha_h)$ with $h\le N$ and
$\alpha_i\ge2$,
\begin{equation}\label{kr:eq:weak}
 G_\alpha^{(N)}(v)
 \le C_1^E\left(\prod_{a\ge2}\mu_a!\right)
 \begin{cases}
 \ell(eN/t)^t M_{\alpha,\infty},&t=\mu_2\ge1,\\
 M_{\alpha,\infty},&t=0.
 \end{cases}
\end{equation}
\end{lemma}
\begin{proof}
First suppose all exponents $\beta_i\ge3$, and order them
$\beta_1\ge\cdots\ge\beta_h$. We may assume
$v_j^*\le j^{-1/2}$. For an increasing rank set
$j_1<\cdots<j_h$, the rearrangement inequality shows that the
largest product over assignments of the $\beta_i$ to these ranks
is $\prod_i j_i^{-\beta_i/2}$.
The number of distinct rearrangements of the exponent word is
$h!/\prod_{a\ge3}\mu_a!$, at most the number of integer compositions
of $E_\beta=\sum\beta_i$ into $h$ parts, hence at most $2^{E_\beta}$.
Each distinct word occurs $\prod_{a\ge3}\mu_a!$ times among labeled
assignments. It follows that
\[
 G_\beta^{(N)}(v)
 \le 2^{E_\beta}\left(\prod_{a\ge3}\mu_a!\right)
 \sum_{1\le j_1<\cdots<j_h\le N}\prod_{i=1}^h j_i^{-\beta_i/2}.
\]
As $j_i\ge i$ and $\beta_i\ge3$, Lemma~\ref{kr:lem:symm} gives
\[
 \sum_{j_1<\cdots<j_h}\prod_i j_i^{-\beta_i/2}
 \le\left(\prod_i i^{-(\beta_i-3)/2}\right)
 e_h(1,2^{-3/2},\ldots)
 \le C_0^h\prod_i i^{-\beta_i/2}.
\]
The last product is $M_{\beta,\infty}$.

For general $\alpha$, separate the $t=\mu_2$ exponents equal to
$2$ from the $h$ exponents $\beta_i\ge3$. Dropping the restriction
that these two sets of placements be disjoint gives
\[
 G_\alpha^{(N)}(v)
 \le\bigl(t!e_t(|v|^2)\bigr)G_\beta^{(N)}(v).
\]
The convention for an empty $\beta$ is $G_\beta=1$ and
$M_{\beta,\infty}=1$. Since the exponents in $\beta$ precede the
squares in decreasing order,
\[
 \frac{M_{\beta,\infty}}{M_{\alpha,\infty}}
 =\frac{(h+t)!}{h!}.
\]
Multiplying the previous bounds and inserting the missing factor
$\mu_2!=t!$ leaves at most
$\binom{h+t}{t}\le2^{h+t}\le2^{E/2}$.
All numerical factors are absorbed in $C_1^E$.
\end{proof}

\subsubsection{The matched placement estimate}
\begin{proposition}[Exponent-profile-sensitive bound]\label{kr:prop:matched}
There is an absolute constant $C_2\ge1$ such that for
$2<s\le\infty$, $w\in B_{X_N}$ and each exponent list
$\alpha_i\ge2$ of length $h\le N$ and total degree $E$,
\begin{equation}\label{kr:eq:matched}
 G_\alpha^{(N)}(w)
 \le C_2^E\left(\prod_{a\ge2}\mu_a!\right) M_\alpha(X_h)
 \begin{cases}
 \ell(eN/t)^{\sigma t},&t=\mu_2\ge1,\\
 1,&t=0.
 \end{cases}
\end{equation}
Moreover, if $1\le E\le d\le n$, $m=\lfloor n/d\rfloor$, then
\begin{equation}\label{kr:eq:matched2}
 G_\alpha^{(n)}(w)
 \le C_3^d\left(\prod_{a\ge2}\mu_a!\right)
       \left(\frac{E m}{dL_s(m)}\right)^{E/2}M_\alpha(X_h)
\end{equation}
for another absolute $C_3$.
\end{proposition}
\begin{proof}
The case $s=\infty$ is Lemma~\ref{kr:lem:weak}, combined with
$\|w\|_{2,\infty}^{(0)}\le3$. Suppose $2<s<\infty$ and first let
$z$ be a nonnegative decreasing vector with $\|z\|_{2,s}^{(0)}\le1$.
Set
\[
 u_j=z_j^{s/2}j^{(s-2)/4},\qquad v_j=j^{-1/2}.
\]
Then $\|u\|_2\le1$, $\|v\|_{2,\infty}=1$ and
$z_j=u_j^{2/s}v_j^{\sigma}$. By H\"older's inequality over
all injective placements,
\[
 G_\alpha^{(N)}(z)
 \le G_\alpha^{(N)}(u)^{2/s}
       G_\alpha^{(N)}(v)^{\sigma}.
\]
Apply Lemmas~\ref{kr:lem:hilbert} and~\ref{kr:lem:weak}, followed by
Lemma~\ref{kr:lem:max}, to obtain
\[
 G_\alpha^{(N)}(z)
 \le C^E\Bigl(\prod_a\mu_a!\Bigr)
 \ell(eN/t)^{\sigma t}M_{\alpha,s}^{(0)}.
\]
Here and below the logarithmic factor is omitted when $t=0$.
For $w\in B_{X_N}$, use
$\|w\|_{2,s}^{(0)}\le3$ and
$M_\alpha(X_h)\ge M_{\alpha,s}^{(0)}$; the homogeneity of
$G_\alpha$ costs at most $3^E$. This proves \eqref{kr:eq:matched}.

For \eqref{kr:eq:matched2}, put $\eta=E/d\in(0,1]$,
$\theta=t/d\le\eta/2$, and $F=m/L_s(m)\ge1$.
The elementary inequalities $L_s(m)\le m$ and
$\ell(m)^\sigma\le C F$ hold uniformly in $m\ge1$ and $s>2$.
Indeed, with $a=\log\ell(m)\ge0$, we have
$L_s(m)=1+(2-s')a\le1+2\sigma a\le e^{2\sigma a}=\ell(m)^{2\sigma}$.
Consequently $\ell(m)^\sigma L_s(m)\le\ell(m)^{3\sigma}
\le\ell(m)^3\le C m$, where the last bound holds uniformly
for $m\ge1$, and hence $\ell(m)^\sigma\le C m/L_s(m)$.
If $t\ge1$, then $N=n<d(m+1)\le2dm$ yields
\[
 \ell(en/t)^\sigma
 \le C F\,\ell(e/\theta)^\sigma.
\]
Consequently
\[
 \ell(en/t)^{\sigma t}
 \le C^d F^t\exp\{\sigma d\theta\log\ell(e/\theta)\}
 \le C^d F^{E/2},
\]
because $\sup_{0<\theta\le1/2}\theta\log\ell(e/\theta)<\infty$.
The same bound is obvious for $t=0$.
Finally $\eta^{\eta/2}\ge e^{-1/(2e)}$, so
$F^{E/2}\le e^{d/(2e)}(\eta F)^{E/2}$.
Inserting this in \eqref{kr:eq:matched} and using $E\le d$
proves \eqref{kr:eq:matched2}.
\end{proof}

\subsection{Typewise tests and the full upper bound}
\label{kr:subsec:type-final}
For a monomial type $\tau$ of total degree $d$, write $\ell_1$ for
its multiplicity of the exponent $1$, and let
$\alpha=(\alpha_1,\ldots,\alpha_h)$ be its nonincreasing list
of exponents at least $2$. Thus $E=\sum_i\alpha_i=d-\ell_1$.
For the type with $E=0$ the squarefree estimate is treated separately.
Define
\begin{equation}\label{kr:eq:P-type}
 P_\tau(z)=\left(\prod_{k=1}^{\ell_1}
  \sum_{j=1}^m u_jz_{(k-1)m+j}\right)
  \left(\prod_{i=1}^{h}z_{\ell_1m+i}^{\alpha_i}\right),
 \qquad u_j=j^{-1/2}\ell(j)^{-1/s'}.
\end{equation}
Since $\ell_1m+h\le dm\le n$, this belongs to $E_\tau$.

\begin{proposition}[Profile-sensitive type estimate]\label{kr:prop:type-test}
If $m\ge16$ and $\sigma H(m)\ge1$, then for every monomial type
$\tau$ of degree $d$,
\begin{equation}\label{kr:eq:type-bound}
 \dim(E_\tau)\rho(P_\tau)\le
 C^d\left(\frac{m}{L_s(m)}\right)^{d/2},
\end{equation}
with an absolute constant $C$, independent of $n,d,s,\tau$.
\end{proposition}
\begin{proof}
Assume first $E>0$. We repeat the random-rank calculation explicitly,
because it is the nontrivial input from the earlier upper-bound argument.
For $w\in B_{X_n}$ let $S_1,\ldots,S_{\ell_1}$ and
$q_1,\ldots,q_{h}$ be the random images, under $G$,
of the linear blocks and the power coordinates. Put
$Y=\prod_{i=1}^{h}|w_{q_i}|^{\alpha_i}$.
Independence of the phases of the linear factors,
Cauchy--Schwarz, and \eqref{kr:eq:weighted-A-repeated} give
\begin{align}
 \E_g|P_\tau(gw)|
 &\le\E\left[\prod_{k=1}^{\ell_1}
    \mathcal A_m(u,w|_{S_k})\,Y\right]\notag\\
 &\le\left(\frac{C_w}{\sigma m}\right)^{\ell_1/2}
    \left(\E\left[\prod_{k=1}^{\ell_1}W(w|_{S_k})Y\right]\right)^{1/2}
    (\E Y)^{1/2}.\label{kr:eq:type-orbit-cs}
\end{align}
Clearly $\E Y=G_\alpha^{(n)}(w)/(n)_h$.
Expanding the $W$ factors, applying Lemma~\ref{kr:lem:random-ranks}
termwise, and then dropping the distinctness condition on the two
families of indices gives
\begin{align}
 \E\left[\prod_kW(w|_{S_k})Y\right]
 &\le\frac1{(n)_h}\left(\frac4d\right)^{\ell_1}
   \ell_1!e_{\ell_1}(\eta_1,\ldots,\eta_n)
   G_\alpha^{(n)}(w)\notag\\
 &\le\frac{4^d}{(n)_h}
       \left(\frac{4C_1H(m)^\sigma}{d}\right)^{\ell_1}
       G_\alpha^{(n)}(w),\label{kr:eq:prod-WY}
\end{align}
by Lemma~\ref{kr:lem:head-tail}. Thus
\begin{equation}\label{kr:eq:orbit-profile}
 \E_g|P_\tau(gw)|
 \le2^d\left(\frac{C H(m)^\sigma}{\sigma m d}\right)^{\ell_1/2}
       \frac{G_\alpha^{(n)}(w)}{(n)_h}.
\end{equation}

The orbit estimate \eqref{kr:eq:orbit-profile} is the key input to the norm test that follows.

For the improved norm test, choose $v\in B_{X_m}$ with
$\abs{\ip{u}{v}}=\norm u_{2,s'}$ and choose $h^{(0)}\in B_{X_h}$
with $\prod_{i=1}^h|h_i^{(0)}|^{\alpha_i}=M_\alpha(X_h)$.
Construct a point $z\in\C^n$ whose $\ell_1$ linear blocks are
$v/(4\sqrt d)$ and whose remaining $h$ specified coordinates are
$(\sqrt{E/d}/4)\,h^{(0)}$.
\emph{The complete high-power vector is treated as one block},
not as $h$ separately normalized coordinates. The unequal-block-length
version of Lemma~\ref{kr:lem:2-estimate} is applicable: the $\ell_1$
linear blocks have length $m$, while the high-power block has length $h$.
Indeed, applying Lemma~\ref{kr:lem:2-estimate} to these
$\ell_1+1$ disjoint blocks gives
\[
 \norm z_{X_n}\le4\left(\frac{\ell_1}{16d}+
 \frac{E}{16d}\right)^{1/2}=1.
\]
Thus $z\in B_{X_n}$.
We conclude that
\begin{equation}\label{kr:eq:normtest}
 \norm{P_\tau}\ge C^{-d}d^{-\ell_1/2}
 \left(\frac Ed\right)^{E/2}
 \norm u_{2,s'}^{\ell_1}M_\alpha(X_h).
\end{equation}
This is the profile-sensitive replacement for the earlier Euclidean
allocation, and it eliminates its logarithmic loss.

The dimension satisfies
$\dim E_\tau\le\binom n{\ell_1}(n)_h/\prod_{a\ge2}\mu_a!$.
Together with \eqref{kr:eq:orbit-profile}, \eqref{kr:eq:normtest}
and \eqref{kr:eq:matched2}, this yields
\begin{align*}
 \dim(E_\tau)\rho(P_\tau)
 &\le C^d\binom n{\ell_1}
 \left(\frac{H(m)^\sigma}{\sigma m}\right)^{\ell_1/2}
 \norm u_{2,s'}^{-\ell_1}
 \left(\frac dE\right)^{E/2}
 \frac{\sup_wG_\alpha^{(n)}(w)}{\prod_a\mu_a!\,M_\alpha(X_h)}\\
 &\le C^d\left(\frac m{\sigma H(m)}\right)^{\ell_1/2}
 \left(\frac m{L_s(m)}\right)^{E/2}.
\end{align*}
Here the factors $(n)_h$, $\prod_a\mu_a!$, $M_\alpha(X_h)$,
$(E/d)^{E/2}$ cancel exactly. We have used
$\binom n{\ell_1}\le C^d m^{\ell_1}$ and
$\norm u_{2,s'}^{s'}=\sum_{j\le m}(j\ell(j))^{-1}\ge H(m)/2$.
Finally $\sigma H(m)\ge L_s(m)/4$ when $\sigma H(m)\ge1$,
which proves \eqref{kr:eq:type-bound} for $E>0$.
For $E=0$, the higher-power word is empty and
$G_\alpha^{(n)}=M_\alpha(X_h)=1$. There are precisely $d$
linear blocks. \rev{Choose $v\in B_{X_m}$ with $|\langle u,v\rangle|=\|u\|_{2,s'}$. Let $z$ consist of $d$ disjoint copies of $v/(4\sqrt d)$, padded with zeros if necessary. By Lemma~\ref{kr:lem:2-estimate}, $\|z\|_{X_n}\le4(d/(16d))^{1/2}=1$. Hence
\[
 \|P_\tau\|\ge |P_\tau(z)|=(4\sqrt d)^{-d}\|u\|_{2,s'}^d.
\]
Combining this norm test with \eqref{kr:eq:orbit-profile} for the empty higher-power word and $\dim(E_\tau)=\binom nd$, the preceding linear-factor computation with $\ell_1=d$ gives}
\[
  \dim(E_\tau)\rho(P_\tau)
    \le C^d\left(\frac{m}{\sigma H(m)}\right)^{d/2}
    \le C^d\left(\frac{m}{L_s(m)}\right)^{d/2},
\]
where the last inequality uses $\sigma H(m)\ge1$. Thus the
squarefree type is covered without dividing by the absent power
degree $E$.
\end{proof}


\subsection{Ordinary-degree upper bounds with absolute constants}
\begin{proof}[Proof of Theorem~\ref{kr:thm:upper}]
If $m<16$ or $\sigma H(m)<1$, then $L_s(n/d)$ is bounded by an
absolute constant. The Kadets--Snobar theorem~\cite{KadetsSnobar}
and the dimension bound $\dim F\le\binom{n+d-1}{d}$ give
\[
 \lambda(F)\le\sqrt{\dim F}\le C^d T_{n,d}(s)
\]
for any union $F$ of types of total degree $d$.
Otherwise Proposition~\ref{kr:prop:type-test} applies to \emph{each}
monomial type, with a constant independent of its exponent profile.
There are at most $p(d)\le e^{3\sqrt d}\le C^d$ such types.
The typewise averaging principle, Proposition~\ref{kr:prop:type-averaging},
therefore yields
\[
\lambda(F)\le\sum_{\tau\in\mathcal T}\dim(E_\tau)\rho(P_\tau)
 \le C^d\left(\frac m{L_s(m)}\right)^{d/2}
 \le C^dT_{n,d}(s).
\]
This directly includes $\Pcal_d$ and $\Pcal_{d,q}$ for
\emph{every} finite integer $q\ge2$, without any cap-dependent
factorization or constant. For cumulative levels, scalar-circle
averaging gives contractive projections onto all homogeneous degrees,
so
\[
 \lambda(\Pcal_{\le d,q}(X_n))
 \le1+\sum_{k=1}^d\lambda(\Pcal_{k,q}(X_n)).
\]
Since $T_{n,k}\le e^{d/(2e)}T_{n,d}$ for $k\le d$, and
$d+1\le2^d$, the sum is at most $C^d T_{n,d}$ with
an absolute $C$ independent of $q$.
\end{proof}

\subsection{Support-degree types: proof of the new extension}
\begin{proof}[Proof of Theorem~\ref{kr:thm:support}]
The lower bounds are contained in Theorem~\ref{kr:thm:lower}.
Fix a finite integer $q\ge2$. For $q=2$ the spaces are squarefree,
so the assertion follows from Theorem~\ref{kr:thm:upper}.
We may assume $q\ge3$.
Let $\tau$ be a monomial type of support size $d$ with $a$ entries
equal to $1$ and a nonincreasing list
$\alpha=(\alpha_1,\ldots,\alpha_h)$ of entries between $2$ and $q-1$.
Thus
\[
 a+h=d,\qquad E:=\sum_{i=1}^h\alpha_i\le(q-1)h,
 \qquad t:=\#\{i:\alpha_i=2\}\le h.
\]
For $m=\lfloor n/d\rfloor$, the polynomial
\[
 P_\tau(z)=\left(\prod_{k=1}^{a}
 \sum_{j=1}^m u_jz_{(k-1)m+j}\right)
 \left(\prod_{i=1}^h z_{am+i}^{\alpha_i}\right)
\]
is well defined because $am+h\le dm\le n$.

If $m<16$ or $\sigma H(m)<1$, then $L_s(n/d)$ is absolutely
bounded and $\dim\mathcal B_{d,q}(X_n)=\binom nd(q-1)^d$.
Kadets--Snobar gives
$\lambda(\mathcal B_{d,q}(X_n))\le C_q^dT_{n,d}(s)$.
Assume henceforth $m\ge16$ and $\sigma H(m)\ge1$.
Proposition~\ref{kr:prop:type-averaging} applies to a sum of support
size-$d$ types, since it does not require identical total degrees.
The \emph{extended} random-partition Lemma~\ref{kr:lem:random-ranks}
now applies with $\ell_1=a$, $\ell_2=h$:
its hypothesis $a+h=d$ replaces the older, unnecessarily
restrictive assumption $h\le d/2$.
Consequently the orbit estimate \eqref{kr:eq:orbit-profile} remains valid
with $a$ in place of $\ell_1$ and $h$ high-power positions.

If $h\ge1$, choose a maximizer $v^{(0)}\in B_{X_h}$ of
$M_\alpha(X_h)$. \rev{For each linear block use the same $v\in B_{X_m}$ with $|\langle u,v\rangle|=\|u\|_{2,s'}$ as in Proposition~\ref{kr:prop:type-test}.} Treat \emph{all} $h$ higher-power coordinates as
\emph{one block} and scale that block by $\sqrt{h/d}/4$;
scale each of the $a$ linear blocks by $1/(4\sqrt d)$.
The unequal-block upper $2$-estimate of Lemma~\ref{kr:lem:2-estimate}
shows that the resulting point lies in $B_{X_n}$ because
$4\sqrt{(a+h)/(16d)}=1$. Therefore
\begin{equation}\label{kr:eq:support-normtest}
 \norm{P_\tau}\ge4^{-(a+E)}d^{-a/2}
 \left(\frac hd\right)^{E/2}
 \norm u_{2,s'}^{a}M_\alpha(X_h).
\end{equation}
Using
$\dim(E_\tau)\le\binom na(n)_h/\prod_{r\ge2}\mu_r!$,
\eqref{kr:eq:orbit-profile}, \eqref{kr:eq:support-normtest} and the
\emph{first} profile estimate \eqref{kr:eq:matched} (not
\eqref{kr:eq:matched2}, which assumes $E\le d$), the same linear-factor
calculation as in Proposition~\ref{kr:prop:type-test} yields
\begin{equation}\label{kr:eq:support-type-pre}
 \dim(E_\tau)\rho(P_\tau)
 \le C^{a+E}\left(\frac m{\sigma H(m)}\right)^{a/2}
 \left(\frac dh\right)^{E/2}
 \begin{cases}\ell(en/t)^{\sigma t},&t\ge1,\\1,&t=0.\end{cases}
\end{equation}
The factorials $\prod_{r\ge2}\mu_r!$, the falling factorial
$(n)_h$, and $M_\alpha(X_h)$ cancel between the dimension,
orbital estimate and norm test. The factors of $d$ from the
linear blocks also cancel. All constants incurred by raising a
quantity to degree $E$ are of the form $C^{a+E}\le C_q^d$.

The first remaining factor costs only exponentially in $d$:
\[
 \left(\frac dh\right)^{E/2}
 \le\exp\left(\frac{q-1}{2}h\log\frac dh\right)
 \le\exp\left(\frac{q-1}{2e}d\right).
\]
Put $F_m=m/L_s(m)\ge1$. Since
$L_s(m)\le\ell(m)^{2\sigma}$,
\[
 \ell(m)^{2\sigma}L_s(m)
 \le\ell(m)^{4\sigma}\le\ell(m)^4\le C m,
 \qquad \ell(m)^\sigma\le C\sqrt{F_m}.
\]
For $t\ge1$, $n<d(m+1)\le2dm$ implies
\[
 \ell(en/t)^{\sigma t}
 \le C^tF_m^{t/2}
 \exp\left\{\sigma d\frac td\log\ell(ed/t)\right\}
 \le C^dF_m^{t/2},
\]
because $\sup_{0<\theta\le1}\theta\log\ell(e/\theta)<\infty$.
For $t=0$ the estimate holds by convention.
Also, in the present regime, $\sigma H(m)\ge L_s(m)/4$.
We therefore get, since $a+t\le d$ and $F_m\ge1$,
\[
 \dim(E_\tau)\rho(P_\tau)
 \le C_q^dF_m^{(a+t)/2}
 \le C_q^dF_m^{d/2}.
\]
If $h=0$, the same assertion is the squarefree-type estimate
already proved in Proposition~\ref{kr:prop:type-test}.
There are at most $(q-1)^d$ types of support size $d$ with
all positive exponents below $q$.
Proposition~\ref{kr:prop:type-averaging} thus proves
\[
 \lambda(\mathcal B_{d,q}(X_n))
 \le C_q^d\left(\frac m{L_s(m)}\right)^{d/2}
 \le C_q^dT_{n,d}(s).
\]
Finally, the canonical support-level projections
$\mathcal B_{\le d,q}\to\mathcal B_{k,q}$ have norm at most
$(4e)^d$ by the coordinate-erasure interpolation argument
\cite[Lemma~3.5]{DegreeSupport}. Hence
\[
 \lambda(\mathcal B_{\le d,q}(X_n))
 \le(4e)^d\sum_{k=0}^d\lambda(\mathcal B_{k,q}(X_n))
 \le C_q^d T_{n,d}(s),
\]
using $T_{n,k}\le e^{d/(2e)}T_{n,d}$ for $1\le k\le d$
and the convention for the constant level $k=0$.
\end{proof}

\section{Critical unconditionality: the squarefree lower bound}
\label{sec:critical-conjecture}
The critical projection scale of Theorem~\ref{thm:six-spaces}
is governed by the double logarithm $L_s(n/d)$. For the monomial
unconditional constant, the appropriate lower scale involves the
stronger single logarithm $1+\log(n/d)$. In contrast to the earlier
squarefree estimate based on an embedding into $\ell_2^n$, this
scale can be obtained \emph{for every degree} by refining the
Gaussian argument from Lemma~\ref{lem:lorentz-gaussian}.

\begin{theorem}[Degree-uniform critical squarefree lower bound]
\label{thm:critical-squarefree-lower}
Let $2<s\le\infty$, $1\le d\le n$, and suppose that $X$ is a
complex Banach lattice whose norm satisfies
\[
 \|z\|_{2,s}^{(0)}\le\|z\|_X
 \le A\|z\|_{2,s}^{(0)}\quad(z\in\C^n),
\]
with $A\ge1$ independent of $n,d,s$. Then there exists
$c_A>0$, independent of $n,d,s$, such that
\begin{equation}\label{eq:critical-squarefree-lower}
 \chi_{\mathrm{mon}}(\mathcal P_{d,2}(X))
 \ge c_A^d\left(
     \frac{n/d}{(1+\log(n/d))^{1-2/s}}
      \right)^{(d-1)/2}.
\end{equation}
The same inequality holds for the full homogeneous and cumulative
ordinary-degree spaces, and for both exact and cumulative
support-degree spaces with any fixed finite exponent cap $q\ge2$.
The corresponding lower bounds for $\chi$ and
$\operatorname{gl}$ follow with an exponential base allowed to depend
additionally on $q$ for the support-degree spaces.
\end{theorem}
\begin{proof}
The case $d=1$ is immediate. Put
$\sigma=1-2/s\in(0,1]$ and write $e_k$ for the elementary
symmetric polynomial of degree $k$. As in the proof of
Lemma~\ref{lem:lorentz-gaussian}, set
\[
 M_k(X)=\sup_{z\in B_X}
     e_k\bigl(|z_1|^2,\ldots,|z_n|^2\bigr).
\]
We first establish the \emph{degree-sensitive estimate}
\begin{equation}\label{eq:critical-Mk-refined}
 M_k(X)\le\frac{
   \bigl(4e\,[1+\log(en/k)]\bigr)^{\sigma k}}{k!},
       \qquad 1\le k\le n.
\end{equation}
Indeed, let $z^*$ be the decreasing rearrangement of $|z|$.
For $2<s<\infty$ put
$u_j^2=j^{s/2-1}(z_j^*)^s$. The norm assumption implies
$\sum_j u_j^2\le1$, and
\[
 (z_j^*)^2=(u_j^2)^{1-\sigma}(j^{-1})^\sigma,
       \qquad 1-\sigma=2/s.
\]
H\"older's inequality over the $k$-element subsets therefore yields
\begin{align*}
 e_k\bigl((z_j^*)^2\bigr)
 &\le e_k(u_1^2,\ldots,u_n^2)^{1-\sigma}
       e_k(1,1/2,\ldots,1/n)^\sigma\\
 &\le\left(\frac1{k!}\right)^{1-\sigma}
       \left(\frac{[4e(1+\log(en/k))]^k}{k!}\right)^\sigma.
\end{align*}
Here the first factorial follows from
$k!e_k(u_1^2,\ldots,u_n^2)\le(\sum_j u_j^2)^k\le1$.
The second inequality is precisely the elementary symmetric
estimate in Lemma~\ref{kr:lem:symm}, applied to the vector
$(j^{-1/2})_{j=1}^n$. For $s=\infty$,
$(z_j^*)^2\le1/j$ and the same result follows directly,
with $\sigma=1$. This proves \eqref{eq:critical-Mk-refined}.

The Gaussian width
$w_G(X)=\mathbb E\sup_{z\in B_X}
\operatorname{Re}\sum_{j=1}^nG_jz_j$
is at most $C\sqrt n$, \emph{with an absolute constant}.
To see this, the critical Lorentz norm gives
$z_j^*\le Cj^{-1/2}$, uniformly in $s\ge2$, and the Gaussian
rearrangement estimate from Lemma~\ref{lem:lorentz-gaussian}
gives
\[
 w_G(X)\le C\sum_{j=1}^n
 j^{-1/2}\sqrt{\log(en/j)}\le C\sqrt n.
\]
Apply the Lipschitz/Sudakov--Fernique comparison and Gaussian-to-sign
selection from that lemma to the map
$z\mapsto (z_S)_{|S|=d}$. They use only the general estimate
$\|DF(z)\|_{\ell_2\to\ell_2}\le\sqrt{d M_{d-1}(X)}$ and
the Gaussian width, not the hypothesis $r<2$. Thus signs
$\varepsilon_S\in\{-1,1\}$ can be chosen so that
\begin{equation}\label{eq:critical-gaussian-signs}
 \left\|\sum_{|S|=d}\varepsilon_Sz_S\right\|_{\mathcal P_{d,2}(X)}
 \le C\sqrt{dn}
 \frac{\bigl(4e[1+\log(en/(d-1))]\bigr)^{\sigma(d-1)/2}}
      {\sqrt{(d-1)!}}.
\end{equation}
On the other hand, $\|\mathbf1_{[n]}\|_X\le A\sqrt n$,
so the flat vector $w=(A\sqrt n)^{-1}\mathbf1_{[n]}$ belongs
to $B_X$. The unsigned squarefree polynomial satisfies
\begin{equation}\label{eq:critical-gaussian-flat}
 \sum_{|S|=d}|w_S|
 =\binom nd(A\sqrt n)^{-d}
 \ge A^{-d} n^{d/2}d^{-d}.
\end{equation}
The ratio of \eqref{eq:critical-gaussian-flat} and
\eqref{eq:critical-gaussian-signs} is a lower bound for the
monomial unconditional constant. Hence
\[
 \chi_{\mathrm{mon}}(\mathcal P_{d,2}(X))
 \ge\frac{A^{-d}}{C}
    \frac{n^{(d-1)/2}\sqrt{(d-1)!}}{\sqrt d\,d^d
       \bigl(4e[1+\log(en/(d-1))]\bigr)^{\sigma(d-1)/2}}.
\]
Stirling's lower bound, with polynomial prefactors absorbed into
$c^d$, implies
$\sqrt{(d-1)!}/(\sqrt d\,d^d)
\ge c^d d^{-(d-1)/2}$. Moreover, for $2\le d\le n$,
\[
 1+\log\frac{en}{d-1}\le C[1+\log(n/d)],
\]
with an absolute $C$; since $0<\sigma\le1$, its power can also
be absorbed into an absolute exponential base. This proves
\eqref{eq:critical-squarefree-lower}, including $d=n$.

Every one of the other five polynomial classes contains
$\mathcal P_{d,2}(X)$ as a monomial subbasis, and
$\chi_{\mathrm{mon}}$ is monotone under restriction of the index
set. Finally, the Gordon--Lewis comparison
\eqref{eq:gl-chain} gives
$\operatorname{gl}(E)\ge2^{-M}\chi_{\mathrm{mon}}(E)$,
where $M\le d$ for ordinary-degree families and
$M\le(q-1)d$ for support-degree families; also
$\chi(E)\ge\operatorname{gl}(E)$. All losses are therefore
exponential in $d$, as claimed.
\end{proof}

The lower bound just proved will match the upper estimate obtained in the
next section, uniformly in every degree. This completes the critical
unconditionality scale without using the critical projection estimate.

\section{Sharp critical unconditionality: the upper bound}\label{sec:v3-critical-upper}
Let $X$ be a complex Banach lattice on $\mathbb C^n$ whose norm
satisfies the canonical comparison from Section~\ref{sec:prelim}:
\begin{equation}\label{cu:H}
 \|z\|_{2,s}^{(0)}\le\|z\|_X\le A\|z\|_{2,s}^{(0)},
 \qquad 2<s\le\infty,\quad A\ge1.
\end{equation}
Write $\sigma=1-2/s\in(0,1]$ and $\ell(t)=1+\log t$ for $t\ge1$.
We use the positive part of the unit ball,
\[
 \mathcal R_X=\{w\in[0,\infty)^n:\|w\|_X\le1\}.
\]
For $P(z)=\sum_{|\alpha|=d}a_\alpha z^\alpha$ set $\|P\|=\sup_{\|z\|_X\le1}|P(z)|$, and let $\chi_{\mathrm{mon}}(\mathcal P_d(X))$ denote the unconditional constant of its monomial basis. By the definition of unconditionality and the lattice property of $X$,
\begin{equation}\label{cu:chi-formula}
 \chi_{\mathrm{mon}}(\mathcal P_d(X))
 =\sup_{\|P\|\le1}\ \sup_{w\in\mathcal R_X}
 \sum_{|\alpha|=d}|a_\alpha|w^\alpha.
\end{equation}
Indeed, for each fixed $z$ one can choose the unimodular coefficient multipliers to align the phases of all $a_\alpha z^\alpha$, and $|z|\in\mathcal R_X$.
\begin{theorem}[Uniform critical unconditionality upper bound]
\label{cu:thm:critical-main}
There is a numerical constant $C\ge1$ such that, for every $n\ge1$, $2<s\le\infty$, $A\ge1$ and $1\le d\le n$,
\begin{equation}\label{cu:mainineq}
 \chi_{\mathrm{mon}}(\mathcal P_d(X))\le (CA)^d
 \left(\frac{n/d}{\ell(n/d)^{\,1-2/s}}\right)^{(d-1)/2}.
\end{equation}
The constant $C$ is independent of $n,d,s,A$.
\end{theorem}
The proof uses Sion's minimax theorem~\cite{Sion}, the analytic
$H^1$--$H^2$ hypercontractive inequality on $\T^n$ in the form
recorded in \cite[Theorem~8.10 and (8.17)]{DirichletBook}, and the
Cauchy estimate for holomorphic polynomials. The underlying
one-variable hypercontractivity goes back to Weissler~\cite{Weissler};
see also Bayart~\cite{Bayart}.

\subsection{Minimax and a dimension-free majorant}
For a probability measure $\mu$ on $\mathcal R_X$, let
\[
 \mu_\beta=\int_{\mathcal R_X}\rho^{2\beta}\,d\mu(\rho),\qquad
 V_k(w;\mu)=\sum_{\substack{|\beta|=k\\w^\beta>0}}
 \frac{w^{2\beta}}{\mu_\beta},
\]
with $V_k=\infty$ when a denominator vanishes for a nonzero numerator.

\begin{lemma}[Minimax domination]\label{cu:minimax}
Let $K\subset[0,\infty)^n$ be compact, fix $w\in[0,\infty)^n$ and $k\ge1$, and let $\mu$ be a Borel probability measure on $K$ such that $V_k(w;\mu)<\infty$. Then there is a Borel probability measure $\nu$ on $K$ such that for every nonnegative family $(b_\beta)_{|\beta|=k}$,
\begin{equation}\label{cu:minimaxineq}
 \sum_{|\beta|=k}b_\beta w^\beta
 \le V_k(w;\mu)^{1/2}
 \int_K\left(\sum_{|\beta|=k}b_\beta^2\rho^{2\beta}\right)^{1/2}d\nu(\rho).
\end{equation}
\end{lemma}
\begin{proof}
Let $\Lambda=\{\beta:|\beta|=k,\ w^\beta>0\}$. If $\Lambda$ is empty, the assertion is trivial. We first work only with coordinates indexed by $\Lambda$ and normalize $\sum_{\beta\in\Lambda}b_\beta w^\beta=1$. The resulting simplex $\mathcal A$ is a compact convex subset of a finite-dimensional real vector space. Let $\mathcal B$ be the space of Borel probability measures on $K$, equipped with the weak-$*$ topology inherited from $C(K)^*$. It is compact and convex. Set
\[
 f(b,\nu)=\int_K\left(\sum_{\beta\in\Lambda} b_\beta^2\rho^{2\beta}\right)^{1/2}d\nu(\rho).
\]
For fixed $\nu$, the function $f(\cdot,\nu)$ is continuous and convex; for fixed $b$, the function $f(b,\cdot)$ is weak-$*$ continuous and affine, since its integrand is continuous on $K$. Sion's minimax theorem therefore gives
\[
 \max_{\nu\in\mathcal B}\min_{b\in\mathcal A}f(b,\nu)
 =\min_{b\in\mathcal A}\max_{\nu\in\mathcal B}f(b,\nu).
\]
The maximum on the left is attained: $\nu\mapsto\min_{b\in\mathcal A}f(b,\nu)$ is upper semicontinuous on the compact space $\mathcal B$. For each normalized $b$,
\[
 \max_\nu f(b,\nu)=\max_{\rho\in K}\Big(\sum_{\beta\in\Lambda} b_\beta^2\rho^{2\beta}\Big)^{1/2}
 \ge\Big(\sum_{\beta\in\Lambda}b_\beta^2\mu_\beta\Big)^{1/2}
 \ge V_k(w;\mu)^{-1/2}
\]
by Cauchy--Schwarz and the normalization. Thus a single measure $\nu$ satisfies the desired inequality for every normalized $b$. Homogeneity removes the normalization. Reinstating indices outside $\Lambda$ leaves the left side unchanged and only increases the right side.
\end{proof}

\begin{proposition}[Majorant bound without a dimension factor]\label{cu:majorant}
For every $d\ge2$, $w\in\mathcal R_X$, probability measure $\mu$ on $\mathcal R_X$ and $P=\sum_{|\alpha|=d}a_\alpha z^\alpha$,
\begin{equation}\label{cu:majorantineq}
 \sum_{|\alpha|=d}|a_\alpha|w^\alpha
 \le e\,2^{(d-1)/2}V_{d-1}(w;\mu)^{1/2}\,\|P\|.
\end{equation}
\end{proposition}
\begin{proof}
There is nothing to show if $V_{d-1}=\infty$. Write
$\partial_jP(z)=\sum_{|\beta|=d-1}b_{j,\beta}z^\beta$.
Euler's identity yields
\begin{equation}\label{cu:euler}
 d\sum_{|\alpha|=d}|a_\alpha|w^\alpha
 =\sum_{j=1}^n w_j\sum_{|\beta|=d-1}|b_{j,\beta}|w^\beta.
\end{equation}
Use Lemma~\ref{cu:minimax} for $k=d-1$, obtaining one measure $\nu$ for all $j$. For any fixed $\rho\in\mathcal R_X$, apply the multivariable $H^1$--$H^2$ inequality for homogeneous analytic polynomials on $\T^n$ (see \cite[Theorem~8.10 and formula~(8.17)]{DirichletBook},
\cite[formula~(215)]{Monograph}, or the original argument
\cite[proof of Theorem~9]{Bayart}):
\[
 \Big(\sum_{|\beta|=d-1}|b_{j,\beta}|^2\rho^{2\beta}\Big)^{1/2}
 \le 2^{(d-1)/2}\int_{\T^n}|\partial_jP(\rho\zeta)|\,d\zeta.
\]
The lattice property implies $\|\rho\zeta\|_X=\|\rho\|_X\le1$ for every $\zeta\in\T^n$.
Finally, for every $z\in B_X$ and $w\in\mathcal R_X$,
\begin{equation}\label{cu:cauchy}
 \sum_jw_j|\partial_jP(z)|\le e d\|P\|.
\end{equation}
Indeed, choose phases $\theta_j$ matching the derivatives, put $h=(\theta_jw_j)_j$, and apply Cauchy's inequality at radius $1/d$ to $t\mapsto P(z+th)$, using $\|z+th\|_X\le1+|t|$. Combining these inequalities with \eqref{cu:euler} and integrating over $\nu$ proves \eqref{cu:majorantineq}.
\end{proof}

\subsection{Permutation moments and a symmetric-polynomial bound}
\begin{lemma}[Permuted harmonic moments]\label{cu:perm}
Let $k\ge1$, $N\ge64k$, and $u(t)=1/\max\{t,k\}$ for $1\le t\le N$. If $\pi$ is uniform on the permutations of $\{1,\ldots,N\}$, then for every nonzero $\beta\in\N_0^N$ of degree $m=|\beta|\le k$,
\begin{equation}\label{cu:permi}
 \mathbb E\prod_{j=1}^Nu(\pi(j))^{\beta_j}
 \ge \left(\frac{\ell(N/k)}{2N}\right)^m.
\end{equation}
\end{lemma}
\begin{proof}
Exchangeability and the identity
\[
 \mathbb E[x_i^bR]-\mathbb E[x_i^{b-1}x_jR]
 =\frac12\mathbb E[(x_i-x_j)(x_i^{b-1}-x_j^{b-1})R]\ge0
\]
(for $b\ge2$, $R\ge0$ involving only the other coordinates, and $\beta_j=0$) show that the squarefree exponent vector minimizes the expected product. Indeed, whenever an exponent is at least two, the support has fewer than $m$ elements; since $m\le k\le N/64<N$, an unused coordinate $j$ is available for the exchange. Thus the left side of \eqref{cu:permi} is at least
\[
 \frac1{(N)_m}\sum_{\substack{t_1,\ldots,t_m\in\{k,\ldots,N\}\\\text{all distinct}}}
 \frac1{t_1\cdots t_m},\qquad (N)_m=N(N-1)\cdots(N-m+1).
\]
If $S=\sum_{t=k}^N1/t$, then successively excluding the previously selected indices removes less than $m/k\le1$ from the available harmonic sum. Hence the numerator is at least $(S-1)^m$. Since $N/k\ge64$, $S\ge\log(N/k)$ and $S-1\ge\frac12\ell(N/k)$; also $(N)_m\le N^m$.
\end{proof}

\begin{lemma}[Complete homogeneous majorant]\label{cu:complete}
If $x_1,\ldots,x_n\ge0$ satisfy $\sum_jx_j\le\Sigma$ and $k\max_jx_j\le\Sigma$, then
\begin{equation}\label{cu:completeineq}
 \sum_{|\beta|=k}x^\beta\le\left(\frac{2e\Sigma}{k}\right)^k.
\end{equation}
\end{lemma}
\begin{proof}
At $t=k/(2\Sigma)$ one has $tx_j\le1/2$. Consequently
\[
 t^k\sum_{|\beta|=k}x^\beta\le\prod_j(1-tx_j)^{-1}
 \le\exp\left(2t\sum_jx_j\right)\le e^k.
\]
\end{proof}

\subsection{Degree-adapted radial measures}
\begin{proposition}\label{cu:moment}
Under hypothesis \eqref{cu:H}, for every $w\in\mathcal R_X$ and $1\le k\le n$ there is a probability measure $\mu$ on $\mathcal R_X$ such that
\begin{equation}\label{cu:momentineq}
 V_k(w;\mu)\le\left(\frac{C_0 A^2n}{k\,\ell(n/k)^{\sigma}}\right)^k,
\end{equation}
where $C_0$ is an absolute constant, independent of $n,k,s,A$.
\end{proposition}
\begin{proof}
\rev{By a coordinate permutation $U$, assume $w_1\ge\cdots\ge w_n\ge0$. More precisely, if the original norm is not permutation invariant, equip the permuted coordinates with the transported norm $\|z\|_{\widetilde X}=\|U^{-1}z\|_X$ and replace $w$ by $Uw$. The comparison \eqref{cu:H} is unchanged. The constructed radial measure is then pushed back by $U^{-1}$; the sum defining $V_k$ is unchanged by the corresponding relabeling of multi-indices.} The Lorentz constraint gives
\begin{equation}\label{cu:wk}
 w_j^2\le\frac{3}{2j} \qquad(1\le j\le n).
\end{equation}
For finite $s$, this follows from $1\ge w_j^s\sum_{i\le j}i^{s/2-1}\ge (2/s)j^{s/2}w_j^s$, since $(s/2)^{2/s}<3/2$; the weak endpoint is immediate.

\emph{The easy regime.} If $n<1024k$, choose $\mu=\delta_w$. Then $V_k(w;\mu)\le\binom{n+k-1}{k}\le C^k$. Because $\ell(t)^\sigma\le\ell(t)\le t$ for $t\ge1$, the factor $n/(k\ell(n/k)^\sigma)$ is at least one. Thus \eqref{cu:momentineq} holds.

\emph{Dyadic construction.} Assume $n\ge1024k$. Let $B=2^{i_0}$ be the least power of two at least $64k$, and let $I=\lfloor\log_2 n\rfloor$. As $B<128k\le n/8<2^{I-2}$, we have $i_0\le I-3$; in particular, all the blocks defined below exist. Define a head $J_0=\{1,\ldots,B-1\}$, dyadic blocks $J_i=\{2^i,\ldots,2^{i+1}-1\}$ for $i_0\le i\le I-2$, and the last block $J_{I-1}=\{2^{I-1},\ldots,n\}$. Every block has length $N_i=|J_i|\ge64k$ and $2^i\le N_i\le3\cdot2^i$.

Choose the block weights
\begin{equation}\label{cu:weights}
 \lambda_i=\frac1{16A^2}\sqrt{\frac{2^i}{n}},\qquad
 h=\ell(n/k)^{-2/s},
\end{equation}
with $h=1$ when $s=\infty$. These weights satisfy
\begin{equation}\label{cu:sumlambda}
 \sum_{i=i_0}^{I-1}\lambda_i
 \le\frac1{16A^2}\frac{1}{\sqrt2(1-2^{-1/2})}
 <\frac1{4A^2}.
\end{equation}
Independently permute $\{1,\ldots,N_i\}$ uniformly on each block $J_i$, denoting the resulting rank by $\pi_i(j)$. Define a random $\rho\in[0,\infty)^n$ through
\begin{equation}\label{cu:rho}
 \rho_j^2=\begin{cases}
  w_j^2/4,&j\in J_0,\\[2pt]
  \displaystyle\frac{\lambda_i h}{\max\{k,\pi_i(j)\}},&j\in J_i,
 \end{cases}
\end{equation}
and let $\mu$ be its distribution.

\emph{Admissibility.} Separate $\rho=\rho'+v$ into head and tail (disjoint supports). Clearly $\|\rho'\|_X\le1/2$. From \eqref{cu:sumlambda} and the truncation in \eqref{cu:rho}, the decreasing rearrangement of $v$ satisfies
\[
 (v_j^*)^2\le\frac{h}{4A^2}\min\left\{\frac1j,\frac1k\right\}.
\]
Indeed, the bound $1/k$ is pointwise, while $1/j$ follows by counting the number of entries above any given threshold. Hence, for finite $s$,
\[
 \|v\|_{2,s}^s\le\left(\frac{h}{4A^2}\right)^{s/2}
 \left[k^{-s/2}\sum_{j\le k}j^{s/2-1}+\sum_{k<j\le n}\frac1j\right]
 \le\left(\frac{h}{4A^2}\right)^{s/2}\ell(n/k)
 = (2A)^{-s}.
\]
For $s=\infty$ the same assertion follows directly from the weak Lorentz norm. Thus $\|v\|_X\le1/2$ and $\rho\in\mathcal R_X$ almost surely.

\emph{Moments.} Given $|\beta|=k$, apply Lemma~\ref{cu:perm} independently on every block $J_i$ (the degree within each block is at most $k$). The moments satisfy
\[
 \mu_\beta\ge\prod_{j\in J_0}(w_j^2/4)^{\beta_j}
 \prod_{i=i_0}^{I-1}\prod_{j\in J_i}
 \left(\frac{\lambda_i h\,\ell(N_i/k)}{2N_i}\right)^{\beta_j}.
\]
For all $\beta$ with $w^\beta>0$ this yields $w^{2\beta}/\mu_\beta\le x^\beta$, where
\[
 x_j=\begin{cases}
 4,&j\in J_0,\\[2pt]
 \displaystyle\frac{2N_i w_j^2}{\lambda_i h\,\ell(N_i/k)},&j\in J_i.
 \end{cases}
\]
By \eqref{cu:wk}, $N_i\le3\cdot2^i$ and \eqref{cu:weights},
\begin{equation}\label{cu:xblock}
 x_j\le\frac{144A^2}{h}\,
 \frac{\sqrt{n/2^i}}{\ell(2^i/k)}\qquad(j\in J_i).
\end{equation}
The two estimates required in Lemma~\ref{cu:complete} now follow directly:

\emph{Sum.} Since $2^i/k\ge64$, the numbers $g_i=2^{i/2}/\ell(2^i/k)$ grow geometrically, with $g_{i+1}/g_i\ge6/5$. Also $n/4<2^{I-1}\le n/2$ and $\ell(2^{I-1}/k)\ge c\ell(n/k)$, with absolute $c>0$. Therefore
\[
 \sum_{j=1}^n x_j
 \le4B+\frac{432A^2\sqrt n}{h}
 \sum_{i=i_0}^{I-1}\frac{2^{i/2}}{\ell(2^i/k)}
 \le C\left(k+\frac{A^2n}{h\ell(n/k)}\right)
 \le\frac{C A^2n}{\ell(n/k)^\sigma}.
\]
Here we used $h\ell(n/k)=\ell(n/k)^\sigma$ and $k\le n/\ell(n/k)^\sigma$.

\emph{Maximum.} From \eqref{cu:xblock} and $2^i\ge64k$,
\[
 k\max_{j\notin J_0}x_j\le\frac{C A^2\sqrt{nk}}h
 \le\frac{C A^2n}{h\ell(n/k)}
 =\frac{C A^2n}{\ell(n/k)^\sigma},
\]
since $\ell(T)\le(2/\sqrt e)\sqrt T$ for $T\ge1$. On the head, $k x_j=4k\le4n/\ell(n/k)^\sigma$.

Both conditions of Lemma~\ref{cu:complete} thus hold with $\Sigma=C A^2n/\ell(n/k)^\sigma$. Consequently
\[
 V_k(w;\mu)\le\sum_{|\beta|=k}x^\beta
 \le\left(\frac{2e C A^2n}{k\ell(n/k)^\sigma}\right)^k,
\]
which is \eqref{cu:momentineq} after renaming the absolute constant.
\end{proof}

\subsection{Completion of the upper estimate}
\begin{proof}[Proof of Theorem~\ref{cu:thm:critical-main}]
For $d=1$ the monomial unconditional constant is one. Let $2\le d\le n$ and set $k=d-1$. Combine Proposition~\ref{cu:majorant} with Proposition~\ref{cu:moment}:
\[
 \chi_{\mathrm{mon}}(\mathcal P_d(X))\le e\,2^{k/2}
 \left(\frac{C_0A^2n}{k\ell(n/k)^\sigma}\right)^{k/2}.
\]
The function $t\mapsto t/\ell(t)^\sigma$ is increasing on $[1,\infty)$ and $n/k\le2n/d$. Therefore
\[
 \frac{n/k}{\ell(n/k)^\sigma}\le
 \frac{2n/d}{\ell(2n/d)^\sigma}\le
 2\frac{n/d}{\ell(n/d)^\sigma}.
\]
Absorb the numerical factors into $(CA)^d$. This proves \eqref{cu:mainineq}.
\end{proof}

\section{Complete projection and local-invariant estimates}
\label{sec:consequences}
The projection and unconditionality estimates established above,
together with the fixed-cap comparisons from Part~I, now give the complete
asymptotics for all six polynomial families. We collect the consequences
in the order of the three tables from the introduction.
\begin{theorem}[The complete projection-constant picture]
\label{thm:six-spaces}
Let $1<r<\infty$, $1\le s\le\infty$, $1\le d\le n$, and let
$q\ge2$ be a fixed finite integer. For any of the six spaces
\[
\begin{gathered}
\cP_{d,q}(\ell_{r,s}^n),\quad \cB_{d,q}(\ell_{r,s}^n),\quad
\cP_d(\ell_{r,s}^n),\\
\cP_{\le d,q}(\ell_{r,s}^n),\quad
\cB_{\le d,q}(\ell_{r,s}^n),\quad
\cP_{\le d}(\ell_{r,s}^n),
\end{gathered}
\]
the projection constant satisfies, with exponential degree comparison
constants,
\[
\lambda(E)\asymp^d
\begin{cases}
(n/d)^{d\min\{1/r',1/2\}},&r\ne2\text{ or }s\le2,\\
\displaystyle\left(\frac{n/d}{1+(2-s')\log(1+\log(n/d))}\right)^{d/2},&r=2<s.
\end{cases}
\]
The constants may depend on the fixed fine-index parameters and on $q$
for capped support spaces; they are independent of $n,d$.
\end{theorem}
\begin{proof}
\emph{Upper estimates outside the critical line.}
For the four fixed-cap classes, Theorem~\ref{thm:noncritical-capped}
applies. For the full homogeneous ordinary-degree space with $1<r<2$,
the stronger coefficient-majorant bounds follow from
Theorem~\ref{thm:weak-full} if $s\ge r$ and
Theorem~\ref{du:th:main} if $s<r$; neither base depends on an
exponent cap. For $r\ge2$ in the noncritical range, Kadets--Snobar
\cite{KadetsSnobar} and
$\dim\mathcal P_d(X)=\binom{n+d-1}{d}\le(2en/d)^d$
give $\lambda(\mathcal P_d(X))\le C^d(n/d)^{d/2}$.
The same cap-independent upper bounds hold for $\mathcal P_{d,q}$:
when $r<2$, coefficient-majorant monotonicity under restriction of
monomials gives
\[
 \lambda(\mathcal P_{d,q}(X))
 \le\widehat\lambda(\mathcal P_{d,q}(X))
 \le\widehat\lambda(\mathcal P_d(X)),
\]
and when $r\ge2$ the dimension argument is unchanged.
For cumulative ordinary degree use the contractive homogeneous level
projections and the sum of the levelwise projection bounds. For
$\theta\in(0,1]$ and $1\le k\le d\le n$, writing $u=k/d$ yields
\[
 \left(\frac nk\right)^{k\theta}
 \le\left(\frac nd\right)^{d\theta}
       \exp\bigl(\theta d\,u\log(1/u)\bigr)
 \le e^{\theta d/e}\left(\frac nd\right)^{d\theta}.
\]
Thus summing at most $d+1\le2^d$ levels costs only $C^d$.

\emph{Lower estimates outside the critical line.}
The squarefree space $\mathcal P_{d,2}(X)$ has the requisite lower
projection bound by Theorem~\ref{thm:noncritical-capped} with $q=2$.
The complemented-monomial comparison of
\cite[Theorem~2.3]{LocalConstants} therefore gives
\[
 \lambda(\mathcal P_d(X)),\ \lambda(\mathcal P_{d,q}(X))
 \ge\kappa^{-d}\lambda(\mathcal P_{d,2}(X))
 \ge c^d(n/d)^{d\vartheta_r},
\]
where $\kappa$ is numerical, independently of $q$.
The homogeneous level is contractively complemented in the cumulative
ordinary-degree space by \cite[Proposition~2.2]{LocalConstants}, so
its lower estimate transfers. The two support-degree families have
already been treated by Theorem~\ref{thm:noncritical-capped}.
This also proves that the upper and lower constants for the two capped
ordinary-degree families may be chosen \emph{independent of $q$}.

\emph{The critical line.}
The absolute lower bounds are Theorem~\ref{kr:thm:lower}; the ordinary-
degree upper bounds are Theorem~\ref{kr:thm:upper} and the support-
degree upper bounds are Theorem~\ref{kr:thm:support}. The former
are uniform in the cap, and therefore choosing $q=d+1$ to recover
$\mathcal P_{\le d}$ incurs no dependence on $d$.

\rev{To pass from the dual model $X_n$ to the norm convention \eqref{eq:lorentz-equivalence}, apply Remark~\ref{kr:rem:other-norms}. Explicitly, $B_Y\subset B_{X_n}\subset 3A B_Y$ for any such lattice norm $Y$. For every polynomial of ordinary degree at most $M$, the maximum modulus principle applied to the one-variable polynomial $\zeta^M P(y/\zeta)$ (with its removable value at zero) gives $\|P\|_{B_{X_n}}\le(3A)^M\|P\|_{B_Y}$, while the reverse inequality follows by inclusion. The identity therefore has distortion at most $(3A)^M$. By the ideal property of the absolute projection constant, this costs only an exponential factor in $d$: $M\le d$ for ordinary-degree spaces and $M\le(q-1)d$ for capped support-degree spaces. In particular, the ordinary-degree estimates remain uniform in the cap.}
\end{proof}
\begin{corollary}[Noncritical local invariants for the full ordinary-degree families]
\label{cor:full-noncritical-invariants}
Let $1<r<\infty$, $1\le s\le\infty$ be outside the critical
line and $1\le d\le n$. For
$E=\mathcal P_d(\ell_{r,s}^n)$,
$\mathcal P_{\le d}(\ell_{r,s}^n)$,
$\mathcal P_{d,q}(\ell_{r,s}^n)$ or
$\mathcal P_{\le d,q}(\ell_{r,s}^n)$ one has
\[
 \operatorname{gl}(E)\asymp^d\chi(E)\asymp^d
 \chi_{\mathrm{mon}}(E)\asymp^d
 \left(\frac nd\right)^{(d-1)\vartheta_r}.
\]
\end{corollary}
\begin{proof}
\rev{For $d=1$, all three invariants equal one. For $2\le d\le n$,
Theorem~\ref{thm:noncritical-capped} already gives the two-sided
monomial unconditionality estimate for $\cP_{d,2}(X)$. By
Lemma~\ref{lem:hom-support-block}, for each $1\le m\le d$,
\[
 \chi_{\mon}(\cP_m(X))\le D^m
      \max_{1\le k\le m}\chi_{\mon}(\cP_{k,2}(X)).
\]
Scalar rotation averaging makes the projection onto each homogeneous
component contractive. Summing the coefficient majorants over
$m=0,\ldots,d$ therefore gives
\begin{align*}
 \chi_{\mon}(\cP_d(X))&\le\chi_{\mon}(\cP_{\le d}(X))\\
 &\le 1+\sum_{m=1}^d D^m
           \max_{1\le k\le m}\chi_{\mon}(\cP_{k,2}(X))\\
 &\le C^d(n/d)^{(d-1)\vartheta_r}.
\end{align*}
For the last inequality use, for $1\le k\le d$,
\[
 (n/k)^{(k-1)\vartheta_r}
 \le (n/d)^{(d-1)\vartheta_r}e^{d\vartheta_r/e},
\]
which follows from $(d/k)^k\le e^{d/e}$. The squarefree lower
bound~\eqref{eq:noncritical-squarefree-lower} gives the reverse
estimate for all four ordinary-degree families, since each contains
$\cP_{d,2}(X)$ as a monomial subbasis. Each capped family is also a
monomial subbasis of the corresponding uncapped family. Consequently
both bounds are independent of $q$, and the comparison~\eqref{eq:gl-chain}
with maximal ordinary degree $d$ completes the proof for $\gl$ and $\chi$.}
\end{proof}

\begin{corollary}[Noncritical one-degree-shift quotients]
\label{cor:shifted}
For $1<r<\infty$, $1\le s\le\infty$, outside the critical line,
and $2\le d\le n$,
\[
c_{r,s}^{d}\le
\frac{\chi(\cP_d(\ell_{r,s}^n))}
{\lambda(\cP_{d-1}(\ell_{r,s}^n))}
\le C_{r,s}^{d}.
\]
The same statement holds with both polynomial spaces replaced by
their cumulative ordinary-degree counterparts. For the four capped
families, analogous estimates hold with bases also depending on $q$.
\end{corollary}
\begin{proof}
\rev{Corollary~\ref{cor:full-noncritical-invariants} gives the numerator
and Theorem~\ref{thm:six-spaces} gives the denominator at level $d-1$,
with the respective scales $(n/d)^{(d-1)\vartheta_r}$ and
$(n/(d-1))^{(d-1)\vartheta_r}$. Their quotient is
\[
 \left(1-\frac1d\right)^{(d-1)\vartheta_r}
 \in[e^{-\vartheta_r},1],\qquad d\ge2.
\]
Absorbing this bounded factor into the exponential comparison constants
proves the assertion. The same calculation applies to the cumulative
ordinary-degree spaces, and Theorem~\ref{thm:noncritical-capped}
provides the corresponding estimates for the four capped families.}
\end{proof}
\medskip\noindent\textbf{Critical local invariants and consequences.}\par\smallskip
The critical lower and upper theorems established in the preceding
sections close the homogeneous unconditionality problem in every
degree. We next transfer this result to all six classes and derive
the cumulative Bohr radii and shifted quotients, keeping the two
logarithmic scales explicit.

\begin{theorem}[Complete critical local-invariant estimates]
\label{thm:v3-six-critical-chi}
Let $2<s\le\infty$, $1\le d\le n$, and let $q\ge2$ be a fixed finite
integer. Suppose that $X$ satisfies the dimension-independent norm
comparison \eqref{cu:H}. For each of the six classes
\[
 E\in\{\mathcal P_{d,q}(X),\mathcal B_{d,q}(X),\mathcal P_d(X),
 \mathcal P_{\le d,q}(X),\mathcal B_{\le d,q}(X),\mathcal P_{\le d}(X)\},
\]
one has
\begin{equation}\label{eq:v3-six-critical-chi}
 \operatorname{gl}(E)\asymp_{q,A}^{d}\chi(E)
 \asymp_{q,A}^{d}\chi_{\mathrm{mon}}(E)
 \asymp_{q,A}^{d}
 \left(\frac{n/d}{(1+\log(n/d))^{1-2/s}}\right)^{(d-1)/2}.
\end{equation}
For the four ordinary-degree classes the exponential bases are
independent of $q$ and $s$. Only the support-degree classes may require
a base depending on the fixed cap $q$.
\end{theorem}
\begin{proof}
The homogeneous uncapped upper bound is
Theorem~\ref{cu:thm:critical-main}. Theorem~\ref{thm:critical-squarefree-lower}
provides the matching squarefree lower bound. Passing to an ordinary-degree
monomial subbasis gives the same upper bound for $\mathcal P_{d,q}$,
while all these spaces contain the squarefree monomials, giving the
lower bound.

For cumulative ordinary-degree spaces, use the levelwise
building-block inequality in the proof of
\cite[Corollary~2.8]{LocalConstants}, or equivalently the homogeneous
Fourier projections and the triangle inequality. If
$S(t)=t/(1+\log t)^{1-2/s}$, then $S$ is increasing on $[1,\infty)$.
For $1\le k\le d-1$,
\[
 S(n/k)^{(k-1)/2}
 \le\left(\frac dk\right)^{(k-1)/2}
 S(n/d)^{(k-1)/2}
 \le e^{d/(2e)}S(n/d)^{(d-1)/2},
\]
because $S(n/d)\ge1$ and
$(k-1)\log(d/k)\le d/e$. The case $k=d$ gives exactly the target
scale. The sum of the level-projection norms costs at most $C^d$;
thus both $\mathcal P_{\le d,q}$ and $\mathcal P_{\le d}$ have the
upper bound. Their squarefree subbases give the lower bound.

For exact support degree the quoted support bridge
Theorem~\ref{thm:support-bridge} transfers the upper bound from
$\mathcal P_{d,2}$ at a cost $C_q^d$. For cumulative support degree,
Lemma~\ref{lem:level-projections} and summation over support levels
cost at most another $C_q^d$. The same squarefree lower bound applies.
Finally the degree-$M$ comparison \eqref{eq:gl-chain}, with $M=d$
for ordinary-degree spaces and $M\le(q-1)d$ for support-degree spaces,
transfers these two-sided estimates to $\chi$ and
$\operatorname{gl}$ without nonexponential losses.
\end{proof}

\begin{theorem}[Bohr radii for all three cumulative classes]
\label{thm:v3-cumulative-bohr}
Let $1<r<\infty$, $1\le s\le\infty$, $1\le d\le n$, and let
$q\in\{2,3,\ldots\}\cup\{\infty\}$ for Bohr radii. Then
\[
 K(\mathcal P_{\le d,q}(\ell_{r,s}^n))\asymp
 K(\mathcal B_{\le d,q}(\ell_{r,s}^n))\asymp
 K(\mathcal P_{\le d}(\ell_{r,s}^n))
\]
with constants independent of $n,d,q$. More precisely, in the
noncritical range $r\ne2$ or $s\le2$ each radius is comparable to
\begin{equation}\label{eq:v3-bohr-noncritical}
 \min_{1\le k\le d}\left(\frac{k}{n}\right)^{\vartheta_r(1-1/k)},
\end{equation}
whereas on the critical line $r=2<s$ each is comparable to
\begin{equation}\label{eq:v3-bohr-critical}
 \min_{1\le k\le d}
 \left(\frac{k(1+\log(n/k))^{1-2/s}}{n}\right)^{(k-1)/(2k)}.
\end{equation}
For any fixed $c>0$ and $d\ge c\log n$, the radii have the
full-ball scales in \eqref{eq:intro-bohr-saturation}; the constants
may depend on $c$ as well as on the fixed Lorentz parameters and
norm-equivalence constant.
\end{theorem}
\begin{proof}
\rev{Put
\[
 R_d(X)=\min_{1\le k\le d}\chi_{\mathrm{mon}}(\mathcal P_{k,2}(X))^{-1/k}.
\]
By \eqref{eq:bohr-lattice-bounds} (Part~I, \cite[Theorem~4.3]{DegreeSupport}), $K(\mathcal B_{\le d,\infty}(X))\ge (3D)^{-1}R_d(X)$, where $D$ is absolute. Each of the three cumulative classes in the statement has a monomial index set containing every squarefree level $\mathcal P_{k,2}(X)$, $1\le k\le d$, and contained in the index set for $\mathcal B_{\le d,\infty}(X)$. By monotonicity of the Bohr radius under index inclusion and the homogeneous identity \eqref{eq:hom-bohr}, each such radius $K(E)$ satisfies
\[
 (3D)^{-1} R_d(X)\le K(E)\le R_d(X).
\]
This comparison is independent of the cap, even for $q=\infty$. The squarefree estimates of Theorem~\ref{thm:noncritical-capped} (with $q=2$) and Theorems~\ref{thm:critical-squarefree-lower} and~\ref{cu:thm:critical-main} now give \eqref{eq:v3-bohr-noncritical} and \eqref{eq:v3-bohr-critical}, respectively: taking $k$th roots converts the exponential comparison factors into multiplicative constants. No projection-constant estimate on the critical line or uncapped upper estimate outside the critical line is needed for this passage from squarefree levels to the restricted radii.}

For saturation, choose a fixed $0<c'<c$ and the level
\[
  k=\max\{1,\lfloor c'\log n\rfloor\}\le d.
\]
At this level $1+\log(n/k)\asymp\log n$, so the explicit
minimum gives the claimed upper bound. The lower bound follows by minimizing the explicit formulas
  over all levels, uniformly in $1\le k\le n$. For completeness, here
  is the elementary estimate. Write $a=\log n$, assume $n$ sufficiently
  large, and split into $k\le\sqrt n$ and $k>\sqrt n$.
  For $k\le\sqrt n$, the noncritical reciprocal radius is at most
  \[
   \left(\frac nk\right)^{\vartheta_r(1-1/k)}
   \le C\frac{n^{\vartheta_r}}{k^{\vartheta_r}}
          \exp\left(-\frac{\vartheta_r a}{2k}\right)
   \le C_{r}\left(\frac n{\log n}\right)^{\vartheta_r}.
  \]
  Indeed, $\log(n/k)\ge a/2$ and the function
  $k^{-\vartheta_r}e^{-\vartheta_r a/(2k)}$ has maximum
  $O_r(a^{-\vartheta_r})$. On the critical line, put
  $\sigma=1-2/s$. Since $1+\log(n/k)\ge a/2$ and
  $\log\big((n/k)/(1+\log(n/k))^\sigma\big)\ge a/4$
  for $k\le\sqrt n$ and all sufficiently large $n$, the same
  calculation gives
  \[
   \left(\frac{n/k}{(1+\log(n/k))^\sigma}\right)^{(k-1)/(2k)}
   \le C\frac{\sqrt n}{a^{\sigma/2}\sqrt{k}}
           e^{-a/(8k)}
   \le C\frac{\sqrt n}{a^{(1+\sigma)/2}}.
  \]
  For $\sqrt n<k\le n$, the noncritical reciprocal radius is
  bounded by $n^{\vartheta_r/2}$, which is dominated by
  $(n/\log n)^{\vartheta_r}$. On the critical line it is at
  most $n^{1/4}$, which is dominated by
  $\sqrt n/(\log n)^{(1+\sigma)/2}$. These comparisons are
  uniform in the degree and, on the critical line, in $s$.
  Taking reciprocals proves the claimed saturation for the
  cumulative classes. The finitely many remaining dimensions are
  absorbed into the constants.
\end{proof}

\begin{corollary}[The full Lorentz-ball Bohr radius]
\label{cor:v5-full-bohr}
For $n\ge3$ one has, up to multiplicative constants depending on the
fixed Lorentz parameters,
\[
 K(B_{\ell_{r,s}^n})\asymp
 \begin{cases}
  (\log n/n)^{\vartheta_r}, & r\ne2\text{ or }s\le2,\\
  (\log n)^{1-1/s}/\sqrt n, & r=2<s.
 \end{cases}
\]
The same conclusion holds, with the appropriate dependence on $A$,
for uniformly equivalent Lorentz lattice norms.
\end{corollary}
\begin{proof}
\rev{Apply Theorem~\ref{thm:v3-cumulative-bohr} with $d=n$ and
$q=\infty$ in the cumulative support-size class. Every monomial
in $n$ variables has support size at most $n$, so the polynomial-testing
equivalence recalled in Section~\ref{sec:prelim} identifies the radius
of this class with $K(B_X)$. The saturation assertion of the theorem
then gives both stated orders, with the same norm-equivalence dependence.}
\end{proof}

\begin{corollary}[The critical shifted quotient]
\label{cor:v3-shifted-critical}
For $2<s\le\infty$, $2\le d\le n$ and the ordinary homogeneous
polynomial spaces on $\ell_{2,s}^n$,
\begin{equation}\label{eq:v3-shifted-critical}
 \frac{\chi(\mathcal P_d(\ell_{2,s}^n))}
      {\lambda(\mathcal P_{d-1}(\ell_{2,s}^n))}
 \asymp_A^{d}
 \left(
 \frac{1+(2-s')\log(1+\log(n/d))}
 {(1+\log(n/d))^{1-2/s}}
 \right)^{(d-1)/2}.
\end{equation}
\end{corollary}
\begin{proof}
Combine Theorem~\ref{thm:v3-six-critical-chi} with the critical
projection theorem at degree $d-1$. Since $1\le d-1<d\le n$ and
$L_s$ is increasing,
\[
 \frac{(n/(d-1))/L_s(n/(d-1))}{(n/d)/L_s(n/d)}
 = \frac{d}{d-1}\,\frac{L_s(n/d)}{L_s(n/(d-1))}
 \in\left[\frac{L_s(n/d)}{L_s(2n/d)},\,2\right].
\]
The lower endpoint is bounded below by an absolute positive constant
because $L_s(2t)\le C L_s(t)$ for all $t\ge1$ and $2<s\le\infty$.
Taking $(d-1)/2$th powers introduces at most an exponential factor.
\end{proof}

\rev{The quotient also makes the fine-index transition transparent. Put $t=n/d$, $\sigma=1-2/s$ and $x=\sigma\log(1+\log t)$. Since $2-s'=2\sigma/(1+\sigma)$, the base in \eqref{eq:v3-shifted-critical} is exactly
\[
 \frac{L_s(t)}{(1+\log t)^\sigma}
 =\left(1+\frac{2x}{1+\sigma}\right)e^{-x}.
\]
For bounded $x$ the two scales are comparable up to exponential factors in $d$. If $x\to\infty$, the base tends to zero. In particular, for every fixed $s>2$ and $d\ge2$, the quotient in \eqref{eq:v3-shifted-critical} tends to zero as $n\to\infty$.}

\medskip\noindent\textbf{The quadratic endpoint and Kwapie\'n--Sch\"utt.}\quad
At $s=\infty$ and $d=2$, the critical result becomes
\begin{equation}\label{eq:v3-quadratic}
 \chi_{\mathrm{mon}}(\mathcal P_2(\ell_{2,\infty}^n))
  \asymp\sqrt{\frac{n}{1+\log n}}.
\end{equation}
It should not be confused with the original linear projection theorem
\eqref{eq:KS-linear-endpoint}, which concerns the absolute projection
constant of the dual $\ell_{2,1}^n$. The degree-one theorem is the
historical source of the critical \emph{double} logarithm; the
quadratic unconditionality estimate displays the new \emph{single}
logarithm. Their relationship is now a theorem rather than a
conjectural contrast.

\medskip\noindent\textbf{Further questions.}\quad
The sharp degree-uniform theory leaves natural structural questions:
can the minimax majorant principle be extended beyond Lorentz balls
to other symmetric Banach lattices with regularly varying
fundamental functions? Can the different logarithmic corrections be
explained through a general factorization or tensor-norm principle?
Can the exponential constants be improved or made optimal? These
questions are independent of the validity of the main asymptotic
statements proved above.

\appendix
\section{An independent quadratic estimate via diagonal multipliers}
\label{app:quadratic}
The following argument gives a second proof of the sharp quadratic
unconditionality estimate, without the radial measures or the
permutation arguments of the critical upper theorem. It also explains
the diagonal multiplier mechanism behind the factor
$\sqrt{n/(1+\log n)^{1-2/s}}$.

For a complex Banach lattice $Y$ on $\C^n$ and $\alpha\in\C^n$, write
\[
 m_Y(\alpha)=\sup_{\eta\in\mathcal R_Y}
       \left(\sum_j|\alpha_j|^2\eta_j^2\right)^{1/2},
 \qquad
 \kappa(Y)=\sup_{\alpha\ne0}
       \frac{\|\alpha\|_{Y^*}}{m_Y(\alpha)}.
\]
Thus $m_Y(\alpha)$ is the norm of the diagonal multiplier
$D_\alpha:Y\to\ell_2^n$, whereas $\|\alpha\|_{Y^*}$ is the
norm of $D_\alpha:Y\to\ell_1^n$.

\begin{theorem}[Bilinear multiplier inequality]
\label{thm:quadratic-multiplier}
Let $X,Y$ be finite-dimensional complex Banach lattices. If
$a=(a_{ij})$ and
\[
 N(a)=\sup_{x\in B_X,y\in B_Y}\left|\sum_{i,j}a_{ij}x_i y_j\right|,
 \qquad
 N_1(a)=\sup_{x\in\mathcal R_X,y\in\mathcal R_Y}
                  \sum_{i,j}|a_{ij}|x_i y_j,
\]
then
\[
 N_1(a)\le\sqrt2\,\kappa(Y)N(a),
 \qquad N_1(a)\le\sqrt2\,\kappa(X)N(a).
\]
Consequently every complex Banach lattice $X$ satisfies
\begin{equation}\label{eq:quad-multiplier}
 \chi_{\mathrm{mon}}(\mathcal P_2(X))\le
 2\sqrt2\,\kappa(X).
\end{equation}
\end{theorem}
\begin{proof}
Fix $y\in\mathcal R_Y$ with support $J$. The definition of
$\kappa(Y)$ gives, for every nonnegative $\alpha$ supported on $J$,
\[
  \sum_j\alpha_j y_j\le\kappa(Y)
  \sup_{\eta\in\mathcal R_Y}
              \biggl(\sum_j\alpha_j^2\eta_j^2\biggr)^{1/2}.
\]
The same minimax argument as in Lemma~\ref{cu:minimax}, on the compact
simplex $\{\alpha\ge0:\sum\alpha_j y_j=1\}$, furnishes a
probability measure $\nu_y$ on $\mathcal R_Y$ such that
\begin{equation}\label{eq:quad-minimax}
 \sum_j\alpha_j y_j\le\kappa(Y)
 \int_{\mathcal R_Y}\biggl(\sum_j\alpha_j^2\eta_j^2\biggr)^{1/2}
                     \,d\nu_y(\eta)
\end{equation}
for every nonnegative $\alpha$ supported on $J$.
For $x\in\mathcal R_X$ and any $\eta\in\mathcal R_Y$ put
$Q_i(\eta)=(\sum_j|a_{ij}|^2\eta_j^2)^{1/2}$. The degree-one case
of the torus hypercontractive inequality
\cite[Theorem~8.10]{DirichletBook} yields
\[
 \sum_i x_i Q_i(\eta)
 \le\sqrt2\int_{\T^n}\sum_i x_i
        \left|\sum_j a_{ij}\eta_j\zeta_j\right|\,d\zeta
 \le\sqrt2\,N(a).
\]
The last step uses phase choices in the $x$-coordinates and the
lattice property. Apply \eqref{eq:quad-minimax} rowwise, multiply
by $x_i$ and sum over $i$. The resulting bound is
$\sum_{i,j}|a_{ij}|x_i y_j\le\sqrt2\kappa(Y)N(a)$.
Taking suprema proves the first assertion; symmetry gives the second.

For a quadratic polynomial $P(z)=\sum_{i\le j}c_{ij}z_iz_j$, let
$a_{ii}=c_{ii}$ and $a_{ij}=a_{ji}=c_{ij}/2$ for $i\ne j$.
Polarization gives
\[
 \sum_{i,j}a_{ij}x_i y_j
   =\frac14\bigl(P(x+y)-P(x-y)\bigr),\qquad
 N(a)\le2\|P\|.
\]
Moreover, $\sum_{i\le j}|c_{ij}|w_iw_j
=\sum_{i,j}|a_{ij}|w_iw_j\le N_1(a)$ for
$w\in\mathcal R_X$. The monomial characterization
\eqref{eq:mon-characterization} now yields
\eqref{eq:quad-multiplier}.
\end{proof}

\begin{proposition}[Critical Lorentz multiplier norm]
\label{prop:critical-multiplier}
Suppose $X$ satisfies \eqref{cu:H} and $2<s\le\infty$. Put
$\sigma=1-2/s$. There is an absolute constant $C$ such that
\[
 \kappa(X)\le C A\left(
       \frac{n}{(1+\log n)^\sigma}\right)^{1/2}.
\]
In particular,
\[
 \chi_{\mathrm{mon}}(\mathcal P_2(\ell_{2,\infty}^n))
 \asymp\sqrt{\frac{n}{1+\log n}}.
\]
\end{proposition}
\begin{proof}
Let $(\alpha_k^*)$ be the decreasing rearrangement of $|\alpha|$.
For $k\le n$ choose indices $p_1,\ldots,p_k$ corresponding to
$\alpha_1^*,\ldots,\alpha_k^*$ and let
\[
 \eta_{p_i}=A^{-1}H_k^{-1/s}i^{-1/2}
     \quad(1\le i\le k),\qquad
 \eta_j=0\quad(j\notin\{p_1,\ldots,p_k\}),
\]
where $H_k=\sum_{j=1}^k j^{-1}$ and $H_k^{-1/s}=1$ for $s=\infty$.
Then $\|\eta\|_{2,s}^{(0)}=A^{-1}$ and hence $\eta\in\mathcal R_X$.
Consequently
\[
 m_X(\alpha)^2\ge
  A^{-2}H_k^{-2/s}\sum_{i\le k}\frac{(\alpha_i^*)^2}{i}
 \ge A^{-2}(\alpha_k^*)^2H_k^\sigma,
\]
so $\alpha_k^*\le A\,m_X(\alpha)H_k^{-\sigma/2}$.
Since $y_k^*\le Ck^{-1/2}$ for $y\in B_X$,
rearrangement yields
\[
 \|\alpha\|_{X^*}
 \le C A\,m_X(\alpha)
       \sum_{k=1}^n k^{-1/2}H_k^{-\sigma/2}.
\]
To bound the sum, split at $\lfloor\sqrt n\rfloor$.
The first part is at most $C n^{1/4}$.
For the second, $H_k\ge c(1+\log n)$, so it is at most
$C\sqrt n(1+\log n)^{-\sigma/2}$.
Since $(1+\log n)\le C\sqrt n$ and $\sigma\le1$,
the first part is dominated by the same upper bound, with an
absolute constant. This proves the claimed estimate for $\kappa$.
Combine with \eqref{eq:quad-multiplier} and the matching squarefree
lower bound of Theorem~\ref{thm:critical-squarefree-lower} for $d=2$.
\end{proof}

\begin{remark}[Higher fixed degrees]
The same multiplier argument can be iterated for multilinear forms,
using \eqref{eq:quad-minimax} in each variable and polarization. It
gives
\[
 \chi_{\mathrm{mon}}(\mathcal P_d(X))
   \le \frac{d^d}{d!}\bigl(\sqrt2\,\kappa(X)\bigr)^{d-1},
\]
which has the sharp dependence on $n$ for each fixed $d$ but does not
retain the necessary factor $d^{-(d-1)/2}$ uniformly in growing $d$.
To see this, induct on the number of variables of a multilinear
form. At each step apply the universal measure in
\eqref{eq:quad-minimax} to the last coordinate, use the degree-one
case of torus hypercontractivity, and apply the induction hypothesis
to the remaining multilinear form evaluated at the random vector
$\eta\zeta\in B_X$. This introduces a factor $\sqrt2\kappa(X)$
per step. The standard polarization bound
$\|\check P\|\le(d^d/d!)\|P\|$ gives the displayed formula.
Thus this appendix is independent of the random radial measure
construction for the quadratic problem, but it does not provide an
alternative proof of the full degree-uniform theorem.
\end{remark}

\section{A direct critical Bohr-radius argument}\label{sec:critical-bohr}
We give a direct proof of the critical full-ball Bohr estimate. The radial measure used here simultaneously controls many homogeneous degrees,
whereas the main proof uses the sharper estimates for the individual
degrees. The two approaches are mathematically independent. The
following proof supplies a second derivation of the critical full-ball
radius; its upper estimate also follows from
\cite[Theorem~3.22(iii)]{LocalConstants}.
For $r=2<s\le\infty$, write
\[
\gamma=\frac12-\frac1s,\qquad H_n=\sum_{j=1}^n\frac1j,
\qquad \gamma\in(0,1/2].
\]
The embedding from $\ell_{2,s}^n$ into $\ell_2^n$ has norm of order $H_n^\gamma$, and this factor is reflected in the Bohr radius. We prove the sharp lower estimate by controlling \emph{all} homogeneous degrees at once. For the upper estimate we use~\cite[Theorem~3.22(iii)]{LocalConstants}, whose statement applies to index sets containing the tetrahedral monomials.

\begin{theorem}[Critical Lorentz Bohr radius]\label{thm:critical-lorentz}
Let $2<s\le\infty$, and let $X=\ell_{2,s}^n$ carry a lattice norm satisfying~\eqref{eq:lorentz-equivalence} with a constant $A$ independent of $n$. For $n\ge3$,
\begin{equation}\label{eq:critical-full}
K(B_X)\asymp_{s,A}\frac{(\log n)^{1-1/s}}{\sqrt n}.
\end{equation}
The same estimate holds for $K(B_X,J)$ whenever $J$ contains all tetrahedral indices $\{0,1\}^n$.
\end{theorem}

We give the details needed for the lower bound. Denote by
\[
R_X=\{w\in[0,\infty)^n:\norm w_X\le1\}
\]
the positive part of the unit ball. For a probability measure $\mu$ supported on $R_X$, put
\[
\mu_\beta=\int_{R_X}\rho^{2\beta}\,d\mu(\rho),\qquad
V_k(w;\mu)=\sum_{\substack{|\beta|=k\\ w^\beta\ne0}}
\frac{w^{2\beta}}{\mu_\beta}.
\]
For $k=0$ we set $V_0(w;\mu)=1$. The value is infinite if a relevant denominator vanishes. We only use measures for which it is finite. We write $\chi_m(X)=\chi_{\mon}(\cP_m(X))$.

\begin{lemma}[Averaged Parseval estimate]\label{lem:critical-parseval}
Let $X$ be any $n$-dimensional complex Banach lattice, $a_0=\max_j\norm{e_j}_X$, and $m\ge1$. For $P(z)=\sum_{|\alpha|=m}a_\alpha z^\alpha$, $w\in R_X$, and a probability $\mu$ on $R_X$,
\begin{equation}\label{eq:critical-parseval}
\sum_{|\alpha|=m}|a_\alpha|w^\alpha
\le e\sqrt{a_0\norm w_1}\,V_{m-1}(w;\mu)^{1/2}\norm P.
\end{equation}
\end{lemma}
\begin{proof}
Give $z_j=\rho_je^{it_j}$ independent uniform phases and an independent radial vector $\rho$ of law $\mu$. For every $(m-1)$-homogeneous polynomial $Q(z)=\sum_{|\beta|=m-1}b_\beta z^\beta$, orthogonality of phases and Cauchy--Schwarz yield
\[
\sum_{|\beta|=m-1}|b_\beta|w^\beta
\le V_{m-1}(w;\mu)^{1/2}
\left(\int|Q(z)|^2\,d\nu(z)\right)^{1/2},
\]
where $\nu$ is the resulting probability on $B_X$. Apply this to $\partial_jP$ and use Euler's identity coefficientwise:
\begin{align*}
m\sum_{|\alpha|=m}|a_\alpha|w^\alpha
&\le V_{m-1}(w;\mu)^{1/2}
\sum_jw_j\norm{\partial_jP}_{L_2(\nu)}\\
&\le V_{m-1}(w;\mu)^{1/2}\norm w_1^{1/2}
\left(\int\sum_jw_j|\partial_jP(z)|^2\,d\nu(z)\right)^{1/2}.
\end{align*}
For $z\in B_X$ and $h\in B_X$, the Cauchy estimate applied to $P(z+th)$ on $|t|=1/m$ gives $|DP(z)h|\le em\norm P$. Hence
\[
\max_j|\partial_jP(z)|\le em a_0\norm P,
\qquad
\sum_j w_j|\partial_jP(z)|\le em\norm P.
\]
In the second estimate choose the phases of $h_j$ to align with $\partial_jP(z)$ and use $\norm h_X=\norm w_X\le1$. Their product bounds the integrand by $e^2m^2a_0\norm P^2$. Dividing by $m$ proves~\eqref{eq:critical-parseval}.
\end{proof}

\begin{lemma}[Permuted harmonic moments]\label{lem:critical-permutation}
There is an absolute integer $N_0$ such that, for $N\ge N_0$, a uniform random permutation $\pi$ of $[N]$, and $\beta\in\N_0^N$ with $1\le|\beta|\le N^{1/4}$,
\begin{equation}\label{eq:critical-permutation}
\mathbb E_\pi\prod_{j=1}^N\pi(j)^{-\beta_j}
\ge\left(\frac{H_N}{4N}\right)^{|\beta|}.
\end{equation}
\end{lemma}
\begin{proof}
Put $x_j=1/\pi(j)$ and $k=|\beta|$. Whenever $\beta_i=b\ge2$ and $\beta_j=0$, exchangeability gives
\[
\mathbb E\left[(x_i^b-x_i^{b-1}x_j)
\prod_{\ell\notin\{i,j\}}x_\ell^{\beta_\ell}\right]
=\frac12\mathbb E\left[(x_i-x_j)(x_i^{b-1}-x_j^{b-1})
\prod_{\ell\notin\{i,j\}}x_\ell^{\beta_\ell}\right]\ge0.
\]
Thus distributing repeated exponents over unused coordinates does not increase the expected product. Since $k\le N$, its minimum is attained for $k$ distinct occupied coordinates, where it equals
\[
\frac1{(N)_k}\sum_{\substack{j_1,\ldots,j_k\in[N]\\\text{distinct}}}
\frac1{j_1\cdots j_k},\qquad (N)_k=N(N-1)\cdots(N-k+1).
\]
Restrict each $j_\ell$ to $\{k,\ldots,N\}$. At each selection the previously chosen indices remove less than $1$ from the reciprocal sum, so the numerator is at least
$\bigl(\sum_{j=k}^N1/j-1\bigr)^k$. For $k\le N^{1/4}$ and $N$ large enough this is at least $(H_N/4)^k$. Since $(N)_k\le N^k$, the claim follows.
\end{proof}

\begin{lemma}[Radial moments on the critical ball]\label{lem:critical-radial}
Suppose $X=\ell_{2,s}^n$ satisfies~\eqref{eq:lorentz-equivalence}, where $2<s\le\infty$. There exist $C_A$ and $n_0$, independent of $n$ and $s$, such that for every $n\ge n_0$ and $w\in R_X$ one can choose a probability measure $\mu_w$ on $R_X$, independent of $k$, satisfying
\begin{equation}\label{eq:critical-moment-bound}
V_k(w;\mu_w)\le
\left(\frac{C_A n}{kH_n^{2\gamma}}\right)^k
\qquad(1\le k\le(n/2)^{1/8}).
\end{equation}
\end{lemma}
\begin{proof}
Reorder the coordinates so that $w_1\ge\cdots\ge w_n$. If the norm is not symmetric, transport it by the same permutation; both~\eqref{eq:lorentz-equivalence} and all constants are preserved. The Lorentz norm bound implies $w_j^2\le C/j$. Put $I=\lfloor\log_2n\rfloor$ and $i_0=\lceil I/2\rceil$. Retain the head $J_0=\{1,\ldots,2^{i_0}-1\}$ and partition the remaining coordinates into
\[
I_i=\{2^i,\ldots,2^{i+1}-1\}\quad(i_0\le i\le I-2),
\qquad I_{I-1}=\{2^{I-1},\ldots,n\}.
\]
Every block has size $N_i=|I_i|\asymp2^i$, with $N_i\gtrsim\sqrt n$ and $H_{N_i}\gtrsim H_n$. Choose $b_A>0$ sufficiently small that the numbers $\lambda_i=b_A\sqrt{2^i/n}$ satisfy $\sum_i\lambda_i\le1/(4A^2)$, and put $h=H_n^{-2/s}$ (with $h=1$ if $s=\infty$). Independently for every block take a uniform bijection $\pi_i:I_i\to[N_i]$ and define a random nonnegative vector by
\[
\rho_j^2=\begin{cases}
w_j^2/4,&j\in J_0,\\
\lambda_i h/\pi_i(j),&j\in I_i.
\end{cases}
\]
Its distribution $\mu_w$ is supported on $R_X$. Indeed, the head vector $u$ has $\norm u_X\le1/2$. For the tail $v$ the counting estimate
$\#\{j:v_j^2\ge t\}\le h(\sum_i\lambda_i)/t$
gives $(v_j^*)^2\le h/(4A^2j)$. The Lorentz definition then yields $\norm v_{2,s}^{(0)}\le1/(2A)$ for every $2<s\le\infty$, and~\eqref{eq:lorentz-equivalence} implies $\norm v_X\le1/2$.

For $k\le(n/2)^{1/8}$, all blocks satisfy $k\le N_i^{1/4}$ when
$n$ is sufficiently large, because the smallest block has at least
$(n/2)^{1/2}$ coordinates. Lemma~\ref{lem:critical-permutation} and block independence show, for $|\beta|=k$,
\[
\mu_\beta\ge
\prod_{j\in J_0}(w_j^2/4)^{\beta_j}
\prod_i\prod_{j\in I_i}
\left(\frac{\lambda_i hH_{N_i}}{4N_i}\right)^{\beta_j}.
\]
Set $x_j=4$ on the head if $w_j>0$ (and $x_j=0$ otherwise), and $x_j=4N_iw_j^2/(\lambda_i hH_{N_i})$ on $I_i$. The preceding estimate implies $V_k(w;\mu_w)\le h_k(x)$, the complete homogeneous symmetric polynomial of degree $k$ in $x$. Using $w_j^2\le C2^{-i}$ for $j\in I_i$ and $hH_{N_i}\gtrsim H_n^{2\gamma}$, we obtain
\[
x_j\le C_AH_n^{-2\gamma}\sqrt{n/2^i}\quad(j\in I_i).
\]
Since $|J_0|=O(\sqrt n)$ and the block sizes grow geometrically, these estimates imply
\[
\sum_{j=1}^n x_j\le\Sigma:=\frac{C_A n}{H_n^{2\gamma}},
\qquad k\max_jx_j\le\Sigma
\quad(1\le k\le(n/2)^{1/8}),
\]
after increasing $C_A$ and $n_0$. Here $H_n^{2\gamma}\le H_n\lesssim\log n$, whereas the smallest block has size of order $\sqrt n$. Finally, with $t=k/(2\Sigma)$ we have $tx_j\le1/2$ and
\[
t^k h_k(x)\le\prod_j(1-tx_j)^{-1}
\le\exp\left(2t\sum_jx_j\right)\le e^k.
\]
Hence $h_k(x)\le(2e\Sigma/k)^k$, which is~\eqref{eq:critical-moment-bound} after adjusting $C_A$.
\end{proof}

\begin{proof}[Proof of Theorem~\ref{thm:critical-lorentz}]
By~\eqref{eq:lorentz-equivalence}, $a_0=\max_j\norm{e_j}_X\le A$ and $\norm w_1\le C_A\sqrt n$ for $w\in R_X$. Apply Lemma~\ref{lem:critical-parseval} with the measure in Lemma~\ref{lem:critical-radial} and $k=m-1$. Taking the supremum over $w$ and using~\eqref{eq:mon-characterization} gives
\begin{equation}\label{eq:critical-small-degree}
\chi_m(X)\le C_A n^{1/4}
\left(\frac{C_A n}{(m-1)H_n^{2\gamma}}\right)^{(m-1)/2}
\qquad (2\le m\le1+(\log n)^2).
\end{equation}
For these degrees set $T=C_A n/H_n^{2\gamma}$. Enlarging $n_0$ if necessary, $n^{1/2}(m-1)/T\le n^{-1/4}$ uniformly. Taking $m$th roots of~\eqref{eq:critical-small-degree} therefore gives
\begin{align*}
\chi_m(X)^{1/m}
&\le C_A\left(\frac{T}{m-1}\right)^{1/2}
\left(\frac{n^{1/2}(m-1)}{T}\right)^{1/(2m)}\\
&\le C_A\frac{\sqrt n}{H_n^\gamma\sqrt m}
\exp\left(-\frac{\log n}{8m}\right)
\le C_A\frac{\sqrt n}{H_n^\gamma\sqrt{\log n}},
\end{align*}
where the last inequality follows by maximizing $u^{1/2}e^{-u/8}$ for $u=\log n/m>0$.

For the remaining degrees take $\mu=\delta_w$ in Lemma~\ref{lem:critical-parseval}. The number of monomials of degree $m-1$ in $n$ variables is $\binom{n+m-2}{m-1}$, so
\[
\chi_m(X)\le C_A n^{1/4}
\min\left\{\binom{n+m-2}{m-1}^{1/2},\,2^{(n+m-2)/2}\right\}.
\]
For $1+(\log n)^2<m\le n+1$ this implies
$\chi_m(X)^{1/m}\le C_A\sqrt n/\log n$; for $m>n+1$ it implies $\chi_m(X)^{1/m}\le C_A$. Because $\gamma\le1/2$, both estimates are at most $C_A\sqrt n/(\log n)^{1/2+\gamma}$. The linear level satisfies $\chi_1(X)=1$. For $3\le n<n_0$, use the point mass $\mu=\delta_w$ in Lemma~\ref{lem:critical-parseval} for every $m\ge2$, obtaining $\chi_m(X)\le C_A n^{1/4}\min\{\binom{n+m-2}{m-1}^{1/2},2^{(n+m-2)/2}\}$. Its $m$th root is bounded uniformly over $m$ and $s$ when $n<n_0$; because $n_0$ is fixed, the implied constant can be enlarged to cover this finite range of dimensions. Thus, for all $n\ge3$,
\[
\sup_{m\ge1}\chi_m(X)^{1/m}
\le C_A\frac{\sqrt n}{(\log n)^{1/2+\gamma}}
=C_A\frac{\sqrt n}{(\log n)^{1-1/s}}.
\]
The homogeneous building-block comparison~\eqref{eq:building-blocks} for the full index set now yields
\[
K(B_X)\ge\frac1{3\sup_{m\ge1}\chi_m(X)^{1/m}}
\ge c_A\frac{(\log n)^{1-1/s}}{\sqrt n}.
\]
The opposite inequality follows from~\cite[Theorem~3.22(iii), with $r=2<s$]{LocalConstants} for the standard Lorentz ball. Indeed, if $B_1\subset B_2\subset L B_1$, their Bohr radii for any fixed monomial set differ by at most $L$: apply the defining inequality after the rescaling $z\mapsto z/L$. Thus~\eqref{eq:lorentz-equivalence} transfers the upper bound to $X$ with a constant depending only on $s,A$. The same theorem gives the upper bound for any index set $J$ containing all tetrahedral indices; the lower bound follows by monotonicity from $K(B_X)\le K(B_X,J)$. This proves the theorem.
\end{proof}

The full-ball radius is already attained by logarithmically many levels. The sharp unconditionality theory in the main text provides another derivation of this threshold.
\begin{corollary}[Logarithmic degree and support thresholds]\label{cor:critical-threshold}
Under the assumptions of Theorem~\ref{thm:critical-lorentz}, fix $c>0$. For $c\log n\le d\le n$ and $q\in\{2,3,\ldots\}\cup\{\infty\}$,
\[
K(\cP_{\le d,q}(X))\asymp_{s,A,c}
K(\cB_{\le d,q}(X))\asymp_{s,A,c}
\frac{(\log n)^{1-1/s}}{\sqrt n}.
\]
\end{corollary}
\begin{proof}
The lower bounds follow from~\eqref{eq:critical-full}, because restricting the monomial set cannot decrease the radius. For the upper bounds choose $k\le d$ with $k\asymp_c\log n$. Both spaces contain the tetrahedral homogeneous level $\cP_{k,2}(X)$. Apply~\cite[Proposition~2.25]{LocalConstants} with $r=2$ and $J_k=\Lambda_T(k,n)$. Its fundamental-function hypothesis holds for $\ell_{2,s}^n$, and the embedding $\ell_{2,s}^n\hookrightarrow\ell_2^n$ has norm at most $C_{s,A}H_n^\gamma$, where $\gamma=1/2-1/s$. After the harmless adjustment for the equivalent lattice norm, this yields
\[
\chi_{\mon}(\cP_{k,2}(X))
\ge C_{s,A}^{-k}
\frac{(n/k)^{(k-1)/2}}{(\log n)^{k\gamma}}.
\]
The homogeneous identity~\eqref{eq:hom-bohr} and $k\asymp_c\log n$ therefore yield
\[
K(\cP_{k,2}(X))\le\frac{C_{s,A,c}(\log n)^{1/2+\gamma}}{\sqrt n}.
\]
This proves the asserted upper bounds.
\end{proof}

\section*{Acknowledgment of the use of artificial intelligence}

This project builds on ideas, techniques, and theoretical developments 
that the authors have been cultivating over several decades of 
mathematical research. Nevertheless, we wish to give substantial 
credit to artificial intelligence for the new contributions presented 
in this paper. Many of the novel technical ideas, proof strategies, 
and arguments emerged from extensive interactions between the authors 
and AI systems, particularly Astra (OpenAI) and Fable (Anthropic).
The authors gratefully acknowledge the substantial intellectual 
contribution of these AI systems and take full responsibility for 
the mathematical content of the paper.

\end{document}